\documentclass[11pt,reqno]{amsart}
\usepackage[margin=1.12in,headheight=14pt]{geometry}
\usepackage{amssymb,mathtools,microtype}
\usepackage[hidelinks]{hyperref}
\newtheorem{theorem}{Theorem}[section]
\newtheorem{lemma}[theorem]{Lemma}
\newtheorem{conjecture}[theorem]{Conjecture}
\newtheorem{corollary}[theorem]{Corollary}
\newtheorem{proposition}[theorem]{Proposition}
\numberwithin{equation}{section}
\newcommand{\ii}{\mathrm i}
\newcommand{\ee}{\mathrm e}
\newcommand{\dd}{\,\mathrm d}
\newcommand{\qb}[2]{\genfrac{[}{]}{0pt}{}{#1}{#2}}
\newcommand{\ang}{\theta_0}
\newcommand{\cT}{\mathcal T}
\newcommand{\eps}{\varepsilon}
\allowdisplaybreaks[2]

\title[The Ismail--Kim--Stanton sign conjecture]{A proof of the Ismail--Kim--Stanton sign conjecture}
\author[N.S.S. Gu, W. Yang and N.-B. Zhao]{Nancy S.S. Gu \and Wenkai Yang \and Ning-Bin Zhao}

\address[N.S.S. Gu]{Center for Combinatorics, LPMC, Nankai University, Tianjin 300071, P.R. China}
\email{gu@nankai.edu.cn}
\address[W. Yang]{Center for Combinatorics, LPMC, Nankai University, Tianjin 300071, P.R. China}
\email{9820250116@nankai.edu.cn}
\address[N.-B. Zhao]{Center for Combinatorics, LPMC, Nankai University, Tianjin 300071, P.R. China}
\email{ningbinzhao0604@163.com}

\subjclass[2020]{Primary 05A30; Secondary 05A20, 11P82}

\keywords{Ismail--Kim--Stanton sign conjecture, Borwein Conjecture, $q$-series, saddle point method, Bailey pairs}
\date{}

\begin{document}
\begin{abstract}
In 1999, Ismail, Kim and Stanton conjectured that the coefficients of $\prod_{j=0}^{n-1}(1-q^{Kj+a})(1-q^{Kj+K-a})$ have a periodic sign pattern for any odd integer $K\ge3$ and any positive integer $a<K/2$ relatively prime to $K$.
More precisely, if $v\equiv ab\pmod K$ and $|b|<K/2$, the coefficient of $q^v$ is non-negative for $b$ even and non-positive for $b$ odd.
We give a proof of this conjecture for all $n\ge0$ and determine exactly which coefficients vanish.
\end{abstract}
\maketitle
\raggedbottom

\section{Introduction}

In 1990, Peter Borwein observed that the coefficients of $(q;q)_{3n}/(q^3;q^3)_n$ appear to follow the sign pattern $+,-,-,+,-,-,\ldots$ for every non-negative integer $n$.
Here we use the usual notation for the $q$-shifted factorial,
\[
 (z;q)_n:=\prod_{j=0}^{n-1}(1-zq^j),\qquad (z;q)_0:=1.
\]
More precisely, let the polynomials $A_n(q)$, $B_n(q)$ and $C_n(q)$ be defined by
\begin{equation}\label{eq:borwein}
 \frac{(q;q)_{3n}}{(q^3;q^3)_n}
 =A_n(q^3)-qB_n(q^3)-q^2C_n(q^3).
\end{equation}
The first Borwein Conjecture, as stated by Andrews \cite{Andrews} in 1995, asserts that all three polynomials have non-negative coefficients.

Sums of coefficients over arithmetic progressions have been studied by Zaharescu \cite{Z}, Li \cite{Li} and Goswami and Pantangi \cite{GP}.
For instance, in our notation Li's result implies that for $n\ge1$ and $0\le r<n$,
\[
 \sum_{\substack{0\le m\le n^2\\m\equiv r\pmod n}}[q^m]A_n(q)>0,
\]
where $[q^m]$ denotes extraction of the coefficient of $q^m$.
The first Borwein Conjecture was proved by Wang \cite{Wang}.
By singling out the first terms in three expansions of Andrews \cite[Theorem~4.1]{Andrews}, Wang was able to estimate the individual coefficients for $n>7000$.
The remaining cases were checked by computer \cite[Theorem~12.1 and Section~13]{Wang}.
Subsequently, Wang and Krattenthaler \cite[Theorems~10.2 and~10.3]{WK} applied the saddle point method directly to the product in \eqref{eq:borwein} and its square, thereby proving the first and second Borwein Conjectures.
Their proof also involves a finite computer calculation.

In 1996, Bressoud \cite[Conjecture~5]{Br} attributed the following generalization of the first Borwein Conjecture to Stanton.
It was stated in 1999 by Ismail, Kim and Stanton.
Let $K=2h+1$, where $h$ is a positive integer, and let $1\le a\le h$ with $\gcd(a,K)=1$.
For any non-negative integer $n$, let
\[
 P_{n,K,a}(q):=(q^a;q^K)_n(q^{K-a};q^K)_n=\sum_{v=0}^{Kn^2}c_vq^v,
\]
with the convention that $c_v=0$ for $v<0$ or $v>Kn^2$.
For any integer $v$ there is exactly one integer $b$ such that $-h\le b\le h$ and $v\equiv ab\pmod K$.

\begin{conjecture}[{\cite[Section~7, Conjecture~1]{IKS}},~{\cite[Section~2]{BS}}]\label{conj:iks}
Let $K,a$ and $n$ be as above.
If $v\equiv ab\pmod K$ and $|b|\le h$, then $(-1)^bc_v\ge0$.
\end{conjecture}

Notice that we follow Bhatnagar and Schlosser \cite[Section~2]{BS} in taking $0\le j<K/2$ in the congruences $v\equiv\pm aj\pmod K$.
For $j=2\ell+1$, the range $0\le\ell<K/2$ in the authors' version of \cite{IKS} on p.~12 and in \cite[Conjecture~11.2]{WK} would include $\ell=h$.
This would imply $c_0\le0$, since $2h+1=K$, but $c_0=1$.

It will be convenient to separate the $K$ residue classes as in \eqref{eq:borwein}.
To this end, we put $\nu_j:=K\binom j2+aj$ for $j\in\mathbb Z$ and
\[
 H_{n,b}(q):=(-1)^b\sum_{m\in\mathbb Z}c_{\nu_b+Km}q^m\qquad(-h\le b\le h),
\]
so that
\[
 P_{n,K,a}(q)=\sum_{b=-h}^h(-1)^b q^{\nu_b}H_{n,b}(q^K).
\]
As we will see in Section~\ref{sec:subsets}, $H_{n,b}(q)$ is in fact a polynomial.
For $K=3$ and $a=1$ we have $H_{n,0}(q)=A_n(q)$, $H_{n,1}(q)=B_n(q)$ and $H_{n,-1}(q)=C_n(q)$.

Bressoud \cite[(5)--(7)]{Br} observed that the sums defining the $K$ parts of the product are closely related to partitions with prescribed hook differences.
In his notation, $H_{n,b}(q)$ is $F_{-b}(q)$, an alternating sum of $q$-binomial coefficients.
The two parameters in the hook difference conditions would have to be $h+1-b-a/K$ and $h+b+a/K$.
Since neither of them is an integer, the partition interpretation of Andrews, Baxter, Bressoud, Burge, Forrester and Viennot \cite{ABBBFV} does not apply.
For other cases of Bressoud's generalized Borwein Conjecture \cite[Conjecture~6]{Br} proved by transformations of $q$-binomial and $q$-trinomial coefficients, see Warnaar \cite{W1,W2} and Berkovich and Warnaar \cite{BW}.

In this paper we prove Conjecture~\ref{conj:iks} and determine all the cases of equality.
For Laurent polynomials or formal Laurent series we write $U(q)\succeq V(q)$ if $[q^m](U(q)-V(q))\ge0$ for every integer $m$.

\begin{theorem}\label{thm:main}
Let $K=2h+1$, where $h$ is a positive integer, and let $a,n$ be integers with $1\le a\le h$, $\gcd(a,K)=1$ and $n\ge0$.
For every integer $b$ with $|b|\le h$ we have $H_{n,b}(q)\succeq0$.
For an integer $m$, we have $c_{\nu_b+Km}=0$ if and only if one of the following conditions holds.
\begin{itemize}
\item $m<0$ or $m>n^2-b^2$.
\item $(b,m)\in\{(-h,a),(h,n^2-h^2-a)\}$ and either $n=h+1$ or both $n\ge h+2$ and $a=1$.
\end{itemize}
For $n\ge|b|$ we have $c_{\nu_b}=c_{Kn^2-\nu_{-b}}=(-1)^b$.
\end{theorem}

Thus, if $|b|<h$ and $n\ge|b|$, all the coefficients of $H_{n,b}(q)$ from the constant term up to and including the coefficient of $q^{n^2-b^2}$ are positive.
In particular, $c_{Km}>0$ for $0\le m\le n^2$.
In the case of the first Borwein Conjecture, the only vanishing coefficients in degrees $0$ through $3n^2$ for $n\ge2$ are those of $q^5$ and $q^{3n^2-5}$.

The inequality $c_{Km}>0$ has a simple combinatorial interpretation.
For each integer $m$ with $0\le m\le n^2$, consider the subsets of $\{Kj+a,Kj+K-a:0\le j<n\}$ whose elements add up to $Km$.
For $m=0$ we include the empty set.
In the expansion of $P_{n,K,a}(q)$ each such subset of size $r$ contributes $(-1)^r$ to $c_{Km}$.
Thus the number of such subsets of even cardinality exceeds that of odd cardinality by $c_{Km}$.

The special role of $b=\pm h$ in Theorem~\ref{thm:main} is easily explained by considering the recurrence for $H_{n+1,b}(q)$.
For $|b|<h$, the two neighbouring indices $b-1$ and $b+1$ are of parity opposite to $b$, and both terms enter with a plus sign.
For $b=-h$, however, we have to replace $-h-1$ by $h$, which has the same parity as $-h$.
This results in a difference of two polynomials in the recurrence,
\[
 H_{n+1,-h}(q)=(1+q^{2n+1})H_{n,-h}(q)+q^{n-h+1}D_n(q),
\]
where
\begin{equation}\label{eq:difference}
 D_n(q):=H_{n,1-h}(q)-q^{a-1}H_{n,h}(q).
\end{equation}
It turns out that this difference itself has non-negative coefficients.

For the statement of our second result we allow $1\le a<K$, since replacing $a$ by $K-a$ leaves the product unchanged and interchanges $H_{n,b}(q)$ and $H_{n,-b}(q)$.
For an integer $m$ let $\mu:=m+(h-1)^2/2+h(1/2-a/K)$.

\begin{theorem}\label{thm:diff}
Let $K=2h+1$ with $h\ge1$, $1\le a<K$, $\gcd(a,K)=1$ and $n\ge0$.
Then $D_n(q)\succeq0$.
Moreover, if $3\le K\le11$ and $\min\{\mu,n^2-\mu\}>512$, then $[q^m]D_n(q)>0$.
\end{theorem}

For $K=3$ and $a=1$, \eqref{eq:difference} reduces to $D_n(q)=A_n(q)-B_n(q)$.
In other words, $c_{3m}\ge -c_{3m+1}$, which cannot be inferred from the separate signs of the two coefficients.
We will in fact prove in Theorem~\ref{thm:new} that, for $n\ge5$,
\[
 A_n(q)-B_n(q)\succeq
 \frac{q^2+q^n+q^{n+2}}{20}\prod_{j=2}^{n-1}(1+q^j+q^{2j}).
\]
Moreover, by Corollary~\ref{cor:dthree}, for $n\ge5$ and $0\le m\le n^2$ equality in $c_{3m}\ge -c_{3m+1}$ holds precisely for $m=0,1,n^2-1$.

The rest of the paper is organized as follows.
In Section~\ref{sec:subsets} we deduce Theorem~\ref{thm:main} from Theorem~\ref{thm:diff} and estimate the coefficients near either end of $D_n(q)$ by comparing subsets with a prescribed sum.
For the other coefficients we derive an integral representation in Section~\ref{sec:integral}.
One difficulty with a saddle point approach to Conjecture~\ref{conj:iks}, pointed out by Wang and Krattenthaler \cite[Section~11]{WK}, is that the values of $n$ to be checked depend on both $K$ and $a$.
In Section~\ref{sec:opposite} we pair the integrals corresponding to opposite angles and derive an estimate which suffices, together with the combinatorial argument, for all $K\ge39$.
Sections~\ref{sec:small} and~\ref{sec:conclusion} deal with $7\le K\le37$, and Section~\ref{sec:direct} is devoted to $K=5$.
In Section~\ref{sec:three} we return to Andrews' expansions.
Instead of estimating $A_n(q)$ and $B_n(q)$ separately, we compare the difference of their first summands with the remaining terms by means of $q$-binomial coefficients.
In the last section we give a Bailey pair associated with $H_{n,0}(q)$ and derive further cases of Bressoud's conjecture by a cubic transformation.

\section{Reduction to the extreme classes and combinatorial estimates}\label{sec:subsets}

We first express $H_{n,b}(q)$ as an alternating sum of $q$-binomial coefficients.
A partition of a positive integer $m$ is a finite sequence $\lambda=(\lambda_1,\lambda_2,\ldots,\lambda_\ell)$ of integers such that $\lambda_1\ge\lambda_2\ge\cdots\ge\lambda_\ell\ge1$ and $\sum_{i=1}^{\ell}\lambda_i=m$.
The $\lambda_i$ are called the parts of $\lambda$.
The only partition of $0$ is the empty partition.
For integers $0\le k\le r$, a partition fits in a $k\times(r-k)$ rectangle if the number of parts does not exceed $k$ and no part exceeds $r-k$.
Let $\qb rk_q$ be the generating function for partitions in a $k\times(r-k)$ rectangle, with $\qb rk_q=0$ for $k<0$ or $k>r$.
We separate the partitions with exactly $k$ parts from those with fewer parts.
Subtracting $1$ from each part in the former case and omitting zeros, we obtain $\qb rk_q=\qb{r-1}{k-1}_q+q^k\qb{r-1}k_q$ for $0<k<r$.
The initial conditions $\qb r0_q=\qb rr_q=1$ now give
\[
 \qb rk_q=\frac{(q;q)_r}{(q;q)_k(q;q)_{r-k}}=\qb r{r-k}_q\qquad(0\le k\le r).
\]
Every degree from $0$ to $k(r-k)$ occurs, as is seen by filling successive rows of the rectangle.

We will use the following finite form of Jacobi's triple product identity for $m\ge0$ and $q,w\ne0$,
\begin{equation}\label{eq:finitejac}
 (w;q)_m(q/w;q)_m
 =\sum_{j=-m}^m(-1)^j q^{j(j-1)/2}w^j
 \qb{2m}{m+j}_q.
\end{equation}
To verify \eqref{eq:finitejac}, we write the product on the left as $(-1)^m q^{m(m+1)/2}w^{-m}\prod_{i=-m}^{m-1}(1-wq^i)$.
For $-m\le j\le m$, a term in $w^j$ corresponds to a choice of $m+j$ indices from $\{-m,\ldots,m-1\}$.
The smallest exponent of $q$ is therefore $m(m+1)/2+\sum_{i=-m}^{j-1}i=\binom j2$.
Subtracting $-m,-m+1,\ldots,j-1$ from the chosen indices in increasing order, reversing the order of the differences and omitting zeros, we obtain a partition in an $(m+j)\times(m-j)$ rectangle.
Conversely, we recover the indices by appending zeros to make $m+j$ entries, reversing their order and adding $-m,-m+1,\ldots,j-1$.

Let $d:=K-2a$ and, for $|b|\le h$ and $r\in\mathbb Z$, let $e_r:=(\nu_{b+Kr}-\nu_b)/K=(K^2r^2+(2Kb-d)r)/2$.
We take $m=n$, $w=q^a$ and base $q^K$ in \eqref{eq:finitejac}.
Note that the exponent $\nu_j$ is congruent to $ab$ modulo $K$ precisely for $j=b+Kr$, in which case $(-1)^{j+b}=(-1)^r$.
By collecting the terms in this residue class, we arrive at Bressoud's formula \cite[(5)--(6)]{Br} for equal lengths $n$ and $\nu=-b$ (up to $r\mapsto-r$ and conjugation of partitions),
\begin{equation}\label{eq:gauss}
 H_{n,b}(q)=\sum_{r\in\mathbb Z}(-1)^rq^{e_r}\qb{2n}{n+b+Kr}_q.
\end{equation}

In the expansion of $P_{n,K,a}$ let $I$ and $J$ be the sets of indices $i$ for which we choose $-q^{Ki+a}$ and $-q^{Ki+K-a}$, respectively, and let $v'$ be the sum of the chosen exponents.
Note that $1-q^{Ki+K-a}=-q^{Ki+K-a}(1-q^{a-K(i+1)})$.
Thus the indices in the proof of \eqref{eq:finitejac} are those in $I$ and the indices $-1-i$ for $i\in\{0,\ldots,n-1\}\setminus J$.
There are $n+|I|-|J|$ such indices, so that $j=|I|-|J|$ and $v'\equiv aj\pmod K$.

For $r\ne0$, we have $|b+Kr|\ge K-|b|>|b|$ and $e_r>0$ since $|2Kb-d|\le K^2-2$.
By \eqref{eq:gauss}, $H_{n,b}=0$ for $n<|b|$, while for $n\ge|b|$ it is a polynomial with constant coefficient $1$.
Taking the complements of $I$ and $J$ in $\{0,\ldots,n-1\}$ replaces $v'$ by $Kn^2-v'$ and preserves the parity of $|I|+|J|$, whence $c_v=c_{Kn^2-v}$.
Using $\nu_b+\nu_{-b}=Kb^2$, we can rewrite this as
\begin{equation}\label{eq:recip}
 c_{\nu_b+Km}=c_{\nu_{-b}+K(n^2-b^2-m)}.
\end{equation}
In particular, if $n\ge|b|$ then $H_{n,b}(q)$ is monic of degree $n^2-b^2$.

For $K=3$ we will also need the following identities of Andrews \cite[Theorem~4.1]{Andrews} in the form used by Wang \cite[Theorem~1.2, (1.2)--(1.4)]{Wang}.
Here and in Section~\ref{sec:three} we write $X=q^3$.
\begin{lemma}\label{lem:andrews}
Let $K=3$, $a=1$ and $n\ge1$, and let $A_n,B_n,C_n$ be as in \eqref{eq:borwein}.
For $0\le j\le n/3$ let
\[
 A_{n,j}=q^{3j^2}
 \frac{(1-q^{2n})(X;X)_{n-j-1}(q;q)_{3j}}
 {(q;q)_{n-3j}(X;X)_{2j}(X;X)_j},
\]
and for $0\le j\le(n-1)/3$ let
\[
 \begin{aligned}
 U_{n,j}&=q^{3j(j+1)}
 \frac{(X;X)_{n-j-1}(q;q)_{3j}}{(q;q)_{n-3j-1}(X;X)_{2j+1}(X;X)_j},\\
 B_{n,j}&=(1-q^{3j+2}+q^{n+1}(1-q^{3j+1}))U_{n,j},\\
 C_{n,j}&=(1-q^{3j+1}+q^n(1-q^{3j+2}))U_{n,j}.
 \end{aligned}
\]
Then $A_n(q)=\sum_j A_{n,j}$, $B_n(q)=\sum_j B_{n,j}$ and $C_n(q)=\sum_j C_{n,j}$, where the sums extend over the indicated ranges of integers $j$.
\end{lemma}

For general $K$ we allow $1\le a<K$ with $\gcd(a,K)=1$ as in Theorem~\ref{thm:diff}.
Let $E_n:=H_{n,-h}$, omitting the argument $q$.
It follows from \eqref{eq:recip} and $h^2-(h-1)^2=K-2$ that
\begin{equation}\label{eq:reverse}
 q^{n^2-(h-1)^2}D_n(1/q)=H_{n,h-1}(q)-q^{K-a-1}E_n(q),
\end{equation}
where the right-hand side is $D_n(q)$ with $a$ replaced by $K-a$.

The following recurrences explain the role of $D_n$ in Theorem~\ref{thm:main}.
The two new exponents $Kn+a$ and $K(n+1)-a$ add up to $K(2n+1)$, so that the product of the two new factors in $P_{n+1,K,a}$ is $1+q^{K(2n+1)}-q^{Kn+a}-q^{K(n+1)-a}$.
For $|b|<h$, the terms $-q^{Kn+a}$ and $-q^{K(n+1)-a}$ bring the classes indexed by $b-1$ and $b+1$ into the class indexed by $b$.
Both $b-1$ and $b+1$ have parity opposite to that of $b$.
Comparing the terms with exponents congruent to $\nu_b$ modulo $K$, using $\nu_{b+1}-\nu_b=Kb+a$ and replacing $q^K$ by $q$, we have
\begin{equation}\label{eq:inner}
 H_{n+1,b}=(1+q^{2n+1})H_{n,b}
       +q^{n+1-b}H_{n,b-1}+q^{n+1+b}H_{n,b+1}.
\end{equation}
For $b=-h$, however, $-h-1$ is replaced by $h$, of the same parity as $-h$, so the contribution of $-q^{Kn+a}$ is negative.
Using $Kn+a+\nu_h-\nu_{-h}=K(n-h+a)$ and $K(n+1)-a+\nu_{1-h}-\nu_{-h}=K(n-h+1)$, we find that
\begin{equation}\label{eq:rec}
 E_{n+1}=(1+q^{2n+1})E_n+q^{n-h+1}D_n .
\end{equation}
We regard \eqref{eq:inner} and \eqref{eq:rec} as identities of Laurent polynomials.

\begin{proof}[Proof of Theorem~\ref{thm:main} assuming Theorem~\ref{thm:diff}]
We assume again that $1\le a\le h$.
By \eqref{eq:recip}, for the extreme classes it suffices to consider $E_n=H_{n,-h}$ with $n\ge h$.
If $h\le n<K+h$, only $r=0,1$ can contribute in \eqref{eq:gauss} for $b=-h$, and $e_1=a$.
This gives $E_h=1$, $E_{h+1}=1+q+\cdots+q^K-q^a$ and
\[
 E_{h+2}=\qb{2h+4}{2}_q-q^a(1+q+\cdots+q^{2h+3}).
\]
For each integer $m$ with $0\le m\le4h+4$, $[q^m]\qb{2h+4}{2}_q$ counts the partitions of $m$ in a $2\times(2h+2)$ rectangle.
For $2\le m\le2h+2$, there exist two such partitions, namely $(m)$ and $(m-1,1)$.
By the product formula, $\qb{2h+4}{2}_q$ is palindromic of degree $4h+4$, so that $[q^m]\qb{2h+4}{2}_q\ge2$ for $2\le m\le4h+2$.
Since $a+2h+3\le4h+2$, we have $[q^m]E_{h+2}>0$ for $0\le m\le4h+4$ except when $a=m=1$, in which case $[q]E_{h+2}=0$.

Suppose now that $n\ge h+2$ and that $[q^m]E_n>0$ for $0\le m\le n^2-h^2$ except when $a=m=1$, in which case $[q]E_n=0$.
By \eqref{eq:rec} and Theorem~\ref{thm:diff}, $E_{n+1}\succeq(1+q^{2n+1})E_n$.
Since $n^2-h^2-(2n+2)\ge2h-2\ge0$, the intervals $[0,n^2-h^2]$ and $[2n+1,(n+1)^2-h^2]$ overlap and both contain $2n+2$.
For $a=1$ the translate $q^{2n+1}E_n$ has no term of degree $2n+2$, but $[q^{2n+2}]E_n>0$ by induction.
On the other hand, since $n-h+1\ge3$, we infer from \eqref{eq:rec} that $[q]E_{n+1}=[q]E_n=0$ for $a=1$.

For $|b|<h$ we prove $[q^m]H_{n,b}>0$ for $0\le m\le n^2-b^2$ by simultaneous induction on $n$.
For $|b|\le n\le h+1$ we have $|b+Kr|\ge h+2>n$ for $r\ne0$, so that $H_{n,b}=\qb{2n}{n+b}_q$.
Now let $n\ge h+1$.
By induction and the case $|b|=h$, we have $H_{n,b-1}\succeq0$ and $H_{n,b+1}\succeq0$.
From \eqref{eq:inner} we infer that $H_{n+1,b}\succeq(1+q^{2n+1})H_{n,b}$.
Since $n\ge|b|+2$ implies $n^2-b^2\ge2n$, the intervals $[0,n^2-b^2]$ and $[2n+1,(n+1)^2-b^2]$ together contain every integer in $[0,(n+1)^2-b^2]$.
\end{proof}

We now return to $1\le a<K$ with $\gcd(a,K)=1$.
To compare the terms in \eqref{eq:gauss}, we centre the $q$-binomial coefficients.
Let
\begin{equation}\label{eq:subsetU}
 \mathcal D=\{\pm(2i+1):0\le i<n\},\qquad
 U_j(x)=\sum_{\substack{T\subseteq\mathcal D\\ |T|=n-j}}x^{\sum_{t\in T}t}
 \quad(j\ge0).
\end{equation}
Clearly $U_j=0$ for $j>n$.
For $0\le j\le n$, the map $i\mapsto2i+1$ takes the indices $-n,\ldots,n-1$ in \eqref{eq:finitejac} onto $\mathcal D$, and the smallest sum of $n-j$ elements is $j^2-n^2$.
Therefore, $U_j(x)=x^{j^2-n^2}\qb{2n}{n-j}_{x^2}$.
Substituting this into \eqref{eq:gauss} and using $2e_r=(b+Kr)^2-b^2-dr$, we have
\begin{equation}\label{eq:centered}
 x^{b^2-n^2}H_{n,b}(x^2)=\sum_{r\in\mathbb Z}(-1)^r x^{-dr} U_{|b+Kr|}(x).
\end{equation}

For $j\ge1$, odd $z$ and $s\ge0$ let
\begin{equation}\label{eq:blockdef}
\begin{aligned}
 V(j,z)&=U_{j-1}-x^zU_j,\qquad j_s=h+sK,\qquad z_s=-(2s+1)d,\\
 R_s&=x^{sd}(V(j_s,z_s)+V(j_s+2,z_s)).
\end{aligned}
\end{equation}
In forming the difference in \eqref{eq:difference}, the factor for $H_{n,h}$ is $-x^{2a-2+(h-1)^2-h^2}=-x^{-d}$.
By grouping the indices $-s,s+1$ for $H_{n,1-h}$ and $s,-s-1$ for $H_{n,h}$ in \eqref{eq:centered}, we arrive at the expansion
\begin{equation}\label{eq:blocks}
 x^{(h-1)^2-n^2}D_n(x^2)=\sum_{s\ge0}(-1)^s R_s.
\end{equation}

\begin{lemma}\label{lem:pairs}
Let $V(j,z)$ and $R_s$ be as in \eqref{eq:blockdef}, where $j\ge1$ and $z$ is odd.
If $|z|\le2j-1$, then $V(j,z)\succeq0$.
For every $s\ge0$ we have
\begin{equation}\label{eq:block}
 0\preceq R_s\preceq x^{sd}(U_{j_s-1}-U_{j_s+3}).
\end{equation}
\end{lemma}
\begin{proof}
Let $T_k$ be the generating function for the sums of $k$-element subsets of a finite set of integers, with $T_k=0$ for $k<0$.
If the set contains $p\ge k-1$ disjoint pairs of sum $2z$, we claim that $T_k\succeq x^{2z}T_{k-2}$.
For $k\ge2$ consider a $(k-2)$-element subset of sum $w-2z$ containing both elements of exactly $r-1$ of these pairs.
The subset meets at most $(r-1)+(k-2r)=k-1-r$ of the $p$ pairs.
At least $p-k+1+r$ pairs can be adjoined, whereas from each resulting $k$-element subset of sum $w$ we can remove any of its $r$ whole pairs.
By double counting, for each $r\ge1$ the number of such $(k-2)$-element subsets is bounded above by $r/(p-k+1+r)$ times the number of $k$-element subsets of sum $w$ with $r$ whole pairs.
Note that $r/(p-k+1+r)\le1$ since $p\ge k-1$.
Summing over $r$ proves the claim, which is immediate for $k<2$.

For $j>n$ we have $U_j=0$ and hence $V(j,z)=U_{j-1}\succeq0$.
For $j\le n$, the assumption $|z|\le2j-1$ implies $z\in\mathcal D$ by \eqref{eq:subsetU}.
Let $k=n-j+1$ and let $T_i$ be the generating function for sums of $i$-element subsets of $\mathcal D\setminus\{z\}$.
Separating the subsets according to whether they contain $z$ gives
\[
 V(j,z)=(T_k+x^zT_{k-1})-x^z(T_{k-1}+x^zT_{k-2})=T_k-x^{2z}T_{k-2}.
\]
There are $n-(|z|+1)/2\ge k-1$ pairs $\{z-2i,z+2i\}$, $1\le i\le n-(|z|+1)/2$, so that $V(j,z)\succeq0$.
Since $|z_s|\le(2s+1)(K-2)\le2j_s-1$, this proves $R_s\succeq0$.
For $j=j_s,j_s+2$ we also have $V(j+1,-z_s)\succeq0$, i.e., $x^{z_s}U_j\succeq U_{j+1}$, giving the upper bound in \eqref{eq:block}.
\end{proof}

For $n<K+h-1$ only $R_0$ can contribute in \eqref{eq:blocks}.
In particular, $D_n=0$ for $n<h-1$, $D_{h-1}=1$ and $D_h=1+q+\cdots+q^{K-2}-q^{a-1}$.
When $n=K+h-1=3h$, the term $-R_1=-x^d$ must also be taken into account.
For $V(h+2,-d)$ we have $k=2h-1$ and $p=n-(|d|+1)/2\ge k+1$, so the comparison in Lemma~\ref{lem:pairs} is strict at any sum attained by a $k$-element subset of $\mathcal D\setminus\{-d\}$.
The element $d$ together with $h-1$ pairs of opposite elements avoiding $\pm d$ has sum $d$.
For $h=1$ this subset is simply $\{d\}$ and $k=1$.
Thus $[x^d]R_0\ge1$.
Together with \eqref{eq:blocks} this proves
\begin{equation}\label{eq:smallnD}
 D_n(q)\succeq0\qquad(n<K+h).
\end{equation}

By \eqref{eq:block}, for $s\ge1$ the lowest possible degree in $q=x^2$ of $x^{n^2-(h-1)^2}R_s$ is at least $((h-1+sK)^2-(h-1)^2+sd)/2\ge K^2-K-a$.
In particular, $[q^m]D_n\ge0$ for $m<K^2-K-a$.

To compare $R_0$ with the terms of odd index in Propositions~\ref{prop:comb} and~\ref{prop:dends}, we need to bound the number of pairs in a subset of given sum.
Let $K\ge5$, $1\le a\le h$, $n\ge K+h$ and $k=n-h-1$.
For any positive odd $e\le d$ let $a_e=(K-e)/2$ and denote by $T_i(v)$ the number of $i$-element subsets of $\mathcal D\setminus\{-e\}$ of sum $v$.
We suppress the dependence of $T_i(v)$ on $e$.
For $j\ge0$ and $v\in\mathbb Z$ let $u_j(v):=[x^v]U_j(x)$.
If an $i$-element subset of $\mathcal D$ of sum $v$ contains $u$ disjoint pairs of sum $2z$, the absolute value of the remaining sum is bounded above by the sum of the largest $i-2u$ elements, i.e.,
\begin{equation}\label{eq:endpairs}
 |v-2zu|\le n^2-(n-i+2u)^2.
\end{equation}
For an integer $w$ let $r,r'$ be positive upper bounds for $u$ in \eqref{eq:endpairs} when $v=w$, $z=-e$ and $i=k,k+2$, respectively, and let $r_0,r'_0$ be the corresponding bounds for $z=0$.
There are $k+a_e$ pairs of sum $-2e$ and $n-1$ pairs of sum zero in $\mathcal D\setminus\{-e\}$.
The count in Lemma~\ref{lem:pairs} gives
\begin{equation}\label{eq:endfirst}
\begin{aligned}
 {}[x^w]V(h+2,-e)&\ge\frac{a_e+1}{a_e+1+r}T_k(w),\qquad
 [x^w]V(h,-e)\ge\frac{a_e-1}{a_e-1+r'}T_{k+2}(w),\\
 T_k(w)&\le\frac{r'_0}{h-1+r'_0}T_{k+2}(w),\qquad
 u_{h+2}(w-e)\le\left(1+\frac{r_0}{h+1+r_0}\right)T_k(w).
\end{aligned}
\end{equation}
For $a_e=1$ the bound for $[x^w]V(h,-e)$ reduces to $[x^w]V(h,-e)\ge0$.
For the last bound, $u_{h+2}(w-e)=T_{k-1}(w-e)+T_{k-2}(w)$, and the pairs of sum zero give $T_{k-2}(w)\le r_0T_k(w)/(h+1+r_0)$.
To see that $T_{k-1}(w-e)\le T_k(w)$, let $S_i(v)$ count the $i$-element subsets of $\mathcal D\setminus\{\pm e\}$ of sum $v$.
Of the $k+a_e$ pairs of sum $2e$, none contains $e$ and at most one contains $-e$, so at least $k-1$ pairs remain in $\mathcal D\setminus\{\pm e\}$.
Separating the subsets according to the presence of $e$ and using the same counting argument, we find that $T_k(w)-T_{k-1}(w-e)=S_k(w)-S_{k-2}(w-2e)\ge0$.

\begin{proposition}\label{prop:comb}
Let $K,a,n$ be as in Theorem~\ref{thm:diff}, and for an integer $m$ let $w=2m+(h-1)^2-n^2$.
Suppose that $|w|\le n^2$ and let $y=\sqrt{n^2-|w|}$.
Then $[q^m]D_n\ge0$ under any of the following conditions.
\begin{itemize}
\item $K\ge39$ and $y^2\le Y^2+2K$, where $Y=2K^2/(3\log K)$.
\item $13\le K\le37$ and $y^2\le Y^2+2K$, where $Y=K^2/5$.
\item $K=11$ or $(K,\min\{a,K-a\})=(9,4)$, and in either case $y^2\le1024+K$.
\end{itemize}
\end{proposition}
\begin{proof}
By \eqref{eq:smallnD} we may assume that $n\ge K+h$.
The reflection in \eqref{eq:reverse} replaces $w$ by $-w$ and leaves $y$ unchanged, so we may further assume that $a\le h$.
Let $k=n-h-1$ and $e=d=K-2a$ in \eqref{eq:endfirst}.
Then $a_e=a$ and $R_0=V(h,-d)+V(h+2,-d)$ by \eqref{eq:blockdef}.
For pairs of sum $-2d$ in a $k$-element subset of sum $w$, \eqref{eq:endpairs} gives $y^2\ge(h+1+2u)^2-2du=(h+1)^2+(4a+2)u+4u^2$.
In particular $u\le y/2$, so that $(a+1)/(a+1+u)\ge2/(2+y/2)$.
From \eqref{eq:endfirst} we infer that $[x^w]R_0\ge2T_k(w)/(2+y/2)$ and $u_{h+2}(w-d)\le2T_k(w)$.

For $K=11$, $36+6u+4u^2\le1035$ implies $u\le15$, and for pairs of sum zero $(6+2u)^2\le1035$ gives $u\le13$.
Substituting these bounds into \eqref{eq:endfirst} gives $[x^w]R_0\ge(2/17)T_k(w)$ and $u_{h+2}(w-d)\le(1+13/19)T_k(w)$.
When $K=9$ and $a=4$, the bound for $k+2$ elements is $y^2\ge(h-1)^2+(4a-6)u+4u^2$.
With $y^2\le1033$ we may take $r=r'=15$ and $r_0=13$.
By \eqref{eq:endfirst}, $[x^w]R_0\ge(3/18)T_{k+2}(w)+(5/20)T_k(w)\ge(5/12)T_k(w)$ and $u_{h+2}(w-d)\le(1+13/18)T_k(w)$.
In this way we arrive at
\begin{equation}\label{eq:unit}
 [x^{w-d}]U_{h+2}\le b_*[x^w]R_0,\qquad
 b_*=\begin{cases}4.2&\text{if }K=9,\\14.4&\text{if }K=11,\\
 2+y/2&\text{if }K\ge13.\end{cases}
\end{equation}

For $s\ge1$ let $J=h-1+sK$ and $i=h+1+s$, so $J-i$ is positive and even.
In order to compare $U_J-U_{J+4}$ with $U_i$, we group the subsets of $\mathcal D$ according to which pairs $\{\pm(2\ell-1)\}$, $1\le\ell\le n$, contribute exactly one element and which element is chosen from each such pair.
We call the remaining $t$ pairs free.
Each free pair contributes either both of its elements or neither, and in either case its contribution to the sum is zero.
For a subset counted by $U_j$ we must take $(t-j)/2$ free pairs in full, so each group contributes $\mathcal B_j(t):=\binom t{(t-j)/2}$ to the corresponding coefficient of $U_j$, with zero for inadmissible lower indices.

For groups contributing to $u_J(w-sd)$, we have $sd\le J\le t$ and $t\equiv J\pmod 2$, while $|w-sd|\le n^2-t^2$ by \eqref{eq:endpairs} applied to the $n-t$ prescribed elements with $u=0$.
This implies that $t^2-t\le y^2\le1035$ for $K=9,11$, and $t^2-t\le Y^2+Y$ otherwise, by $2K\le Y$.
In either case $u=t+1\le U$, where $U=33$ for $K=9,11$ and $U=Y+2$ for $K\ge13$.
By the definition of $\mathcal B_j(t)$, we have
\[
 \frac{\mathcal B_J(t)-\mathcal B_{J+4}(t)}{\mathcal B_J(t)}
 =1-\frac{(t-J)(t-J-2)}{(t+J+2)(t+J+4)}
 =\frac{4(J+2)u}{(u+J+1)(u+J+3)}
\]
and for $j=J,J-2,\ldots,i+2$,
\[
 \frac{\mathcal B_j(t)}{\mathcal B_{j-2}(t)}=\frac{u-(j-1)}{u+(j-1)}
 <\exp\left(-\frac{j^2-(j-2)^2}{2u}\right)
\]
by the inequality $\log((1+v)/(1-v))>2v$ with $v=(j-1)/u\in(0,1)$.
Let $J_1=3(K-1)/2$ and $\rho=\exp(-K(K-3)/U)$.
Note that $J^2-i^2-2sK(K-3)=(s-1)(sK^2+2K-s-2)\ge0$.
Multiplying the inequalities for the successive quotients, we can bound $(\mathcal B_J(t)-\mathcal B_{J+4}(t))/\mathcal B_i(t)$ from above by
\[
 \frac{4(J+2)u}{(u+J+1)(u+J+3)}\exp(-sK(K-3)/u)
 \le\frac{4s(J_1+2)U}{(U+J_1+1)(U+J_1+3)}\rho^s.
\]
For the last inequality we have used $J\ge J_1$, $J+2\le s(J_1+2)$ and the fact that both $u/(u+v)$ for $v>0$ and $u^{-1}\exp(-sK(K-3)/u)$ are increasing for $0<u\le U<K(K-3)$.

If $\mathcal B_{J+4}(t)>0$, then $t\ge J+4$ and $t\equiv J\pmod2$, so that $\mathcal B_J(t)>0$ as well.
By $s-1$ applications of Lemma~\ref{lem:pairs} with $z=d$, we have $x^{sd}U_i\preceq x^dU_{h+2}$.
Summing over the groups and then over odd $s$, and applying \eqref{eq:block} and \eqref{eq:unit}, we arrive at
\begin{equation}\label{eq:oddtail}
 \sum_{\substack{s\ge1\\s\ {\rm odd}}}[x^w]R_s
 \le\frac{4b_*(J_1+2)U}{(U+J_1+1)(U+J_1+3)}
 \frac{\rho(1+\rho^2)}{(1-\rho^2)^2}\,[x^w]R_0.
\end{equation}

It remains to show that the factor in \eqref{eq:oddtail} is less than $1$.
For $K=9$ we have $\rho<0.195$, which gives an upper bound of $0.77$, and for $K=11$ we have $\rho<0.07$, giving an upper bound of $0.92$.
For $13\le K\le37$, write $v=1/K$.
Then $y\le Y+0.4$ and
\[
 \frac{y+4}{U}\le1+12v^2,\quad
 \frac{(U+J_1+1)(U+J_1+3)}{U^2}\ge(1+7v)^2,\quad
 \rho\le\ee^{-5+15v+50v^2}<0.029 .
\]
Here the second inequality follows from $\sqrt{(U+J_1+2)^2-1}\ge U+J_1+1.5$ and $(J_1+1.5)/U=7.5v/(1+10v^2)\ge7v$.
By substitution, the factor in \eqref{eq:oddtail} is bounded above by $1.004(3/v+1)(1+12v^2)\ee^{-5+15v+50v^2}/(1+7v)^2$.
This expression is logarithmically convex on $[1/37,1/13]$ and is less than $0.85$ at $1/37$ and less than $0.53$ at $1/13$.

Finally, for $K\ge39$, $2K/(3\log K)$ is increasing and exceeds $7$ at $K=39$.
It follows that $Y\ge7K$, $b_*\le0.51U$ and $4\cdot0.51(J_1+2)\le3.1K$.
As $2K/Y\le0.29$, we have $(K^2-3K)/(Y+2)\ge1.5(1-3.3/K)\log K$, so that
\[
 \rho\le K^{-3/2}\exp(4.95\log K/K)\le1.60K^{-3/2}<0.007,\qquad
 \frac{3.1K\rho}{(1-\rho)^2}\le\frac{3.1\cdot1.60}{\sqrt{39}\cdot0.993^2}<0.806.
\]
This completes the proof in view of \eqref{eq:blocks}.
\end{proof}

We next compare the initial coefficients of $D_n$ with those of its limit as $n\to\infty$.
The two new factors in $P_{n+1,K,a}(q)$ are congruent to $1$ modulo $q^{Kn+1}$, so the limit $H_{\infty,b}(q):=\lim_{n\to\infty}H_{n,b}(q)$ exists coefficientwise.
Let $D_\infty(q):=H_{\infty,1-h}(q)-q^{a-1}H_{\infty,h}(q)$.

\begin{proposition}\label{prop:stable}
Let $K=2h+1$ with $h\ge1$ and $1\le a<K$ with $\gcd(a,K)=1$.
Then $H_{\infty,1-h}(q)\succeq H_{\infty,h}(q)$ and $D_\infty(q)\succeq0$.
Moreover, for all $m\ge0$ and $n\ge m+h-1$, we have
\[
 [q^m]D_n=[q^m]D_\infty+
 \begin{cases}1&(a=1,\ n=m+h-1),\\0&\text{otherwise}.\end{cases}
\]
\end{proposition}
\begin{proof}
For $b=1-h,h$ let $d=K-2a$, $N=K^2$ and $v=(N+2Kb-d)/2$.
The inequalities $0<v<N$ ensure that only finitely many $r$ enter into each coefficient in \eqref{eq:gauss}.
For each such $r$ both sides of the rectangle tend to infinity with $n$.
Let $(z;q)_\infty=\prod_{i\ge0}(1-zq^i)$.
By letting $n\to\infty$ in \eqref{eq:gauss} and applying Jacobi's triple product identity, we have
\[
 H_{\infty,b}
 =\frac{\sum_{r\in\mathbb Z}(-1)^rq^{Nr(r-1)/2+vr}}{(q;q)_\infty}
 =\frac{(q^N;q^N)_\infty(q^v;q^N)_\infty(q^{N-v};q^N)_\infty}{(q;q)_\infty}.
\]
For the second equality we let $m\to\infty$ in \eqref{eq:finitejac} with base $q^N$ and $w=q^v$.
Each $q^N$-binomial coefficient tends to $1/(q^N;q^N)_\infty$.

Let $x=K-a$, $y=K+a$ and
\[
 A_i^*=\frac1{(1-q^{x+iN})(1-q^{N-x+iN})},\qquad
 B_i^*=\frac1{(1-q^{y+iN})(1-q^{N-y+iN})}\qquad(i\ge0).
\]
Let $P$ denote the generating function for partitions in which no part is congruent to $0,\pm x,\pm y$ modulo $N$.
The five classes are distinct, as $N$ is odd, $0<x<y$ and $x+y=2K<N$.
As $v=y$ for $b=1-h$ and $v=N-x$ for $b=h$, we have $H_{\infty,1-h}=P\prod_{i\ge0}A_i^*$ and $H_{\infty,h}=P\prod_{i\ge0}B_i^*$.
Replacing the $B_i^*$ successively by $A_i^*$, starting with $i=0$, we express $H_{\infty,1-h}-H_{\infty,h}$ as the sum over $i\ge0$ of
\[
 P\prod_{0\le j<i} A_j^*\, (A_i^*-B_i^*)\prod_{j>i}B_j^*,\qquad
 A_i^*-B_i^*=q^{x+iN}(1-q^{2a})(1-q^{K(K-2)})A_i^*B_i^*.
\]
Only finitely many summands contribute in each degree, as $x+iN\to\infty$.
Each summand contains $1/(1-q^K)$ from $P$, and $1/(1-q)$ from $P$ if $x>1$ or from $A_0^*$ if $x=1$.
Both $(1-q^{K(K-2)})/(1-q^K)$ and $(1-q^{2a})/(1-q)$ are finite geometric sums, whence $H_{\infty,1-h}\succeq H_{\infty,h}$.
Since the part $1$ is allowed in $H_{\infty,1-h}$, adjoining $a-1$ parts equal to $1$ shows that $H_{\infty,1-h}\succeq q^{a-1}H_{\infty,1-h}$.
Consequently,
\[
 D_\infty=q^{a-1}(H_{\infty,1-h}-H_{\infty,h})+
 (1-q^{a-1})H_{\infty,1-h}\succeq0.
\]

To compare $D_n$ with $D_\infty$ we put $j=|b+Kr|$ in \eqref{eq:gauss}.
For $r\ne0$ we have $j+|b|\ge K$ and $j-|b|\ge K|r|-2|b|\ge|r|$.
These inequalities imply $2e_r=j^2-b^2-dr\ge K(j-|b|)-(K-2)|r|\ge2(j-|b|)$.
In the particular case $b=h$, $a=1$, we have $-dr>0$ for $r<0$ and $j-h=Kr>r$ for $r>0$, giving $e_r>j-h$ for $r\ne0$.
For $r=0$ we have $e_0=j-|b|=0$.

Let $e=e_r$ for $b=1-h$ and $e=e_r+a-1$ for $b=h$.
If $n\ge m+h-1$ and $e\le m$, we have $m-e\le n-j$ except possibly for $a=1$, $b=h$, $r=0$ and $n=m+h-1$.
With this one exception, every partition of $m-e$ fits in the $(n-j)\times(n+j)$ rectangle.
In the exceptional case $n-h=m-1$.
For $m>0$ the only partition lost is the partition of $m$ into $m$ ones.
For $m=0$ we lose the empty partition, since $\qb{2n}{n-h}_q=0$.
The missing partition contributes the correction $+1$ in either case, as this term is subtracted in $D_n(q)$.
\end{proof}

We shall also need the following inequality for $q$-binomial coefficients,
\begin{equation}\label{eq:unimodal}
 [q^{m-1}]\qb rk_q\le [q^m]\qb rk_q
 \qquad(0\le k\le r,\ 1\le m\le k(r-k)/2).
\end{equation}
Consider a real inner product space with orthonormal basis $e_I$ indexed by the $k$-element subsets $I$ of $\{1,\ldots,r\}$.
For each integer $m$ let $V_m$ be the span of the $e_I$ with $\sum_{i\in I}i=m+k(k+1)/2$.
Subtracting $1,\ldots,k$ from the elements of $I$ in increasing order, as in the proof of \eqref{eq:finitejac}, we see that $\dim V_m=[q^m]\qb rk_q$.

We define $Re_I$ by replacing one $i\in I$ by $i+1$, where $i<r$ and $i+1\notin I$, and summing the resulting basis vectors with multipliers $\sqrt{i(r-i)}$.
Then $R$ maps $V_m$ into $V_{m+1}$, and its adjoint $S$ reverses each replacement with the same multiplier.
In $(SR-RS)e_I$ the contributions from two disjoint pairs of consecutive integers cancel, as the replacements can be made in either order.
If the pairs overlap, the second replacement is possible only when it reverses the first.
If $i,i+1\in I$, we can neither increase $i$ nor decrease $i+1$.
The two corresponding summands $i(r-i)$ cancel in the difference below, so that for $e_I\in V_m$ we have
\[
 (SR-RS)e_I=\sum_{i\in I}\big(i(r-i)-(i-1)(r-i+1)\big)e_I
 =\big(k(r-k)-2m\big)e_I.
\]
It follows that $\|Ru\|^2-\|Su\|^2=(k(r-k)-2m)\|u\|^2$ for $u\in V_m$.
Therefore, $R$ is injective on $V_m$ for $0\le m<k(r-k)/2$, which proves the unimodality in \eqref{eq:unimodal}.
By symmetry, \eqref{eq:unimodal} and $U_j(x)=x^{j^2-n^2}\qb{2n}{n-j}_{x^2}$ for $0\le j\le n$, $u_j(v)$ decreases weakly as $|v|$ increases in steps of two.

\begin{proposition}\label{prop:dends}
Let $K\in\{5,7,9\}$, $1\le a\le h$ and $n\ge K+h$, and let $m$ be an integer with $0\le m\le n^2-(h-1)^2$.
Let $w=2m+(h-1)^2-n^2$ and $y^2=n^2-|w|$.
Then $[q^m]D_n\ge0$ in the following cases.
\begin{itemize}
\item $K=9$ and $y^2\le574$.
\item $K=7$ and $y^2\le392$.
\item $K=5$, with $y^2\le173$ for $a=1$ or $y^2\le169$ for $a=2$.
\end{itemize}
\end{proposition}
\begin{proof}
Let $d=K-2a$ and $k=n-h-1$ as in the proof of Proposition~\ref{prop:comb}.
Since $(h-1+sK)^2-sd>y^2$ for $s\ge3$, we infer from \eqref{eq:block} that $[x^w]R_s=0$ for these $s$.
Therefore, in \eqref{eq:blocks} it suffices to show that $[x^w]R_0\ge[x^w]R_1$.
For any positive odd $e\le d$ with $|w+e|\le|w+d|$, we have $w+e\equiv w+d\pmod 2$, whence $u_j(w+e)\ge u_j(w+d)$ by \eqref{eq:unimodal} and symmetry.
Thus $[x^w]V(j,-d)\ge[x^w]V(j,-e)$, allowing us to use \eqref{eq:endfirst} with $e$.

We shall also need a lower bound for $[x^v]V(j+1,-1)$.
Let $v$ be an integer, let $j\ge1$ and $r\ge0$, and suppose that $(j+2u)^2-2u\le n^2-|v|$ implies $u\le r$ for all non-negative integers $u$.
Then we have
\begin{equation}\label{eq:neighbor}
 u_j(v)-u_{j+1}(v+1)\ge\frac{j}{j+2r}u_{j+1}(v-1).
\end{equation}
For $j\ge n$ we have $U_{j+1}=0$.
Otherwise let $e=1$ in $T_i(v)$.
By \eqref{eq:endpairs}, each subset counted by $T_{n-j}(v)$ contains at most $r$ pairs of sum $-2$ and at most $r$ pairs of sum zero.
In $\mathcal D\setminus\{-1\}$ there are $n-1$ pairs of sum $-2$ and $n-1$ pairs of sum zero.
In $\mathcal D\setminus\{\pm1\}$ there are at least $n-2\ge n-j-1$ pairs of sum $2$.
As in \eqref{eq:endfirst}, the left-hand side of \eqref{eq:neighbor} is bounded below by $jT_{n-j}(v)/(j+r)$ and $u_{j+1}(v-1)$ is bounded above by $(1+r/(j+r))T_{n-j}(v)$.

We group the subsets of $\mathcal D$ according to the pairs contributing a single element and the element chosen from each such pair, as in the proof of Proposition~\ref{prop:comb}.
Let $N_t$ count the groups of sum $w-d$ with $t$ free pairs and recall that $\mathcal B_j(t)=\binom t{(t-j)/2}$, with zero for inadmissible lower indices.
From $n-t\equiv w-d\pmod2$ we infer that $t\equiv h\pmod2$.
Together with $t^2\le n^2-|w-d|\le y^2+d$ this implies $t\le12$ for $K=5$, $t\le19$ for $K=7$ and $t\le24$ for $K=9$.
Writing $J=3h$, $i=h+2$ and $A(t)=\mathcal B_J(t)-\mathcal B_{J+4}(t)$, we have, by \eqref{eq:block},
\begin{equation}\label{eq:groupcount}
 [x^w]R_1\le\sum_t N_t A(t),\qquad u_i(w-d)=\sum_t N_t \mathcal B_i(t).
\end{equation}
For $t\ge J$ with $t\equiv J\pmod2$ and $v=t+2$ we have
\[
 \frac{A(t+2)\mathcal B_i(t)}{A(t)\mathcal B_i(t+2)}
 =\frac{(v+1)(v^2-i^2)}{(v-1)(v-J)(v+J+4)}.
\]
On the right, the numerator minus the denominator is the concave quadratic $-2v^2+(J(J+4)-i^2+4)v-J(J+4)-i^2$.
This quadratic is positive at $v=J+2$ and also at $v=12$ for $K=5$, $v=19$ for $K=7$ and $v=24$ for $K=9$.
Thus $A(t)/\mathcal B_i(t)$ increases as $t$ runs from $J$ to the indicated upper bound in steps of two.

For $K=5,7$ we obtain a sharper bound for $[x^w]R_1$ by comparing $N_t$ with $N_{t-4}$.
Negating the prescribed elements preserves the free pairs and changes the sum from $w-d$ to $d-w$.
Thus $N_t$ also counts the groups of sum $|w-d|$ with $t$ free pairs.
For such a group let $\mathcal I$ consist of the indices of the free pairs and $\mathcal J$ of the indices of the prescribed negative elements.
Subtracting the prescribed sum from $1+3+\cdots+(2n-1)$, we find that
\begin{equation}\label{eq:energy}
 \sum_{i\in\mathcal I}(2i-1)+2\sum_{j\in\mathcal J}(2j-1)
 = n^2-|w-d|\le y^2+d .
\end{equation}

For an integer $b\ge2$ let $z$ be the number of free pairs with indices at most $b$.
For $3\le i\le2b-1$ let $f_i$ count the representations of $i$ as an unordered sum of two distinct indices of these $z$ pairs.
Two distinct representations $i=i_1+i_2=i_3+i_4$ have no index in common.
We prescribe the positive elements of the pairs indexed by $i_1,i_2$ and the negative elements of those indexed by $i_3,i_4$.
Since $(2i_1-1)+(2i_2-1)=(2i_3-1)+(2i_4-1)$, the sum is still $|w-d|$, and we now have $t-4$ free pairs.
The resulting group is therefore counted by $N_{t-4}$.
The number of choices is
\begin{equation}\label{eq:forward}
 \sum_i f_i(f_i-1)\ge j\left(z(z-1)-(j+1)(2b-3)\right)\qquad(j=1,2,\ldots),
\end{equation}
where we have used $\sum_i f_i=\binom z2$ and summed $(f_i-j)(f_i-j-1)\ge0$ over $3\le i\le2b-1$.
For $b\ge14$ the first two and last two sums have $f_i\le1$, and the next two at either end have $f_i\le2$.
Retaining $(f_i-j)(f_i-j-1)$ at these sums adds $8$ for $j=2$ and $32$ for $j=3$ to \eqref{eq:forward}.

Among the pairs with indices at most $b$, exactly $\min\{b,n\}-z+4\le b-z+4$ elements are prescribed after the replacement.
Let $r$ be the smaller of the numbers of positive and negative elements so prescribed.
We first choose two prescribed elements of the less frequent sign, taking the positive sign in case of a tie.
If the sum of their indices is $i$, the pairs of prescribed elements of the opposite sign whose indices add up to $i$ are mutually disjoint.
This gives the upper bound
\begin{equation}\label{eq:backward}
 \binom r2\left\lfloor\frac{b-z+4-r}2\right\rfloor
\end{equation}
on the number of inverse choices.
Since two elements of each sign were prescribed, $r\ge2$ and at least $r-2$ indices not exceeding $b$ belonged to $\mathcal J$ before replacement.
In \eqref{eq:energy} the $t-z$ free indices exceeding $b$ contribute at least $(b+t-z)^2-b^2$.
The contribution of the indices not exceeding $b$ is at least $(z+r-2)^2+(r-2)^2$, since $z+r-2$ distinct odd numbers occur at least once and $r-2$ of them occur twice.
Combining these estimates gives
\begin{equation}\label{eq:switch}
 t^2+2(t-z)(b-z)+2(r-2)(z+r-2)\le n^2-|w-d|,\qquad 2r\le b-z+4.
\end{equation}
The resulting group has $z-4$ free pairs with indices at most $b$, so that distinct values of $z$ yield disjoint families of groups.
We can therefore compare \eqref{eq:forward} with \eqref{eq:backward} separately for each $z$ and add the inequalities.

\medskip\noindent
\textit{Case 1. $K=9$.}
For $e=d\le7$, \eqref{eq:endpairs} gives $(5+2u)^2-14u\le574$ for pairs of sum $-2d$ and $(5+2u)^2\le574$ for pairs of sum zero in a subset counted by $T_k(w)$.
Taking $r=10$, $r_0=9$ in \eqref{eq:endfirst}, we find that $[x^w]R_0\ge T_k(w)/6$ and $u_6(w-d)\le(1+9/14)T_k(w)$.
By \eqref{eq:groupcount} and the monotonicity of $A(t)/\mathcal B_6(t)$,
\[
 [x^w]R_1\le\frac{A(24)}{\mathcal B_6(24)}u_6(w-d)=\frac{245}{2584}u_6(w-d)
 \le\frac7{69}u_6(w-d)\le[x^w]R_0.
\]

\medskip\noindent
\textit{Case 2. $K=7$.}
Suppose first that $a\ge2$ or $w\ge-3$.
Let $e=d$ if $a\ge2$ and $e=1$ if $a=1$, so that $e\le3$ and $|w+e|\le|w+d|$.
By \eqref{eq:endpairs} we may take $(r,r',r_0,r'_0)=(8,9,7,8)$ in \eqref{eq:endfirst}, giving
\[
 [x^w]R_0\ge\left(\frac{a_e+1}{a_e+9}+
 \frac{a_e-1}{a_e+8}\frac{10}{8}\right)T_k(w),\qquad
 u_5(w-e)\le\frac{18}{11}T_k(w).
\]
For $a=2,3$, we conclude that $[x^w]R_0\ge(35/144)u_5(w-d)$.
For $a=1$ we have $a_e=3$ and $u_5(w-5)\le u_5(w-1)$ if $-3\le w\le0$.
If $a=1$ and $w\ge0$, Lemma~\ref{lem:pairs} and unimodality give
\[
 u_5(w-5)\le u_4(w)\le T_k(w)+u_5(w+1)\le T_k(w)+u_5(w-1).
\]
In either case $[x^w]R_0\ge(37/174)u_5(w-5)$ for $a=1$.
As $A(19)/\mathcal B_5(19)=11/52$, we conclude that $[x^w]R_1\le(11/52)u_5(w-d)\le[x^w]R_0$.

Suppose now that $a=1$ and $w<-3$.
Let $S_i(v)$ count the $i$-element subsets of $\mathcal D\setminus\{\pm5\}$ of sum $v$.
For $e=5$ we have $(4+2u)^2-10u\le392$ for $u$ pairs of sum $-10$ in a subset counted by $T_k(w)$.
Taking $r=8$ in \eqref{eq:endfirst} gives $[x^w]R_0\ge T_k(w)/5=(S_k(w)+S_{k-1}(w-5))/5$.
In $\mathcal D\setminus\{\pm5\}$ there are at least $k$ pairs of sum $10$ and $n-1$ pairs of sum zero.
For $u$ pairs of sum $10$ in a subset counted by $S_k(w)$, the condition $w<0$ gives $(4+2u)^2+10u\le y^2$, whence $u\le6$.
For $S_k(w)$ and $S_{k-1}(w-5)$, the inequalities $y^2<400$ and $n^2-|w-5|<400$ bound the number of whole pairs of sum zero by seven.
Distinguishing the four choices for $\pm5$ and applying Lemma~\ref{lem:pairs}, we have
\[
\begin{aligned}
 u_5(w-5)&=S_{k-1}(w-5)+S_{k-3}(w-5)+S_{k-2}(w-10)+S_{k-2}(w)\\
 &\le\left(1+\frac7{12}\right)S_{k-1}(w-5)+\left(\frac67+\frac7{11}\right)S_k(w).
\end{aligned}
\]
This gives $[x^w]R_0\ge(12/95)u_5(w-5)$.

For $j=10,12$ and $v=w-4$ we have $n^2-|v|\le388$, and $(j+2u)^2-2u\le388$ implies $u\le(18-j)/2$.
It follows from \eqref{eq:neighbor} that $u_j(w-4)-u_{j+1}(w-3)\ge ju_{j+1}(w-5)/18$.
In view of $|w+10|\le|w-4|$ and $|w-3|\le|w-5|$, symmetry and \eqref{eq:unimodal} now yield
\[
 [x^w]R_1\le u_9(w-5)-\tfrac59u_{11}(w-5)-\tfrac53u_{13}(w-5).
\]

We claim that $9N_{13}\ge91N_{17}$ and $N_{15}\ge200N_{19}$.
For $t=17$ and $b=22$ we have $n^2-|w-d|=y^2-5\le387$, whence $z\ge13$ by \eqref{eq:switch}.
We also infer from \eqref{eq:switch} that $r\le2$ for $z=13$, $r\le3$ for $z=14$ and $r\le4$ for $z\ge15$.
For $j=2$ the improved lower bounds in \eqref{eq:forward} are $74,126,182$, while the corresponding upper bounds in \eqref{eq:backward} are $5,12,18$.
The smallest of the three ratios $74/5,126/12,182/18$ is $91/9$.
For $t=19$, $b=14$, we have $z\ge13$ and $r=2$, so that $j=3$ gives at least $200$ replacements and the inverse, if it exists, is unique.

To see that $9N_{13}\ge91N_{17}$ and $N_{15}\ge200N_{19}$ suffice, let $F(t)=108\mathcal B_5(t)-855\mathcal B_9(t)+475\mathcal B_{11}(t)+1425\mathcal B_{13}(t)$.
For $t=5,7,\ldots,19$ the successive values of $F(t)$ are
\[
 108,\quad756,\quad3033,\quad8890,\quad18130,\quad6549,\quad-181492,\quad-1278111.
\]
In view of $91F(13)+9F(17)>0$ and $200F(15)+F(19)>0$, the two comparisons imply that $\sum_t N_tF(t)\ge0$.
Dividing by $855$ gives $[x^w]R_1\le(12/95)u_5(w-5)\le[x^w]R_0$.

\medskip\noindent
\textit{Case 3. $K=5$.}
We first consider the cases $a=1$ with $w\ge-2$ and $a=2$ with $w\ge0$.
We may take $e=1$ since $|w+d|\ge|w+1|$.
For $j=1,3$ and $u$ pairs of sum $-2$ in a subset counted by $T_{n-j}(w)$, we have $w+2u\le n^2-(j+2u)^2$.
This gives $(j+2u)^2+2u\le n^2-w\le177$, which implies $u\le5$ for $j=1$ and $u\le4$ for $j=3$.
For $j=1$ the number of whole pairs of sum zero does not exceed six.
Substitution into \eqref{eq:endfirst} gives
\[
 [x^w]R_0\ge\frac37 T_k(w)+\frac16 T_{k+2}(w)
 \ge\left(\frac37+\frac16\frac76\right)T_k(w).
\]
Let $S_i(v)$ count the $i$-element subsets of $\mathcal D\setminus\{-1,d\}$ of sum $v$.
In $\mathcal D$ there are $n-(d+1)/2$ pairs of sum $2d$ and $n-(d-1)/2$ of sum $d-1$.
Of the pairs of sum $2d$, none contains the centre $d$ and only one can contain $-1$.
Of those of sum $d-1$, only $\{-1,d\}$ is lost on removing $-1,d$.
There remain at least $n-3$ and $n-2$ pairs, respectively.
By $(3+2r)^2-6r\le173$, the number of whole pairs of either sum in a subset counted by $S_k(w)$ is bounded above by five.
Similarly $(4+2r)^2-2r\le176$ bounds the number of pairs of sum $d-1$ in a subset counted by $S_{k-1}(w-d)$ by four.
Distinguishing the four choices for $-1,d$ and using Lemma~\ref{lem:pairs}, we have
\[
 \begin{aligned}
 u_4(w-d)&=S_{k-1}(w-d)+S_{k-2}(w-2d)\\
 &\quad +S_{k-2}(w+1-d)+S_{k-3}(w+1-2d)\\
 &\le\left(1+\frac47\right)S_{k-1}(w-d)+\left(\frac56+\frac57\right)S_k(w)
 \le\frac{11}7 T_k(w).
 \end{aligned}
\]
Here we have used $T_k(w)=S_k(w)+S_{k-1}(w-d)$.
Combining the two bounds, we conclude that $[x^w]R_0\ge(157/396)u_4(w-d)$.

For $t=b=12$, \eqref{eq:switch} gives $z\ge8$ and $r\le3$, with $r=2$ if $z=8,9$.
For $z=8$, $z=9$ and $z\ge10$, the lower bounds in \eqref{eq:forward} with $j=1$ are $14,30,48$, and the upper bounds in \eqref{eq:backward} are $3,2,3$.
Comparing the bounds gives $3N_8\ge14N_{12}$.
For $t\le10$ we have $A(t)\le(11/30)\mathcal B_4(t)$.
Splitting $N_8=(N_8-14N_{12}/3)+14N_{12}/3$ in both sums in \eqref{eq:groupcount} and combining the second part with the contribution of $N_{12}$, we obtain
\[
 \begin{aligned}
 {}[x^w]R_1&\le
 \max\left\{\frac{11}{30},\frac{3\cdot208+14\cdot8}{3\cdot495+14\cdot28}\right\}u_4(w-d)\\
 &=\frac{736}{1877}u_4(w-d)\le[x^w]R_0.
 \end{aligned}
\]

Next let $a=2$ and $w<0$.
For $e=1$, we may take $(r,r',r_0,r'_0)=(5,6,5,6)$ by \eqref{eq:endpairs}.
As $u_4(w-1)\le(1+5/8)T_k(w)$, \eqref{eq:endfirst} gives $[x^w]R_0\ge(\frac38+\frac17\frac76)T_k(w)\ge\frac13u_4(w-1)$.
For $j=7,9$, the inequality $(j+2u)^2-2u\le169$ implies $u\le(13-j)/2$.
Thus \eqref{eq:neighbor} at $v=w$ gives $u_j(w)-u_{j+1}(w+1)\ge ju_{j+1}(w-1)/13$.
Using $|w+2|\le|w|$ and $|w+1|\le|w-1|$ together with symmetry and \eqref{eq:unimodal}, we conclude that
\[
 [x^w]R_1\le u_6(w-1)-\tfrac7{13}u_8(w-1)-\tfrac{22}{13}u_{10}(w-1).
\]
Now $13\mathcal B_4(t)-39\mathcal B_6(t)+21\mathcal B_8(t)+66\mathcal B_{10}(t)$ takes the values $13,39,73,81,33$ at $t=4,6,\ldots,12$.
Multiplying by $N_t$ and summing over $t$ gives $[x^w]R_1\le u_4(w-1)/3\le[x^w]R_0$.

Finally, let $a=1$ and $w\le-3$, so that $2m+1=y^2\le173$.
Since $|w+6|\le|w|$ and $|w-3|\ge|w+3|$, symmetry and \eqref{eq:unimodal} imply $u_7(w+6)\ge u_7(w)$ and $u_8(w-3)\le u_8(w+3)$.
Thus $[x^w]R_1\le[x^{w-3}]V(7,-3)+[x^{w+3}]V(9,-3)$.
It remains to compare the right-hand side with $[x^w]V(4,-3)\le[x^w]R_0$.
To this end, we introduce the following generating functions.
For $p\ge0$ and $j\in\mathbb Z$ let
\[
 \mathcal A_p(z,q)=\prod_{i=1}^p(1+zq^i)(1+z^{-1}q^i),\qquad
 P_{p,j}=[z^j]\mathcal A_p-[z^{j+2}]\mathcal A_p.
\]
For $p=n-2$ the change of variables $u\mapsto(u+3)/2$ maps $\mathcal D\setminus\{-3\}$ onto $\{\pm1,\ldots,\pm p\}\cup\{p+1,p+2,p+3\}$.
For an $i$-element subset of sum $v$ the new sum plus $p(p+1)/2$ is $(v+3i+p(p+1))/2$.
For each pair $\{\pm l\}$ the choices of $-l$ alone, neither element, both elements, or $l$ alone correspond to $1,zq^l,z^{-1}q^l,q^{2l}$, respectively.
If the transformed subset intersects $\{p+1,p+2,p+3\}$ in $I$, the generating function for the adjusted sums is therefore $q^{\sum_{u\in I}u}[z^{p-i+|I|}]\mathcal A_p(z,q)$.

In $[x^v]V(j,-3)$ the two cardinalities in Lemma~\ref{lem:pairs} are $i=n-j+1$ and $i-2$, with sums $v$ and $v+6$.
The adjusted sums coincide, so the difference involves $P_{p,p-i+|I|}$.
Negative cardinalities and degrees contribute zero.
In particular, $V(9,-3)=0$ for $n=7$.
For $(j,v)=(4,w),(7,w-3),(9,w+3)$ the adjusted sums are $m-3,m-9,m-9$ and the values of $p-i$ are $1,4,6$, respectively.
For each $I$ let $j=1+|I|$ be the second index of $P_{p,j}$ in the contribution from $V(4,-3)$ and let $l=m-3-\sum_{u\in I}u\le83$, the case $l<0$ being trivial.
It suffices, therefore, to prove
\begin{equation}\label{eq:tenpairs}
 [q^l]\big(P_{p,j}-q^6(P_{p,j+3}+P_{p,j+5})\big)\ge0
 \qquad(p\ge0,\ j\ge1,\ 0\le l\le83).
\end{equation}

For $p\ge1$ we have the recurrence
\[
 P_{p,j}=(1+q^{2p})P_{p-1,j}+q^p(P_{p-1,j-1}+P_{p-1,j+1}),
\]
which, for $j\ge2$, reduces \eqref{eq:tenpairs} to the corresponding inequalities with $p$ replaced by $p-1$ and $j$ by $j,j-1,j+1$.
Since $P_{0,j}=0$ for $j\ge1$, we are left with the case $j=1$ for arbitrary $p$.

We retain the first $r=\min\{p,10\}$ pairs of factors of $\mathcal A_p$ and expand each of the others as $1+(z+z^{-1})q^i+q^{2i}$.
If the middle term is chosen $t$ times, these factors contribute at least $rt+t(t+1)/2$ to the degree.
For $0\le r\le10$ and $t\ge0$ let $F_{r,t}$ be the polynomial in parentheses in \eqref{eq:tenpairs} for $j=1$ with $\mathcal A_p$ replaced by $(z+z^{-1})^t\mathcal A_r$.
By the binomial theorem,
\begin{equation}\label{eq:Frec}
 \begin{aligned}
 F_{0,t}&=\mathcal B_1(t)-\mathcal B_3(t)-q^6(\mathcal B_4(t)-\mathcal B_8(t)),\\
 F_{r,t}&=(1+q^{2r})F_{r-1,t}+q^r F_{r-1,t+1}\qquad(r\ge1).
 \end{aligned}
\end{equation}
For $r<10$ we need only $F_{r,0}$, and for $r=10$ only the coefficients of $F_{10,t}$ up to degree $83-10t-t(t+1)/2$.

Let $L_{r,t}=83-rt-t(t+1)/2$ and $H_{r,t}=(10-t)r-18$.
We prove by induction on $r$, $0\le r\le10$, that
\[
 [q^l]F_{r,t}\ge0\qquad
 \begin{cases}
  0\le l\le83 &(t=0),\\
  0\le l\le\min\{L_{r,t},H_{r,t}\} &(t\ge1).
 \end{cases}
\]
For $r=0$ we have only $F_{0,0}=0$ to check.
For the induction step we note that
\[
 L_{r-1,t}\ge L_{r,t},\qquad L_{r-1,t+1}+r=L_{r,t},\qquad
 H_{r-1,t+1}+r=H_{r-1,t}+1.
\]
Consequently, for $r\ge1$, $t\ge1$ and $l\le\min(L_{r,t},H_{r-1,t})$ all three contributions in \eqref{eq:Frec} are non-negative by induction.
For $t=0$ the first two are non-negative throughout, and the third is non-negative if $l\le H_{r-1,1}+r=10r-27$.

To reduce the number of coefficients to be checked, we consider the subtraction involving $z^4,z^8$ in $(z+z^{-1})^t\prod_{i=1}^r(1+(z+z^{-1})q^i+q^{2i})$.
Let $b=\binom{5-t}{2}$ if $t\le4$ and $b=t\bmod 2$ if $t\ge5$.
A choice of $u$ middle terms can contribute to $z^4$ or $z^8$ only if $t+u$ is even and $t+u\ge4$, so that the sum of their indices is at least $b$.
By symmetry the degree in $q$ before multiplication by $q^6$ does not exceed $r(r+1)-b$.
The part without $-q^6$ has non-negative coefficients by $\mathcal B_1(v)\ge\mathcal B_3(v)$ for every $v$.
It remains to check the following intervals intersected with $[6+b,6+r(r+1)-b]$,
\[
\begin{cases}
 10r-27<l\le83 & t=0,\\
 H_{r-1,t}<l\le\min(L_{r,t},H_{r,t})& t\ge1.
\end{cases}
\]
For $r<4-t$ there is no subtraction.
Moreover, if $t\ge7$, then either $r\le7$ and $H_{r,t}\le3$, or $r\ge8$ and $L_{r,t}<0$.

For each pair $(r,t)$ the table lists the minimum of $[q^l]F_{r,t}$ over the integers $l$ in the indicated intersection, with a dash for an empty intersection.
For $r\le3$ the intervals are empty.
The last column counts the pairs $(t,l)$ checked for each $r$.
\[
\begin{array}{|r|r|r|r|r|r|r|r|r|}\hline
 r\backslash t&0&1&2&3&4&5&6&\text{number of pairs }(t,l)\\\hline
4&1&0&5&9&18&-&-&19\\\hline
5&1&0&4&22&29&36&-&34\\\hline
6&1&1&2&29&90&60&64&41\\\hline
7&1&0&1&67&238&215&98&48\\\hline
8&1&10&14&153&546&567&282&54\\\hline
9&3&32&38&399&1298&1377&-&51\\\hline
10&113&119&402&2183&-&-&-&27\\\hline
\end{array}
\]
By \eqref{eq:Frec}, for $r\ge1$ we obtain $[q^l]F_{r,t}$ by adding the coefficients of $q^l$ and $q^{l-2r}$ in $F_{r-1,t}$ to that of $q^{l-r}$ in $F_{r-1,t+1}$, taking the coefficients of negative powers of $q$ to be zero.
All non-empty intervals in the table satisfy $r+t\le14$ and $l\le83$, and neither $r+t$ nor $l$ increases in passing to the terms on the right of the recurrence.
For instance, the interval for $(r,t)=(10,1)$ is $64\le l\le72$.
At the right endpoint the recurrence gives
\[
 [q^{72}]F_{10,1}=[q^{72}]F_{9,1}+[q^{52}]F_{9,1}+[q^{62}]F_{9,2}
 =-16+351-216=119.
\]
For $t=1$ the three zero minima in the table are attained at $(r,l)=(4,18),(5,27),(7,45)$.
The table comprises $274$ comparisons apart from the additions in the recurrence.
All the minima are non-negative, which completes the induction.

For $t\ge1$ we have $H_{10,t}-L_{10,t}=t(t+1)/2-1\ge0$, so that the induction proves \eqref{eq:tenpairs} for $j=1$.
The recurrence for $P_{p,j}$ now gives \eqref{eq:tenpairs} for all $j\ge1$, completing the proof.
\end{proof}

\section{Integral representation and estimates for the product}\label{sec:integral}

The purpose of this section is to derive an integral representation for $[q^m]D_n(q)$ and to locate the saddle point.
In view of \eqref{eq:difference}, we have to estimate $c_{\nu_{1-h}+Km}+c_{\nu_h+K(m-a+1)}$.
It will be convenient to divide the arithmetic mean of the two indices by $K$.
Let $d:=K-2a$, $\delta:=a/K$, $\lambda:=1/2-\delta$ and
\begin{equation}\label{eq:mu}
 v=\nu_{1-h}+Km,\qquad
 \mu=v/K+\lambda=m+(h-1)^2/2+h\lambda .
\end{equation}
Note that $\nu_h+K(m-a+1)=v+d$ and $(v+d)/K=\mu+\lambda$.
Consequently, $[q^m]D_n(q)=(-1)^{1-h}(c_v+c_{v+d})$.
Under the substitution $(a,m)\mapsto(K-a,n^2-(h-1)^2-m)$ the value of $[q^m]D_n(q)$ is unchanged by \eqref{eq:reverse}, whereas $\mu$ is replaced by $n^2-\mu$.
We may therefore restrict the integral estimates to $0<\mu\le n^2/2$.
For $K=5,7,9,11$ the combinatorial estimates cover $\mu\le85,194,285,512$, respectively.
For $K\ge13$ we are left with $2\mu>Y^2+K>1024$ by Proposition~\ref{prop:comb} (see the proof of Proposition~\ref{prop:dprior}).
Unless otherwise stated, we assume $\mu>512$ in the estimates of Sections~\ref{sec:integral}--\ref{sec:conclusion}.
For $K=7,9$ we use the ranges in \eqref{eq:unirange}, and for $K=5$ those in Section~\ref{sec:direct}.

Here and in the subsequent sections, terminating decimals in inequalities represent rational numbers.
For the numerical estimates we use the Taylor polynomials for the exponential, sine and cosine, reducing the arguments to $[-1,1]$ by successive halvings.
On this interval the error in truncating each of the three Maclaurin series at order $j$ does not exceed $3/(j+1)!$.
The error in truncating the power series for $\log((1+v)/(1-v))$ after the term of degree $2j+1$ can be bounded above by $2|v|^{2j+3}/((2j+3)(1-v^2))$ for $|v|<1$.
For the inverse tangent one may use the alternating series after halving the angle, and for $\pi$ the identity $\pi=16\arctan(1/5)-4\arctan(1/239)$.

In order to separate the residue classes, let $\ii:=\sqrt{-1}$, $\ang:=\pi/K$, $c:=\cos\ang$, $h_j:=j-1/2$ for $j\ge1$, and define
\begin{equation}\label{eq:angularproduct}
 \cT=\{\theta\in(-\pi,\pi]:\ee^{\ii K\theta}=-1\},\qquad
 F_\theta(z)=\prod_{j=1}^n\prod_{\eps=\pm1}
 \big(1+\ee^{\ii\eps\theta-(h_j-\eps\lambda)z}\big).
\end{equation}
For $j\ge1$ and $\eps=\pm1$ let $\xi=\xi_{j,\eps}:=h_j-\eps\lambda$.
Unless otherwise indicated, both $\sum_{j,\eps}$ and $\sum_\xi$ extend over $1\le j\le n$ and $\eps=\pm1$.
For real $t$, the modulus of each factor in $F_\theta(t)$ increases with $\cos\theta$.
In particular, the maximum of $|F_\theta(t)|$ over $\cT$ is attained at $\theta=\pm\ang$.
We choose $t\ge0$ so as to minimize $\ee^{\mu t}|F_{\ang}(t)|$.
Taking the logarithmic derivative with respect to $t$, we arrive at the saddle point equation
\begin{equation}\label{eq:saddle}
 \mu=-\frac{\mathrm d}{\mathrm dt}\log |F_{\ang}(t)|
 =\sum_{j,\eps} \xi\frac{\rho(c+\rho)}{1+2c\rho+\rho^2},
 \qquad \rho=\ee^{-t\xi}.
\end{equation}
At $t=0$ the right-hand side of \eqref{eq:saddle} is $\tfrac12\sum_{j,\eps}\xi=n^2/2$, whereas it tends to $0$ as $t$ tends to infinity.
Moreover, $\rho$ decreases strictly with $t$ for each $\xi$, and
\[
 \frac{\mathrm d}{\mathrm d\rho}\frac{\rho(c+\rho)}{1+2c\rho+\rho^2}
 =\frac{c+2\rho+c\rho^2}{(1+2c\rho+\rho^2)^2}>0.
\]
Therefore, for $0<\mu\le n^2/2$, \eqref{eq:saddle} has a unique solution.
The logarithmic derivative of $\ee^{\mu t}|F_{\ang}(t)|$ is $\mu$ minus the sum in \eqref{eq:saddle}.
It changes sign from negative to positive there if $\mu<n^2/2$, and is positive for $t>0$ if $\mu=n^2/2$.
In either case the minimum is attained at this solution.

For the solution $t$ of \eqref{eq:saddle} let
\begin{equation}\label{eq:lscale}
 l:=\min\{n/2,1/t\},\qquad p:=lt,\qquad L:=n/l,
\end{equation}
where $1/t=\infty$ for $t=0$.
Then $0\le p\le1$, $L\ge2$ and either $L=2$ or $p=1$.
For $j\ge1$ and $\eps=\pm1$ let $u_{j,\eps}=\xi_{j,\eps}/l$.
For $u\ge0$ let $w(u)=1/(\cosh(pu)+c)$ and define, with $u=u_{j,\eps}$ in the sums,
\begin{equation}\label{eq:momdef}
 W=\frac12\sum_{j,\eps}w(u),\quad
 B=\frac1{2l}\sum_{j,\eps}u^2w(u),\quad B_4=\frac1{2l}\sum_{j,\eps}u^4w(u).
\end{equation}
The sum $W$ will be used to compare the contributions from different angles, while $B$ and $B_4$ enter into the estimates at each of these angles.
For $|y|\le\pi$ let
\begin{equation}\label{eq:xscale}
 z=t-\ii y,\qquad \sigma=l\sqrt{lB},\qquad x=\sigma y,\qquad X=|x|,\qquad M=l|y|=\frac{X}{\sqrt{lB}}.
\end{equation}
We claim that
\begin{align}
 \frac{2\pi K\sigma\ee^{-\mu t}}{|F_{\ang}(t)|}[q^m]D_n(q)
 &=\sum_{\theta\in\cT}\int_{-\pi\sigma}^{\pi\sigma}f_\theta(x)\dd x,\label{eq:integral}\\
 f_\theta(x)&=\ee^{-\ii\mu y}
 \big(\ee^{-\lambda z+\ii(h-1)\theta}+\ee^{\lambda z+\ii(h+1)\theta}\big)
 \frac{F_\theta(z)}{|F_{\ang}(t)|}.\notag
\end{align}
In order to verify \eqref{eq:integral}, consider the contribution of a pair of subsets $I,J$ as in Section~\ref{sec:subsets}.
If the corresponding exponent is $v'$, this contribution to $\ee^{-\ii b\theta}F_\theta(z)$ is $\ee^{\ii(|I|-|J|-b)\theta-zv'/K}$.
Averaging over $\cT$ selects $|I|-|J|=b+Kr$, or equivalently $v'\equiv ab\pmod K$, with sign $(-1)^r=(-1)^{|I|+|J|+b}$.
For $b=1-h$ we multiply by $\ee^{(\mu-\lambda)z}$, and for $b=h$ by $\ee^{(\mu+\lambda)z}$.
The remaining exponential factors are $\ee^{(v-v')z/K}$ and $\ee^{(v+d-v')z/K}$, respectively.
In either case the multiplier of $z$ is an integer, so the integral over $-\pi\le y\le\pi$ is $2\pi$ if this integer is zero and vanishes otherwise.
On subtracting the two integrals, making use of $-\ee^{-\ii h\theta}=\ee^{\ii(h+1)\theta}$ and substituting $x=\sigma y$, we arrive at \eqref{eq:integral}.
Note that $f_{-\theta}(-x)=\overline{f_\theta(x)}$, where the angles are taken modulo $2\pi$.
We can therefore replace $f_\theta(x)$ by its real part in the sum of integrals.

The following estimates relate the saddle point in \eqref{eq:saddle} to the range of Proposition~\ref{prop:comb}.
\begin{lemma}\label{lem:moments}
Let $l$ be as in \eqref{eq:lscale} and $W,B,B_4$ as in \eqref{eq:momdef}.
For $512<\mu\le n^2/2$ we have
\begin{gather}
 l\ge16,\qquad\mu\le2l^2,\qquad
 2\mu\le(1+c)^2(W+1/(6l))^2+0.75,\label{eq:scale}\\
 0.76l\le W\le1.35l,\qquad 0.785\le B\le4.1,\qquad
 B_4/B\le15.2,\qquad B_4/B^2\le5.6,\label{eq:moments}\\
 \frac1{2l}\sum_{j,\eps:\,u\le2}u^2w(u)\ge0.719.\label{eq:trunc}
\end{gather}
For $l\ge128$ the right-hand side of \eqref{eq:trunc} can be replaced by $0.76$.
\end{lemma}
\begin{proof}
We first show that $\mu\le2l^2$ and $l\ge16$.
For $l=n/2$ both inequalities follow immediately from $512<\mu\le n^2/2$.
For $l=1/t$, we note that $(1+\rho)(c+\rho)\le1+2c\rho+\rho^2$, so that the summand in \eqref{eq:saddle} can be bounded above by $\xi/(1+\ee^{t\xi})$.

For either choice of the sign, $u_{j,\eps}$ belongs to $[(j-1)/l,j/l]$.
On each interval the error in replacing the integral of $f$ by $f(u_{j,\eps})/l$ is bounded by the difference between the supremum and infimum of $f$ there, divided by $l$.
For $f\ge0$ these differences sum to at most $\sup f$ if $f$ is monotone and $2\sup f$ if $f$ first increases and then decreases.
Both estimates extend to integrable functions of the same type on $[0,\infty)$.
Now $u/(1+\ee^u)$ is unimodal with maximum smaller than $1/\ee$, and is bounded above by $u(\ee^{-u}-\ee^{-2u}/2)$.
Integrating the latter function and including the error for both signs, we find that $\mu\le7l^2/4+4l/\ee$.
The right-hand side is increasing and is smaller than $512$ at $l=16$.
This implies $l>16$ in the case $l=1/t$, and $7l^2/4+4l/\ee\le2l^2$ for $l\ge16$.

For the other estimates we make use of the symmetry of the two points in each interval of length $1/l$.
More precisely, for a twice continuously differentiable function $f$ on $[0,L]$ we claim that
\begin{equation}\label{eq:quad}
 \left|\frac1{2l}\sum_{j,\eps}f(u)-\int_0^L f(u)\dd u\right|
 \le\frac1{8l^2}\int_0^L|f''(u)|\dd u.
\end{equation}
To see this, we rescale each interval to $[0,1]$.
For a convex function the mean of its values at two points symmetric about $1/2$ lies between its value at the midpoint and the mean of its values at the endpoints.
The mean at the two symmetric points equals the integral for linear functions.
By $f(x)=f(0)+xf'(0)+\int_0^1\max\{x-v,0\}f''(v)\dd v$, it therefore suffices to estimate the error for $\max\{x-v,0\}$ with $0\le v\le1$.
For this function we obtain $v(1-v)/2$ and $-\min\{v,1-v\}^2/2$ on subtracting the integral from the mean of the endpoint values and from the midpoint value, respectively.
Neither error exceeds $1/8$ in absolute value.
On going back to the original intervals and summing, we obtain \eqref{eq:quad}.

For $1/2\le r\le1$ and $s\ge0$ let
\begin{equation}\label{eq:wgdef}
 w_r(s)=\frac1{\cosh s+r},\qquad g_r(s)=1-\frac{\sinh s}{\cosh s+r}.
\end{equation}
Then $w(u)=w_c(pu)$ and $\mu/l^2=\sum_{j,\eps} u g_c(pu)/(2l)$.
Note that $-w_c'(s)=\sinh s/(\cosh s+c)^2$ is unimodal and bounded by $w_c(s)\le2/3$.
Moreover, $g_c'\le0$, $g_c''\ge0$ and $g_c(0)=1$.
From these observations we infer that
\[
 \int_0^\infty |w_c''(s)|\dd s\le4/3,\qquad
 \int_0^\infty |(s g_c(s))''|\dd s\le\int_0^\infty (-2g_c'(s)+s g_c''(s))\dd s=3.
\]
From \eqref{eq:quad} we infer that
\begin{equation}\label{eq:quaderrors}
 \left|W-l\int_0^L w(u)\dd u\right|\le\frac1{6l},\qquad
 \left|\mu-l^2\int_0^L u g_c(pu)\dd u\right|\le\frac38.
\end{equation}
The inequalities $w(u)\ge w_1(u)$ and $\int_0^2 w_1(s)\dd s=\tanh 1>0.7615$ now give $W/l\ge0.76$.
For the upper bound, we use $w(u)\le2/3$ if $L=2$, and $w_c(u)\le 2w_1(u)/(1+c)$ and $\int_0^\infty w_1(u)\dd u=1$ if $p=1$.
In both cases $\int_0^L w(u)\dd u\le4/3$, so that $W\le1.35l$.

In order to prove the last inequality in \eqref{eq:scale}, it suffices to show that $2\int_0^L u g_c(pu)\dd u\le(1+c)^2(\int_0^L w(u)\dd u)^2$.
For $p=0$ we have equality.
For $p>0$ this amounts to $2\int_0^z s g_c(s)\dd s\le(1+c)^2(\int_0^z w_c(s)\dd s)^2$ at $z=pL$.
Subtracting the left-hand side from the right-hand side and differentiating with respect to $z$, we obtain $2w_c(z)H(z)$, where $H(z)=(1+c)^2\int_0^z w_c(s)\dd s-z(c+\ee^{-z})$.
For $0\le z\le1$, $H'(z)=(1+c)^2w_c(z)-c+(z-1)\ee^{-z}\ge z-(\cosh z-1)\ge0$.
On $[1,2]$, by unimodality and comparison at the endpoints,
\[
 (1+c)^2\sinh z/(\cosh z+c)^2\ge2.25\sinh z/(\cosh z+0.5)^2>0.44.
\]
On the other hand, $(2-z)\ee^{-z}\le1/\ee$ for $1\le z\le2$ and $(2-z)\ee^{-z}\le0$ for $z\ge2$.
Therefore, $H''(z)=-(1+c)^2\sinh z/(\cosh z+c)^2+(2-z)\ee^{-z}<0$ for $z\ge1$.
Together with $H(0)=0$, $H(1)>0$ and $H(z)\to-\infty$, this shows that $H$ changes sign exactly once on $(0,\infty)$, from positive to negative.
The two sides of the desired inequality agree at zero, so we need only compare their limits at infinity.

For $c\le r<1$ let $\alpha=\arccos r$.
The substitution $v=\tanh(s/2)$ yields $\int_0^\infty w_r(s)\dd s=\alpha/\sin\alpha$.
The bound $2s\ee^{-s}$ for $-s w_r'(s)$ allows us to differentiate under the integral sign.
Integrating by parts, we find that
\[
 \frac{\mathrm d}{\mathrm dr}\int_0^\infty s g_r(s)\dd s
 =-\int_0^\infty s w_r'(s)\dd s=\alpha/\sin\alpha .
\]
For $r=1$ the integral of $s g_1(s)=2s/(1+\ee^s)$ is $\pi^2/6$ by expansion in powers of $\ee^{-s}$.
Integrating with respect to $r$ from $c$ to $1$ and substituting $r=\cos\alpha$, we conclude that $\int_0^\infty s g_c(s)\dd s=\pi^2/6-\ang^2/2$.
Comparing this with $(1+c)^2(\ang/\sin\ang)^2+\ang^2=\ang^2/\sin^2(\ang/2)\ge4>\pi^2/3$ completes the proof of \eqref{eq:scale}.

We estimate $B$ by comparing the sum with $I(z)=\int_0^z u^2w_1(u)\dd u$.
For $u>0$ the expansion of $2\ee^{-u}/(1+\ee^{-u})^2$ yields $w_1(u)=2\sum_{k\ge1}(-1)^{k-1}k\ee^{-ku}$.
After multiplication by $u^2$, the sum of the integrals of the absolute values is $4\sum_{k\ge1}1/k^2<\infty$.
We may therefore integrate term by term to get
\begin{equation}\label{eq:Iseries}
 I(\infty)=4\sum_{k\ge1}\frac{(-1)^{k-1}}{k^2}=\frac{\pi^2}3,\qquad
 I(\infty)-I(z)=2\sum_{k\ge1}(-1)^{k-1}\ee^{-kz}
 \left(z^2+\frac{2z}k+\frac2{k^2}\right).
\end{equation}
From the fifth and fourth partial sums of the alternating series in \eqref{eq:Iseries} at $z=2$ we infer that $0.796<I(2)<0.8$.
For $z=5$ the first term yields $I(5)\ge\pi^2/3-74\ee^{-5}>2.79$.
On $[0,L]$ we have $\int_0^L u^2w(u)\dd u\le4$, by comparison with $(2/3)u^2$ when $L=2$ and $2u^2\ee^{-u}$ when $p=1$.
Using $|w''|\le w$ and $w'\le0$ and integrating by parts, we find that $\int_0^L|(u^2w(u))''|\dd u\le6\int_0^Lw(u)\dd u+\int_0^L u^2w(u)\dd u\le12$.
From \eqref{eq:quad} we now infer that $|B-\int_0^L u^2w(u)\dd u|\le1.5/l^2$ and, in particular, $I(L)-1.5/l^2\le B\le4+1.5/l^2$.
For \eqref{eq:trunc} the first $\lfloor2l\rfloor$ intervals cover $[0,\lfloor2l\rfloor/l]$ and $u^2w_1(u)\le2u^2\ee^{-u}<1.083$.
This yields the lower bound $I(2)-1.5/l^2-1.083/l$.

We now turn to the quotient $B_4/B$.
This is the weighted average of $u^2$ with weights $u^2w(u)$.
For $u=u_{j,\eps}$ and $v=u_{k,\eps'}$, the monotonicity of $w$ implies $u^2v^2(u^2-v^2)(w(u)-w(v))\le0$.
Summing over these pairs and applying \eqref{eq:quad} to $u^4$ and $u^2$, we get
\begin{equation}\label{eq:ratiofour}
 \frac{B_4}{B}\le\frac{\sum_{j,\eps}u^4}{\sum_{j,\eps}u^2}
 \le\frac{L^5/5+L^3/(2l^2)}{L^3/3-L/(4l^2)}
 \le0.602L^2 .
\end{equation}
For $p=1$ we can further extend both sums defining $B_4/B$ to all $j\ge1$.
Every additional value of $u$ exceeds $L$, so that the weighted average increases.
Comparing $u^4w(u)$ with $2u^4\ee^{-u}$ and using the estimate for unimodal functions, we see that the numerator of this extended quotient, with the factor $1/(2l)$ included, does not exceed $48+4\cdot4^4\ee^{-4}/l$.
The denominator is bounded below by $\pi^2/3-1.5/l^2$.
We conclude that $B_4/B\le15.2$, which also follows directly from \eqref{eq:ratiofour} for $L=2$.

For $L\ge5$ we have $B\ge I(5)-1.5/l^2>2.78$ and $B_4/B^2<5.6$.
For $2\le L\le5$, the derivative of $I(z)-0.108z^2$ is $z(zw_1(z)-0.216)$.
Note that $z\tanh(z/2)>1$ for $z\ge2$, so that $zw_1(z)$ decreases on $[2,5]$.
Therefore, the minimum of $I(z)-0.108z^2$ on $[2,5]$ is attained at an endpoint and exceeds $0.08$.
This gives $B\ge0.108L^2$, and the proof is completed by using \eqref{eq:ratiofour} to get $B_4/B^2\le0.602/0.108<5.6$.
\end{proof}

The estimates \eqref{eq:quad}, \eqref{eq:quaderrors} and $|B-\int_0^L u^2w(u)\dd u|\le1.5/l^2$ hold for $0<\mu\le n^2/2$, as does the last inequality of \eqref{eq:scale}.
Note also that $l\ge128$ implies $\mu>512$.
In fact, $n\ge256$ and $t\xi\le1$ for $1\le j\le128$, so that $g_c(t\xi)\ge1-\tanh 1>1/5$ and $\mu>\tfrac1{10}\sum_{j=1}^{128}\sum_{\eps=\pm1}\xi_{j,\eps}=128^2/10$.

We next bound $|F_\theta(z)|$ throughout the range of integration.
Let
\begin{equation}\label{eq:EJdef}
 E=\tfrac12\sum_{j,\eps}w(u)(1-\cos(\xi y)),\qquad
 J=\tfrac12\sum_{j,\eps}\eps w(u)\sin(\xi y),\qquad
 \mathcal L_\theta=\log\frac{|F_\theta(z)|}{|F_{\ang}(t)|}.
\end{equation}
We allow $\log 0=-\infty$ in upper estimates.
The squared modulus of each factor divided by the corresponding squared modulus at $\ang,t$ equals $1+w(u)(\cos(\eps\theta+\xi y)-c)$.
By $\log(1+v)\le v$ we have
\begin{equation}\label{eq:global}
 \mathcal L_\theta\le-W(c-\cos\theta)-E\cos\theta-J\sin\theta.
\end{equation}
By $1-\cos v\ge v^2/2-v^4/24$ and Lemma~\ref{lem:moments},
\begin{equation}\label{eq:E}
 E\ge X^2\left(\tfrac12-\frac{B_4M^2}{24B}\right)
 \ge X^2\left(\tfrac12-\frac{5.6X^2}{24l}\right),\qquad
 E\ge0.23X^2\quad(M\le0.65).
\end{equation}
The first inequality in \eqref{eq:E} holds for all $0<\mu\le n^2/2$, as it follows from $1-\cos v\ge v^2/2-v^4/24$ alone.
For the last inequality we have used $B_4/B\le15.2$.
If $0.65\le M\le1.4$ and $0\le u\le2$, then $Mu\le2.8<\pi$ and $1-\cos(Mu)\ge1-\cos(0.65u)\ge0.181u^2$.
In this range \eqref{eq:trunc} gives $E\ge0.130l$, and $E\ge0.137l$ if $l\ge128$.

For larger values of $M$ it is more convenient to sum over the two signs of $\eps$ first.
To this end, let $\omega=1/(1+c)$ and
\begin{equation}\label{eq:TVdef}
 T_y=\sum_{j=1}^n\frac{w(u_{j,+1})+w(u_{j,-1})}{2}\cos(h_jy),\qquad
 V_y=\sum_{j=1}^n\frac{w(u_{j,+1})-w(u_{j,-1})}{2}\sin(h_jy).
\end{equation}
The intervals with endpoints $u_{j,\pm1}$ are disjoint.
By the monotonicity of $w$, the sum of the absolute differences of its values at these endpoints does not exceed $w(0)=\omega$, so that $|V_y|\le\omega/2$.
The right-hand side of \eqref{eq:global} equals
\begin{equation}\label{eq:abel}
 -cW+T_y\cos(\theta-\lambda y)-V_y\sin(\theta-\lambda y).
\end{equation}
For $0<|y|\le\pi$, the partial sums of $\cos(h_jy)$ are $\sin(k|y|)/(2\sin(|y|/2))$ for $1\le k\le n$.
In order for such a sum to be negative we must have $k\ge2$ and $|y|\ge\pi/k$, in which case $2k\sin(|y|/2)\ge2k\sin(\pi/(2k))\ge2\sqrt2$.
The weights in $T_y$ are non-increasing, have sum $W$ and are bounded above by $\omega$.
By partial summation and $T_0=W$, we arrive at the bounds
\begin{equation}\label{eq:T}
 -0.354W\le T_y\le W,\qquad
 |T_y|\le\frac{\omega}{2\sin(|y|/2)}\quad(0<|y|\le\pi).
\end{equation}
Using \eqref{eq:T}, $|V_y|\le\omega/2$ and $|\lambda y|\le\pi|\lambda|\sin(|y|/2)$ in \eqref{eq:abel}, we also infer that
\begin{equation}\label{eq:V}
 \mathcal L_\theta\le-cW+T_y\cos\theta+\omega(1+\pi|\lambda|)/2,
 \qquad |J|\le\omega(1+\pi|\lambda|)/2,
\end{equation}
where the second inequality follows from $J=-T_y\sin(\lambda y)+V_y\cos(\lambda y)$.
The inequality $|\sin(\lambda y)|\le\sin(|y|/2)$ even gives $|J|\le\omega$.
For $0<\mu\le n^2/2$ we may still use \eqref{eq:global}, \eqref{eq:T}, \eqref{eq:V} and the first inequality in \eqref{eq:E}.
The factor multiplying $F_\theta(z)/|F_{\ang}(t)|$ in $f_\theta$ has modulus $2|\cosh(\lambda z+\ii\theta)|\le2\cosh(1/(2l))$, which is less than $2.01$ for $l\ge7$.
For $\mu>512$ the inequality $\sqrt{1024-0.75}-2/96>31.96$ together with \eqref{eq:scale} gives $W\ge31.96\omega$.

\begin{lemma}\label{lem:outer}
Suppose that $K\ge39$, $l\ge128$ and $K^2\le3l\log K$.
Let $M=|x|/\sqrt{lB}$ as in \eqref{eq:xscale}.
The sum of the integrals of $|f_\theta(x)|$ in \eqref{eq:integral} over $|\theta|>0.65$ or $M>0.65$ is less than $0.4/K^2$ for $K\le199$ and less than $1/K^3$ for $K\ge201$.
\end{lemma}
\begin{proof}
Let $r=l/128$.
The function $K/\log K$ is increasing for $K\ge3$ and $38^2>384\log38$.
It follows from $K^2\le3l\log K$ that $K\le38r$.
We shall also make use of $c>0.996$, $\omega<0.553$ and $\omega(1+\pi|\lambda|)/2<0.72$.

We first consider the part of the region with $M\le1.4$.
If $|\theta|>0.65$, then \eqref{eq:T} and $\cos(\pi/39)-\cos(0.65)>0.193$ give $T_y\cos\theta\le(c-0.193)W$.
Substituting this in \eqref{eq:V} and noting that $0.193W\ge0.193\cdot0.76l>0.137cl$, we find that $\mathcal L_\theta\le-0.137cl+0.72$.
For $|\theta|\le0.65$ and $0.65\le M\le1.4$ we have $E\ge0.137l$.
In this case \eqref{eq:global} and \eqref{eq:V} yield $\mathcal L_\theta\le-0.137cl-(W-0.137l)(c-\cos\theta)+0.72$, which implies the same upper bound.

Using $\sin v\ge v-v^3/6$ at $v=1.4/(2l)$ and $v=3/(2l)$ in \eqref{eq:T}, we get $|T_y|\le0.396l$ for $M\ge1.4$ and $|T_y|\le0.185l$ for $M\ge3$.
Recalling that $cW\ge0.809\cdot0.75l$ and $\dd X=\sqrt{lB}\dd M$, we conclude from \eqref{eq:abel} and the estimate for $M\le1.4$ that the whole contribution can be bounded above by
\[
 4.02K\sqrt{4.1l}\left(1.4\ee^{-0.137cl+0.72}+1.6\ee^{-0.21l+0.28}+\pi l\ee^{-0.42l+0.28}\right).
\]
After multiplication by $K^2$ and substitution of $K\le38r$, $c>0.996$, the resulting sum consists of positive multiples of $r^i\ee^{-vr}$ with $i\le6$ and $v>14$.
The same holds if we multiply by $K^3$ instead.
Both sums are therefore decreasing for $r\ge1$.
The former is smaller than $0.378$ at $r=1$, while for $K\ge201$ we have $r\ge2$ and the latter is smaller than $0.001$ at $r=2$.
\end{proof}

\section{The sum over opposite angles}\label{sec:opposite}

For small $\theta$ the leading terms of the integrals in \eqref{eq:integral} corresponding to $\theta$ and $-\theta$ nearly cancel.
We therefore consider their sum.
Let $K\ge3$, $0<\mu\le n^2/2$, $0<\theta\le\pi/3$ and $M\le0.65$.
Note that $|\pm\theta+vy|\le2.35<\pi$ for $0\le v\le2l$, while $2l<v\le n$ implies $t=1/l$ and $\ee^{-vt}<\ee^{-2}$.
We may continue the logarithms of the factors in the products $F_{\pm\theta}$ of \eqref{eq:angularproduct} from $y=0$ with initial arguments in $(-\pi/2,\pi/2)$.
We denote the sum of the corresponding logarithms by $\log F_{\pm\theta}(z)$.
Let
\begin{equation}\label{eq:Gdelta}
 G_\theta(z)=\exp\left(\frac{\log F_\theta(z)+\log F_{-\theta}(z)}2\right),
 \qquad
 \Delta=\frac\theta2-\frac{\log F_\theta(z)-\log F_{-\theta}(z)}{2\ii}.
\end{equation}
Then $G_\theta(t)=|F_\theta(t)|$ and $F_{\pm\theta}(z)=G_\theta(z)\ee^{\pm\ii(\theta/2-\Delta)}$.
For $\theta=(2j+1)\ang$, $j\ge0$, we have $\ee^{\ii(h+1/2)\theta}=(-1)^j\ii$.
On adding the two exponentials in parentheses in \eqref{eq:integral} we get $2\ee^{\ii h\theta}\cosh(\lambda z+\ii\theta)$, whence
\begin{equation}\label{eq:opposite}
 f_\theta(x)+f_{-\theta}(x)
 =4(-1)^j\ee^{-\ii\mu y}\frac{G_\theta(z)}{G_{\ang}(t)} A_\theta,
\end{equation}
where $A_\theta=\cos\theta\sin\Delta\cosh(\lambda z)-\sin\theta\cos\Delta\sinh(\lambda z)$.

Let
\begin{equation}\label{eq:betadef}
 f(v)=\frac1{1+\ee^v},\qquad \beta=\delta+(1-2\delta)f(nt).
\end{equation}
Note that $f(nt)\le1/2$ implies $\beta\ge\min\{\delta,1/2\}\ge1/K$.
We write $\Delta=\Delta_1+\ii\Delta_2$ with $\Delta_1,\Delta_2$ real.
In order to approximate $\Delta$ by $\beta\theta$, we introduce the function
\begin{equation}\label{eq:gdef}
 g(w)=\frac{\log(1+\ee^{-w+\ii\theta})-\log(1+\ee^{-w-\ii\theta})}{2\ii},
 \qquad -g'(w)=\frac{\sin\theta}{2(\cosh w+\cos\theta)}.
\end{equation}
For $w=vz$, $0\le v\le n$, we use the branches obtained by continuation from the principal values at $v=0$.
In view of $\theta/2-\Delta=\sum_{k=0}^{n-1}(g((k+\delta)z)-g((k+1-\delta)z))$ and $g(0)=\theta/2$, telescoping gives
\[
 \Delta=g(nz)+\sum_{k=0}^{n-1}
 \left(\int_k^{k+\delta}+\int_{k+1-\delta}^{k+1}\right)(-z)g'(vz)\dd v.
\]
If $\delta>1/2$, the overlap is counted twice.
For $y=X/\sigma\ge0$, let
\begin{equation}\label{eq:phase}
 H\ee^{\ii\phi}=\ee^{-\ii\mu y}G_\theta(z)/G_\theta(t),\qquad
 R_\theta=G_\theta(t)/G_{\ang}(t),\qquad c_\theta=\cos\theta ,
\end{equation}
with $H>0$ and continuous $\phi$ such that $\phi=0$ at $y=0$.
For $\ang\le\theta\le\pi/2$ we have $c_\theta\le c$.
Averaging the bounds for $\pm\theta$ obtained as in \eqref{eq:global} with $c_\theta$ in place of $c$, and setting $y=0$ in \eqref{eq:global}, we get
\begin{equation}\label{eq:decay}
 \log H\le-\frac{c_\theta}2\sum_{j,\eps}
 \frac{1-\cos(\xi y)}{\cosh(t\xi)+c_\theta}\le-c_\theta E,\qquad
 \log R_\theta\le-(c-c_\theta)W .
\end{equation}
These bounds also hold for larger $M$ whenever the logarithms can be continued as above.

The following estimate for $\Delta$ will be useful also in Sections~\ref{sec:conclusion} and~\ref{sec:direct}.
It holds for $0<\theta<\pi$ whenever the logarithms in $g(vz)$ can be continued from their principal values at $v=0$ along $0\le v\le n$, with the same branches in $F_{\pm\theta}$.
Let $b=\min\{\delta,1-\delta\}$.
If $|g'''(vz)|\le C_0\theta f(vt)(1-f(vt))$ throughout this interval, then
\begin{equation}\label{eq:deltaerr}
 \frac{|\Delta-\delta\theta-(1-2\delta)g(nz)|}{\beta\theta}
 \le \frac{C_0(1+M^2)^{3/2}}{8l^2}\frac{b(1-2b)}{\beta}.
\end{equation}
On $[k,k+1]$ the weight of $-zg'(vz)$ is $\mathbf1_{[k,k+\delta]}(v)+\mathbf1_{[k+1-\delta,k+1]}(v)$ and has mean $2\delta$, where $\mathbf1$ denotes the indicator function.
By $g(0)=\theta/2$, replacing this weight by its mean yields $\delta\theta+(1-2\delta)g(nz)$.
After subtraction, the weight of $-zg'(vz)$ agrees almost everywhere with the periodic extension of $\mathbf1_{[0,b]\cup[1-b,1]}-2b$ if $\delta\le1/2$, and its negative otherwise.
On $[0,1]$ the second antiderivative of $\mathbf1_{[0,b]\cup[1-b,1]}-2b$ with zero initial value and derivative is symmetric about $1/2$.
It equals $(1-2b)v^2/2$ on $[0,b]$ and $bv(1-v)-b^2/2$ on $[b,1/2]$.
For either sign this second antiderivative and its derivative vanish at both endpoints, and the maximum of its absolute value is $b(1-2b)/4$.
Two integrations by parts bound the numerator by $b(1-2b)|z|^3\int_0^n |g'''(vz)|\dd v/4$.
For $n=2l$ we have $f(1-f)\le1/4$, whereas for $t=1/l$ we may use $-f'=f(1-f)$.
In either case $\int_0^n f(vt)(1-f(vt))\dd v\le l/2$, which, together with $|z|\le\sqrt{1+M^2}/l$, proves \eqref{eq:deltaerr}.

For $s,r\ge0$ let $U:=\cosh s$, $V:=\sinh s$ and $\kappa:=\cos r$.
We will use both expressions for $N_\theta:=|\cosh(s+\ii r)+c_\theta|^2$ in the identity
\begin{equation}\label{eq:innerden}
 N_\theta=(U+c_\theta \kappa)^2-(1-c_\theta^2)(1-\kappa^2)
 =(U+c_\theta-1+\kappa)^2+2(1-\kappa)(1-c_\theta)(U-1).
\end{equation}

\begin{lemma}\label{lem:innerdelta}
Let $0<\theta\le0.86$ and $0\le M=ly\le0.65$, with $\Delta$ and $g$ as in \eqref{eq:Gdelta} and \eqref{eq:gdef}.
Then \eqref{eq:deltaerr} holds with $C_0=5.3$ and
\begin{equation}\label{eq:innerdelta}
 \frac{|\Delta-\delta\theta-(1-2\delta)g(nz)|}{\beta\theta}
 \le\frac{1.125}{l^2}\frac{b(1-2b)}{\beta}\le\frac{1.125}{l^2}.
\end{equation}
The bound $1.125/l^2$ in \eqref{eq:innerdelta} is less than $0.0045$ for $l\ge16$.
For $s=nt$ and $r=ny=LM$ we have
\begin{align}
 f(s)\sin\theta&\le g(s)\le\theta f(s),\label{eq:innergreal}\\
 0\le g(s)-\operatorname{Re} g(s-\ii r)&\le1.23\theta f(s)(1-f(s))(1-\cos r),\label{eq:innerge}\\
 |g(s-\ii r)-g(s)|&\le1.35\theta f(s)(1-f(s))r.\label{eq:innergi}
\end{align}
In \eqref{eq:innergi} we may replace $1.35$ by $1.27$ for $\theta=\ang$ and $K\ge5$, and by $1.23$ for $M\le0.27$.
\end{lemma}
\begin{proof}
We first bound the derivatives of $g$ at $s-\ii r$, where $s=vt$, $0\le r\le vy$ and $0\le v\le n$.
Let $D=\cosh(s-\ii r)+c_\theta$.
For $v\le2l$ we have $r\le1.3$ and $\operatorname{Re}D\ge c_\theta+0.267$.
If $v>2l$, then $s=v/l>2$ and $Uc_\theta>1$.
In this case \eqref{eq:innerden} shows that $N_\theta$ increases with $\kappa$, whence $|D|\ge U-1$.
In the first case the ratio $(1-\kappa)/(U+c_\theta)$ does not exceed $0.733/1.652$, while in the second $U\ge1+s^2/2+s^4/24\ge s^2-1/2$ gives the upper bound $M^2/2$.
By the second expression for the squared modulus, $|D|\ge U+c_\theta-1+\kappa>0$ in both cases.
It follows that
\[
 |g'(s-\ii r)|=\frac{\sin\theta}{2|D|}
 \le\frac{2\tan(\theta/2)}{\theta}\frac{\theta f(s)(1-f(s))}{1-(1-\kappa)/(U+c_\theta)}
 \le1.92\theta f(s)(1-f(s)),
\]
where $2\tan(\theta/2)/\theta<1.067$ and $2(U+1)f(s)(1-f(s))=1$.
Differentiating twice more, we obtain
\[
 |g'''(s-\ii r)|=|g'(s-\ii r)|
 \left|-1+\frac{3c_\theta}{D}+\frac{2(1-c_\theta^2)}{D^2}\right|
 \le5.3\theta f(s)(1-f(s)).
\]
To see the last inequality, for $v\le2l$ we use $|-1+3c_\theta/D|^2=1+(9c_\theta^2-6c_\theta\operatorname{Re} D)/|D|^2\le\max\{1,((2c_\theta-0.267)/(c_\theta+0.267))^2\}<1.37^2$ and $2(1-c_\theta^2)/|D|^2\le 2(1-0.652^2)/0.919^2<1.37$.
For $v>2l$ we use $|D|\ge\cosh 2-1>2.76$.

Since $5.3(1+0.65^2)^{3/2}<9$ and $b\le\beta$, \eqref{eq:deltaerr} implies \eqref{eq:innerdelta}.

Next, $\sin g(s)=\ee^{-s}\sin\theta/|1+\ee^{-s+\ii\theta}|$ gives the lower bound in \eqref{eq:innergreal}.
For the upper bound we integrate $\partial g(s)/\partial\theta\le f(s)$ with respect to $\theta$.
For $s=nt$ and $r=ny$ we integrate the real part of $-\ii g'(s-\ii r)$ to get
\[
 g(s)-\operatorname{Re} g(s-\ii r)
 =\frac{\sin\theta}2\int_{\cos r}^1\frac{V\dd v}{(U+c_\theta v)^2-(1-c_\theta^2)(1-v^2)}
 \le\frac{\sin\theta}{2(U+c_\theta)}\frac{V(1-\kappa)}{U+c_\theta-1+\kappa}.
\]
The inequality follows from the second expression in \eqref{eq:innerden}.
For $\kappa\ge0$ we have $V/(U+c_\theta-1+\kappa)\le1/\sqrt{1-0.348^2}$.
For $\kappa<0$ we have $r>\pi/2$, so $n>2l$, $s=L>\pi/1.3$ and $U>5.5$.
The function $0.05\cosh s-0.65s+\pi/2$ has a positive minimum at $\sinh s=13$.
Therefore, $-\kappa\le0.65s-\pi/2\le0.05U$, and the ratio is bounded by $1/(0.95-0.348/5.5)$.
Multiplication of either bound by $1.067$ gives \eqref{eq:innerge}.
For $r>0$, integration of the bound for $|g'|$ with $1-\cos(rv)\le r^2v^2/2$ yields
\[
 \frac{|g(s-\ii r)-g(s)|}{\theta f(s)(1-f(s))r}
 \le\frac{2\tan(\theta/2)}{\theta}\int_0^1\frac{\dd v}{1-r^2v^2/(2(U+c_\theta))}.
\]
For $L=2$ we have $r^2/(2(U+c_\theta))\le1.3^2/(2(1+c_\theta))$, while for $L>2$ the upper bound is $0.65^2/2$.
Using $\int_0^1(1-u^2v^2)^{-1}\dd v=\log((1+u)/(1-u))/(2u)$ for $0<u<1$, with $\theta=0.86$ and $\pi/5$, we get the constants $1.35$ and $1.27$ in \eqref{eq:innergi}, respectively.
For $M\le0.27$ we have $r^2/(2(U+c_\theta))\le 2(0.27)^2/1.652$, so that the quotient is bounded by $1.067/(1-2(0.27)^2/1.652)<1.23$.
The case $r=0$ follows from the definition.
\end{proof}

In the next two lemmas we assume $K\ge39$, $l\ge128$, $K^2\le3l\log K$ and $\ang\le\theta\le0.65$.
For $K\le43$ we have $l\ge128$ and for $K\ge45$ we have $K/l\le3\log K/K$, whence $K/l\le0.34$.
By $\beta\ge1/K$ we have $|\lambda|/(l\beta)\le K/(2l)\le0.17$.
Let $\tau=128/l$, $d_0=\max\{0,\log(K/44)\}$ and $T=(1+d_0/2)\sqrt\tau$.
For $A_\theta$ in \eqref{eq:opposite} let
\begin{equation}\label{eq:ampnorm}
 \beta_0=\beta-\lambda t\ge0.83\beta,\qquad a_\theta=A_\theta/(\theta\beta_0).
\end{equation}
For $K\ge45$ the upper bound $(1+d_0/2)\sqrt{384\log K}/K$ decreases and is less than $1$ at $45$.
Thus $T\le1$ in either case.

\begin{lemma}\label{lem:pairedamp}
For $a_\theta$ as in \eqref{eq:ampnorm} and $M\le0.65$ we have $|a_\theta|\le1.63+0.51TX$.
If $X\le2.6/T$, then
\begin{align}
 1-1.21\theta^2-0.015\tau-0.065T^2X^2
 &\le\operatorname{Re} a_\theta\le1+0.015\tau+0.065T^2X^2,\label{eq:pairedreal}\\
 |\operatorname{Im} a_\theta|&\le0.015\tau+0.35TX,\qquad
 |a_\theta|\le1.02+0.13T^2X^2.\label{eq:pairedimag}
\end{align}
\end{lemma}
\begin{proof}
By conjugation we may suppose that $y\ge0$.
We first consider the contribution from $g(nz)$.
For $L=2$ we have $f(nt)(1-f(nt))\le1/4$, while for $L>2$ we have $nt=L$ and $L^i f(L)(1-f(L))\le L^i\ee^{-L}\le2^i\ee^{-2}<2^{i-2}$ for $i=1,2$.
We need
\begin{equation}\label{eq:pairedend}
 \frac{L f(nt)(1-f(nt))}{\beta\sqrt{lB}}\le0.215T,\qquad
 \frac{L^2 f(nt)(1-f(nt))}{\beta lB}\le0.079T^2.
\end{equation}
For $L=2$ this follows from $\beta\ge f(nt)$ and $lB\ge96/\tau$ by \eqref{eq:moments}.
For $nt=L$ we have $L^i f(L)(1-f(L))/\beta\le L^i/(1+(\ee^L-1)/K)$.
For $i=1,2$ the maximum of $44v^i/(43+\ee^v)$ for $v\ge0$ is attained at the unique positive root of $(v-i)\ee^v=43i$, where the value of the function is $(44/43)v^{i-1}(v-i)$.
This root is less than $3.05$ for $i=1$ and less than $3.87$ for $i=2$, so the maxima are less than $2.1$ and $7.5$, respectively.
For $L\ge d_0$ we have $1+(\ee^L-1)/K\ge1+(\ee^{L-d_0}-1)/44$.
Splitting $L=(L-d_0)+d_0$ after taking the $i$th root yields the bounds $2.1+d_0$ and $(\sqrt{7.5}+d_0)^2$, also valid for $L<d_0$.
Division by $(lB)^{i/2}$ proves \eqref{eq:pairedend}.

Now $|1-2\delta|f(nt)\le\beta$, so that \eqref{eq:innergreal} gives $|\delta\theta+(1-2\delta)g(nt)-\beta\theta|\le\beta\theta^3/6$.
From \eqref{eq:innerdelta}, \eqref{eq:innergi} and \eqref{eq:pairedend} we then infer that
\[
 \frac{|\Delta|}{\beta\theta}\le1+\theta^2/6+1.125/l^2+1.35\cdot0.215TX\le1.08+0.291TX.
\]
We also have $|\Delta_2|/\theta\le1.125/l^2+1.35M/2<0.44$.
Now $|\sin\Delta|\le|\Delta|\cosh\Delta_2$, $|\cos\Delta|\le\cosh\Delta_2$ and $\cos\theta\cosh(0.44\theta)\le1$.
Using $|\lambda z|/\beta\le0.17\sqrt{1+0.65^2}$ and $|\lambda z|\le\sqrt{1+0.65^2}/256$, we have $\cosh|\lambda z|<1.0001$ and hence
\[
 |a_\theta|\le\frac{1.0001}{0.83}
 \left(1.08+0.291TX+\cosh(0.44\theta)\frac{|\lambda z|}\beta\right)
 \le1.63+0.51TX.
\]

Suppose that $X\le2.6/T$.
Then $M\le2.6/\sqrt{96}<0.27$, so that we may use $1.23$ in \eqref{eq:innergi}.
In replacing $\operatorname{Re}g(nz)$ by $g(nt)$, we use $1-\cos(LM)\le L^2M^2/2$ in \eqref{eq:innerge}.
By \eqref{eq:pairedend} the error does not exceed $1.23\cdot0.079\beta\theta T^2X^2/2$.
With \eqref{eq:innerdelta} this gives
\[
 \left|\frac{\Delta_1}{\beta\theta}-1\right|\le\theta^2/6+1.125/l^2+0.053T^2X^2,\qquad
 \frac{|\Delta_2|}{\beta\theta}\le1.125/l^2+0.265TX.
\]
In particular, $\Delta_1\ge0$.
Using $\delta\theta+(1-2\delta)g(nt)\le\theta$ and $L^i f(nt)(1-f(nt))\le2^{i-2}$ instead, we find that $\Delta_1\le(1+1.125/l^2+0.615M^2)\theta\le1.061\theta$ and $|\Delta_2|\le(1.125/l^2+0.615M)\theta\le0.178\theta$.
Using $\operatorname{Re}\sin\Delta=\sin\Delta_1\cosh\Delta_2$, $|1-\cos\Delta|\le|\Delta|^2\cosh\Delta_2/2$ and Taylor's formula, we deduce that
\[
 (1-0.69\theta^2)\Delta_1\le\cos\theta\operatorname{Re}\sin\Delta\le(1-0.46\theta^2)\Delta_1,
 \qquad
 \left|1-\frac{\sin\theta}{\theta}\cos\Delta\right|\le0.76\theta^2.
\]

We now compare $A_\theta/\theta$ with $\beta_0$.
The errors in replacing $\cosh(\lambda z)$ and $\sinh(\lambda z)$ by $1$ and $\lambda z$ do not exceed $0.14/l^2$ and $0.03/l^3$, respectively.
In view of $|\sin\Delta|\le2.16\beta\theta$, the error in $A_\theta$ is bounded above by $0.34\beta\theta/l^2$.
Since $|\lambda z|/\beta\le0.18$, an upper bound for $|\operatorname{Re} a_\theta-1|$ is
\[
 \frac{(0.69+1/6+0.76\cdot0.18)\theta^2+1.125/l^2+0.053T^2X^2+0.34/l^2}{0.83}.
\]
For the lower bound on $\operatorname{Re} a_\theta$ we used $(1-0.69\theta^2)(1-v)\ge1-0.69\theta^2-v$ for $v\ge0$.
For the upper bound, note that $-0.46+1/6+0.76\cdot0.18<0$.
We may therefore omit the terms in $\theta^2$ in the upper bound for $\operatorname{Re}a_\theta$, proving \eqref{eq:pairedreal}.
Next, $|\operatorname{Im}\sin\Delta|\le1.007|\Delta_2|$, $|\operatorname{Im}\cos\Delta|\le1.007\cdot1.061\theta|\Delta_2|$ and $|\lambda y|/\beta\le0.018TX$.
Moreover, $|\lambda|t\le1/256$ implies $1.007(1+1.061\theta^2|\lambda|t)\le1.009$.
We thus arrive at
\[
 |\operatorname{Im} a_\theta|\le\frac{1.009(1.125/l^2+0.265TX)+1.007\cdot0.018TX+0.34/l^2}{0.83}
 \le0.015\tau+0.35TX.
\]
For $u=TX\le2.6$ we have $\operatorname{Re} a_\theta>0$ by \eqref{eq:pairedreal}.
Now $(1.02+0.13u^2)^2-(1.015+0.065u^2)^2-(0.015+0.35u)^2=0.00995-0.0105u+0.01075u^2+0.012675u^4>0$, since the quadratic part has negative discriminant.
This proves \eqref{eq:pairedimag}.
\end{proof}

With $y=X/\sigma$ and $H,\phi,R_\theta$ as in \eqref{eq:phase}, let
\begin{equation}\label{eq:Jdef}
 D=\frac W2(\theta^2-\ang^2),\qquad
 J_\theta=R_\theta\int_0^{0.65\sqrt{lB}}H\operatorname{Re}(\ee^{\ii\phi}a_\theta)\dd X .
\end{equation}
For $K\le199$ we estimate all integrals other than $J_{\ang}$ in absolute value, whereas for $K\ge201$ we will use the alternating signs in \eqref{eq:opposite}.

\begin{lemma}\label{lem:pairedint}
Let $\theta\in\cT$ with $0<\theta\le0.65$.
For $D$ and $J_\theta$ as in \eqref{eq:Jdef} we have
\begin{align}
 -D(1+0.15\theta^2)&\le\log R_\theta\le-D(1-(\theta^2+\ang^2)/12),\label{eq:pairedratio}\\
 |J_\theta|&\le1.85R_\theta,\qquad
 \frac{J_{\ang}}{\sqrt{\pi/2}}\ge1-1.21\ang^2-0.48T^2,\label{eq:pairedrough}\\
 \left|\frac{J_\theta}{R_\theta\sqrt{\pi/2}}-1\right|
 &\le1.76\theta^2+T^2(0.48+0.14D+0.019D^2).\label{eq:pairedfine}
\end{align}
\end{lemma}
\begin{proof}
For $v=w(u)(c-c_\theta)$ we have $\log R_\theta=\frac12\sum_{j,\eps}\log(1-v)$ and
\[
 -v\left(1+\frac{v}{2(1-v)}\right)\le\log(1-v)\le-v,
 \qquad \frac{v}{2(1-v)}\le\frac{c-c_\theta}{2(1+c_\theta)}\le0.15\theta^2.
\]
Integrating $s-s^3/6\le\sin s\le s$ from $\ang$ to $\theta$ proves \eqref{eq:pairedratio}.

For $X\le2.6/T$, $lT^2\ge128$ and \eqref{eq:E} imply $E\ge0.4845X^2$.
By \eqref{eq:decay}, $H\le\ee^{-c_\theta E}\le\ee^{-X^2/2.6}$.
We claim that
\begin{equation}\label{eq:pairedtail}
 \int_{2.6/T}^{0.65\sqrt{lB}}H|a_\theta|\dd X<0.14T^2.
\end{equation}
Since $0.65T\sqrt{lB}\ge0.65\sqrt{96}>6$ we may divide the interval of integration at $4/T$ and $6/T$.
By \eqref{eq:E} and $lT^2\ge128$, we have $E\ge kX^2$ on the interval beginning at $v/T$, with $(v,k)=(2.6,0.463),(4,0.417),(6,0.23)$ in order.
Moreover, by Lemma~\ref{lem:pairedamp}, $|a_\theta|$ is bounded above by $1.63+0.51TX\le(1.63+0.51v)TX/v$.
Using $c_\theta>0.795$ and extending the integrals of the majorants to infinity, we arrive at the upper bound
\[
 \sum_{(v,k)}\frac{(1.63+0.51v)T}{2\cdot0.795kv}\ee^{-0.795kv^2/T^2}.
\]
After division by $T^2$ each summand increases with $T$ for $0<T\le1$, and the sum at $T=1$ is less than $0.14$.
Integrating $(1.02+0.13T^2X^2)\ee^{-X^2/2.6}$ over $X\ge0$ and adding $0.14$ proves the upper bound in \eqref{eq:pairedrough}.

More precisely, we claim that for $X\le2.6/T$,
\begin{equation}\label{eq:pairedtay}
 |\phi|\le\sqrt\tau(0.156DX+0.059X^3),\qquad
 |\log H+X^2/2|\le\theta^2X^2/4+0.008\tau X^4.
\end{equation}
For $\theta=\ang$ we also have $\log H\ge-X^2/2-0.008\tau X^4$.
The linear term in $\phi$ is $(\mu(\theta)-\mu)y$, where $\mu(\theta)=-\frac{\dd}{\dd t}\log G_\theta(t)$.
By \eqref{eq:saddle}, $\mu(\ang)=\mu$.
We estimate the Riemann sums arising on differentiation with respect to $\cos\theta$.
The function $u\sinh(pu)/(\cosh(pu)+c_\theta)^2$ is log-concave for $p>0$ and vanishes for $p=0$.
If $L=2$, comparison with $u/1.79$ shows that neither the supremum nor the integral on $[0,L]$ exceeds $1.12$.
For $p=1$ the supremum is at most $2/\ee$, and integration by parts bounds the integral by $\int_0^\infty(\cosh u+c_\theta)^{-1}\dd u\le2/1.79$.
For each sign $\eps$, the error in the Riemann sum does not exceed $2.24/l$ by the estimate in the proof of Lemma~\ref{lem:moments}, and $1.12+2.24/l<1.14$.
Therefore,
\[
 0\le\mu-\mu(\theta)
 \le\frac{c-c_\theta}2\sum_{j,\eps}
 \frac{\xi\sinh(t\xi)}{(\cosh(t\xi)+c_\theta)^2}
 \le1.14l^2(c-c_\theta).
\]
By $W(c-c_\theta)\le D$ and $W\ge0.75l$ the linear term is bounded by $1.52DM\le0.156\sqrt\tau DX$ in absolute value.

With $U=\cosh(t\xi)$ the quadratic part of $\log H$ is $-X^2/2$ times the average of $\frac{U+c}{U+c_\theta}(c_\theta+\frac{1-c_\theta^2}{U+c_\theta})$ with weights $\xi^2 w(u)$.
Each value lies between $c_\theta$ and $2/(1+c_\theta)$, and for $\theta=\ang$ none exceeds $1$.
The quadratic error is therefore at most $\theta^2X^2/4$.

For $|y'|\le |y|$ let $\psi=\pm\theta+\xi y'$ and $\zeta=\ee^{-t\xi+\ii\psi}$.
The third and fourth derivatives of $\log(1+\zeta)$ in $y'$ are $-\ii\xi^3\zeta(1-\zeta)/(1+\zeta)^3$ and $\xi^4\zeta(1-4\zeta+\zeta^2)/(1+\zeta)^4$.
Note that $|\psi|\le0.65+0.27u$ implies $\cos\psi>0.37$ for $u\le2$.
For $2<u\le3.4$ we have $U\ge\cosh 2$ and $\cos\psi\ge0$, and for $u>3.4$ we have $U\ge\cosh 3.4$.
Dividing the moduli of these derivatives by $\xi^3w(u)/2$ and $\xi^4w(u)/2$ yields upper bounds
\[
 \frac{U+1}{U+\cos\psi}\sqrt{\frac{U-\cos\psi}{U+\cos\psi}}\le1.5,\qquad
 \frac{(U+1)(U+2)}{(U+\cos\psi)^2}\le3.2.
\]
The function $\log G_\theta$ is real on the real axis, so that the quadratic term is real and the cubic term purely imaginary.
By Cauchy--Schwarz and $\sigma^2=\sum_{j,\eps} \xi^2w(u)/2=l^3 B$, we have $\sum_{j,\eps} \xi^3w(u)/(2\sigma^3)\le(\sum_{j,\eps}\xi^4w(u)/(2\sigma^4))^{1/2}=\sqrt{B_4/(lB^2)}$.
By \eqref{eq:moments} the errors in the argument and the logarithm of the modulus are bounded above, respectively, by
\[
 \frac{1.5X^3}{6}\sqrt{\frac{B_4}{lB^2}}\le0.059\sqrt\tau X^3,\qquad
 \frac{3.2X^4}{24}\frac{B_4}{lB^2}\le0.008\tau X^4.
\]
This proves \eqref{eq:pairedtay}.

For $X\le2.6/T$ let $P=0.156DX+0.059X^3$.
Expanding the real part and using $|\cos\phi-1|\le\phi^2/2$ and $|\sin\phi|\le|\phi|$ yields $|\operatorname{Re}(\ee^{\ii\phi}a_\theta)-1|\le|\operatorname{Re} a_\theta-1|+\phi^2/2+|\phi\operatorname{Im} a_\theta|$.
Combining $|H-\ee^{-X^2/2}|\le\ee^{-X^2/2.6}|\log H+X^2/2|$ with Lemma~\ref{lem:pairedamp} and \eqref{eq:pairedtay}, we conclude that
\begin{multline*}
 \big|\operatorname{Re}(H\ee^{\ii\phi}a_\theta)-\ee^{-X^2/2}\big|
 \le \ee^{-X^2/2.6}\big[\theta^2(1.21+X^2/4)\\
 {}+T^2(0.015+0.065X^2+0.008X^4+P^2/2+P(0.015+0.35X))\big].
\end{multline*}
For the lower bound at $\theta=\ang$ we have $(1-1.21\ang^2)H\ge(1-1.21\ang^2-0.008\tau X^4)\ee^{-X^2/2}$.
In the upper bound for $\ee^{-X^2/2}-H\operatorname{Re}(\ee^{\ii\phi}a_{\ang})$ we may therefore replace $\theta^2(1.21+X^2/4)\ee^{-X^2/2.6}$ by $1.21\ang^2\ee^{-X^2/2}$.
Using $1<TX/2.6$ for $X>2.6/T$, we bound the integral of $\ee^{-X^2/2}$ over this range by $T\ee^{-2.6^2/(2T^2)}/2.6<0.014T^2$.
Let $I_j=\sqrt{2/\pi}\int_0^\infty X^j\ee^{-X^2/2.6}\dd X$.
By the Gaussian integral and integration by parts, $I_0=\sqrt{1.3}$, $I_1=1.3\sqrt{2/\pi}$ and $I_{j+2}=1.3(j+1)I_j$.
Substitution gives $1.21I_0+I_2/4<1.76$.
We integrate the polynomial multiplying $T^2$ with the same weight $\sqrt{2/\pi}\,\ee^{-X^2/2.6}$ over $[0,\infty)$.
After adding $(0.14+0.014)/\sqrt{\pi/2}$ to this integral, we obtain an upper bound of $0.470+0.137D+0.0181D^2$.
Together with \eqref{eq:pairedtail} this proves \eqref{eq:pairedrough} and \eqref{eq:pairedfine}.
\end{proof}

\begin{proposition}\label{prop:angles}
For $K\ge39$, $l\ge128$ and $K^2\le3l\log K$, the sum in \eqref{eq:integral} restricted to $|\theta|\le0.65$ and $M=|x|/\sqrt{lB}\le0.65$ exceeds $0.4/K^2$ for $K\le199$ and $1/K^3$ for $K\ge201$.
\end{proposition}
\begin{proof}
Combining the terms for opposite angles by \eqref{eq:opposite} and using conjugation under $y\mapsto-y$, we obtain from \eqref{eq:ampnorm} and \eqref{eq:Jdef} the sum
\begin{equation}\label{eq:pairedsum}
 8\ang \beta_0\sum_{\substack{j\ge0\\(2j+1)\ang\le0.65}}
 (-1)^j(2j+1)J_{(2j+1)\ang}.
\end{equation}
Let $\gamma=2\pi^2W/K^2$ and $\rho=\pi^2/(2\log K)$.
For $\theta=(2j+1)\ang$ we have $D=\gamma j(j+1)$ and $\gamma\ge\max\{\rho,192\pi^2/K^2\}$ by \eqref{eq:moments}.
In extending the sums below we use $D=\gamma j(j+1)$ for all integers $j\ge0$.
For $j\ge1$ with $\theta=(2j+1)\ang\le0.65$ we have $\ang\le\theta/3$, and by \eqref{eq:pairedratio} of Lemma~\ref{lem:pairedint}, $R_\theta\le\ee^{-0.95D}$.
For $j=1$ we have $\theta\le3\pi/39$ and $R_\theta\le\ee^{-0.99D}$.

Suppose $K\le199$.
For $39\le K\le69$ we have $J_{\ang}>0.63$ by \eqref{eq:pairedrough} and $\gamma>1.165$.
For $71\le K\le199$, $T^2\le384(1+d_0/2)^2\log K/K^2<0.5$ yields $J_{\ang}>0.949$, and $\gamma>0.932$.
For $j\ge2$ we have
\[
 \frac{(2j+3)\ee^{-0.95\gamma(j+1)(j+2)}}{(2j+1)\ee^{-0.95\gamma j(j+1)}}
 =\frac{2j+3}{2j+1}\ee^{-1.9\gamma(j+1)}\le1.4\ee^{-5.7\gamma}.
\]
By \eqref{eq:pairedrough} the sum of $(2j+1)|J_{(2j+1)\ang}|$ over $j\ge1$ with $(2j+1)\ang\le0.65$ is bounded above by $1.85(3\ee^{-1.98\gamma}+5\ee^{-5.7\gamma}/(1-1.4\ee^{-5.7\gamma}))$.
This is less than $0.57$ for $K\le69$ and $0.925$ for $K\ge71$ in these ranges, so \eqref{eq:pairedsum} exceeds $8\ang \beta_0\cdot0.02>0.4/K^2$.

Suppose now that $K\ge201$.
Let $T_*^2=384(1+d_0/2)^2\log K/K^2$, so $\tau\le T^2\le T_*^2$ and $\ang^2\le0.007T_*^2$.
We use \eqref{eq:pairedratio} and \eqref{eq:pairedfine} to approximate the alternating sum.
Note that $\theta^2=\ang^2+2D/W\le\ang^2+\tau D/48$.
By \eqref{eq:pairedratio} we have $|R_\theta-\ee^{-D}|\le0.17D\theta^2\ee^{-0.95D}$.
Adding this bound to $R_\theta$ times the right-hand side of \eqref{eq:pairedfine}, we arrive at
\begin{equation}\label{eq:pairedangular}
 \left|\frac{J_\theta}{\sqrt{\pi/2}}-\ee^{-D}\right|
 \le T_*^2 g_*(D),\qquad
 g_*(v)=\ee^{-0.95v}(0.50+0.18v+0.024v^2).
\end{equation}
To sum the errors in \eqref{eq:pairedangular} we use an integral.
For $j\ge1$ the interval $[\rho(j-1)j,\rho j(j+1)]$ has length $2\rho j$ and $2j+1\le3j$.
Consequently, for every non-negative decreasing function $g_2$ on $[0,\infty)$ we have
\begin{equation}\label{eq:pairedmajor}
 \sum_{j\ge0}(2j+1)g_2(\gamma j(j+1))
 \le g_2(0)+\frac{3}{2\rho}\int_0^\infty g_2(v)\dd v .
\end{equation}
Moreover, $g_*$ decreases and $\int_0^\infty g_*(v)\dd v<0.786$.
By \eqref{eq:pairedmajor} with $g_2=g_*$ the total error in the alternating sum divided by $\sqrt{\pi/2}$ is bounded by $T_*^2(0.50+1.18/\rho)$.
If $(2j+1)\ang>0.65$, then $D>0.15l$.
Moreover, $l\ge K^2/(3\log K)>100\log K$.
Applying \eqref{eq:pairedmajor} with $g_2(v)=\ee^{-v/2}$, we can bound the error in extending the sum of $(-1)^j(2j+1)\ee^{-D}$ to all $j\ge0$ by $\ee^{-0.075l}(1+3/\rho)<K^{-2}$.

The alternating sum has the product expansion
\begin{equation}\label{eq:pairedjac}
 \sum_{j\ge0}(-1)^j(2j+1)\ee^{-\gamma j(j+1)}
 =\prod_{r\ge1}(1-\ee^{-2\gamma r})^3.
\end{equation}
For $q=\ee^{-2\gamma}$ and $m=N$ the derivative of the left-hand side of \eqref{eq:finitejac} at $w=1$ is $-(q;q)_{N-1}(q;q)_N$.
For each integer $j$ the sides $N+j$ and $N-j$ of the rectangle tend to infinity as $N\to\infty$.
Consequently, the $q$-binomial coefficient tends to $\prod_{i\ge1}(1-q^i)^{-1}$.
This product bounds all the rectangle sums, and the series $\sum_{r\in\mathbb Z}|r|q^{r(r-1)/2}$ converges.
Passing to the limit and pairing $-j$ with $j+1$ gives \eqref{eq:pairedjac}.

The product in \eqref{eq:pairedjac} increases with $\gamma$ for $\gamma\ge\rho$.
By concavity, $\log(1-\ee^{-2\rho v})$ at each positive integer is at least its integral over the unit interval centred there.
Expanding the logarithm and integrating from zero to infinity gives $-\pi^2/(12\rho)$, while for $0<v\le1/2$ the integrand does not exceed $\log(2\rho v)$.
The logarithm of the product is therefore at least
\[
 3\int_{1/2}^\infty\log(1-\ee^{-2\rho v})\dd v
 \ge-\frac{\pi^2}{4\rho}+\frac32(1-\log\rho).
\]
The product is thus at least $(\ee/\rho)^{3/2}K^{-1/2}$.
For $K\ge201$ the logarithmic derivative of the ratio of $T_*^2(0.50+1.18/\rho)$ to this bound with respect to $\log K$ is bounded above by $1/(1+d_0/2)+1/(2\log K)-3/2<0$.
The ratio decreases and is less than $0.81$ at $K=201$.
In view of $\rho<1$ and $\beta_0\ge0.83/K$, \eqref{eq:pairedsum} is bounded below by
\[
 8\ang \beta_0\sqrt{\pi/2}
 \left(0.19(\ee/\rho)^{3/2}K^{-1/2}-K^{-2}\right)>1/K^3.\qedhere
\]
\end{proof}

\section{Estimates for the smaller moduli}\label{sec:small}

We now turn to the case $7\le K\le37$.
In this section we estimate the integrals in \eqref{eq:integral} over $M\ge1.4$ or $|\theta|\ge5\ang$.
For $K=7,9$ we also include the integrals at $\theta=\pm3\ang$.
For $11\le K\le37$ and $512<\mu\le n^2/2$, we first sharpen \eqref{eq:T} as follows.
\begin{equation}\label{eq:outerabel}
 T_y\ge-0.22W\quad(M\le6),\qquad
 2\sin(|y|/2)T_y\le\omega-0.10\quad(1.4\le M\le2).
\end{equation}
In \eqref{eq:TVdef} let $b_j$ denote the weight of $\cos(h_jy)$ in $T_y$ and let $b_{n+1}=0$.
By partial summation $2\sin(|y|/2)T_y=\sum_{j=1}^n(b_j-b_{j+1})\sin(j|y|)$, where $\sum_{j=1}^n j(b_j-b_{j+1})=W$.
For $x>0$ we have $\sin x/x\ge-0.218$.
To see this, note that the first minimum is $-1/\sqrt{1+x^2}$ at the root $x>4.49$ of $\tan x=x$ in $(\pi,3\pi/2)$, and that the subsequent minima are larger.
Now $b_j\ge b_{j+1}$ and $|y|/(2\sin(|y|/2))\le(1-36/6144)^{-1}$ for $0<|y|\le6/16$, proving the first inequality in \eqref{eq:outerabel}.

Now let $1.4\le M\le2$ and, for $s=1.7,2$, let $k=\lceil sl\rceil$ and $k'=\min\{n,\lfloor6.62/|y|\rfloor\}$.
For $k\le j\le k'$ we have $1.4s\le j|y|\le6.62$, whence $\sin(j|y|)\le\sin(1.4s)$.
By \eqref{eq:wgdef}, $w\ge w_1$ and $w_1''(u)=(\cosh u-2)w_1(u)^2\ge0$ for $u\ge1.7-1/16$.
By convexity, $b_k\ge w_1((k-1/2)/l)\ge w_1(s+1/32)$.
If $k'<n$, then $L>2$, $p=1$ and $u_{k'+1,\eps}\ge k'/l\ge3.31-1/16$.
Together with $b_{n+1}=0$ this implies $b_k-b_{k'+1}\ge d_s:=w_1(s+1/32)-w_{0.5}(3.31-1/16)$.
Since $[\lceil2l\rceil,k']\subseteq[\lceil1.7l\rceil,k']$ and $b_1\le\omega$, we infer that
\[
 2\sin(|y|/2)T_y\le b_1-(1-\sin 2.38)d_{1.7}-(\sin 2.38-\sin 2.8)d_2<\omega-0.10.
\]
This proves the second inequality in \eqref{eq:outerabel}.

\begin{lemma}\label{lem:outernew}
Suppose that $11\le K\le37$, $512<\mu\le n^2/2$ and $K^2\le10W$.
Then the sum of the integrals of $|f_\theta(x)|$ in \eqref{eq:integral}, taken over the region where $M\ge1.4$ or $|\theta|\ge5\ang$, is less than $3.5/K^2$.
\end{lemma}
\begin{proof}
We first consider $M\ge1.4$.
Let $W_*=\max\{31.96\omega,K^2/10\}$ and $l_*=W_*/0.76$, so that $W\ge W_*$ and $l\le l_*W/W_*$ by \eqref{eq:scale} and \eqref{eq:moments}.
We divide $[1.4,\pi l]$ at $1.6,2,2.5,3,5,10$ and let the left endpoint of each interval be $r$.
For $r/l\le|y|\le\pi$ and $l\ge16$ we have $2\sin(|y|/2)\ge(r/l)(1-r^2/6144)$.
If $r<2$, then $l_*(\omega-0.10)/r\ge0.22W_*$ and we use both inequalities in \eqref{eq:outerabel}.
For $r\ge2$ we use \eqref{eq:T}.
Also, $|V_y|\le\omega/2$.
We deduce that
\[
 \sqrt{T_y^2+V_y^2}\le \kappa_r W/W_*,\qquad
 \kappa_r=\sqrt{\left(\frac{l_*(\omega-0.10\,\mathbf1_{r<2})}{r(1-r^2/6144)}\right)^2+\omega^2/4}.
\]
The expression $T_y\cos(\theta-\lambda y)-V_y\sin(\theta-\lambda y)$ has mean zero over $\cT$.
Comparing the exponential with its chord on $[-\kappa_r W/W_*,\kappa_r W/W_*]$, we infer from \eqref{eq:abel} that $\sum_{\theta\in\cT}|f_\theta(x)|\le2.01K\ee^{-cW}\cosh(\kappa_rW/W_*)$.

Since $\omega<0.553$ and $W_*\ge31.96\omega$, we have $\kappa_r/W_*<0.427$ and $cW_*-\kappa_r>6$.
In the expansion of $\ee^{-cW}\cosh(\kappa_rW/W_*)$ both exponentials decrease for $W/W_*\ge1$ even after multiplication by $(W/W_*)^{3/2}$ arising from $\sqrt l$ and the length of the last interval.
On integrating over both signs of $y$ with $\dd X=\sqrt{lB}\dd M$, we find that an upper bound for $K^2$ times this contribution is
\begin{equation}\label{eq:outerlarge}
 4.02 K^3\sqrt{4.1l_*}\,\ee^{-cW_*}\sum_r \ell_r\cosh \kappa_r ,
\end{equation}
where $\ell_r$ is the interval length for $r<10$ and $\ell_{10}=\pi l_*$.

For $K=11,13,15$, the expression in \eqref{eq:outerlarge} is less than $2.92,2.59,0.08$, respectively.
For $K\ge13$ we have $W_*=K^2/10$ and $\kappa_r/W_*$ is decreasing, whence $\dd\kappa_r/\dd\log K\le2\kappa_r$.
The logarithmic derivatives of $K^3\sqrt{l_*}\ell_r$ and $\ee^{-cW_*}\cosh\kappa_r$ with respect to $\log K$ are bounded above by $6$ and $-2(cW_*-\kappa_r)<-12$, respectively.
Consequently, \eqref{eq:outerlarge} decreases for $K\ge13$.

We next consider $M\le1.4$ and set $v=\cos\theta$.
In view of $|J|\le\omega$ we have $\cosh(J\sin\theta)\le\ee^{\omega^2/2}$.
It follows from \eqref{eq:global} that the mean of $|f_\theta|$ and $|f_{-\theta}|$ can be bounded above by $2.01\exp(-(c-v)W-vE+\omega^2/2)$.
This includes the single angle $\pi$.
For $v<0$ we infer from \eqref{eq:outerabel} that $W-E=T_y\cos(\lambda y)+V_y\sin(\lambda y)\ge-0.22W-1.4\omega/64$.
There are at most $(K+1)/2$ angles with $v<0$.
With $\omega^2/2+1.4\omega/64<0.17$, $K^2$ times their contribution is bounded above by
\[
 2.01\cdot2.8 K^2\frac{K+1}2\sqrt{4.1l_*}\,\ee^{-(c-0.22)W_*+0.17}.
\]
Substitution of $K=11,13,15$ and monotonicity for $K\ge13$ give the bounds $0.27$ for $K\le13$ and $0.006$ for $K\ge15$.

Finally, let $M\le1.4$ and $|\theta|=(5+2j)\ang<\pi/2$ for an integer $j\ge0$.
The function $\sin x/x$ decreases on $(0,\pi)$, whence $1-\cos(Mu)\ge0.247M^2u^2$ for $u\le2$.
By \eqref{eq:trunc}, $E\ge0.247\cdot0.719lM^2\ge0.177lM^2$.
Note that $v\ge\sin(\ang/2)\ge1/K$.
Integrating $\sin s\ge2s/\pi$ and using $W\ge K^2/10$, we get $(\cos(5\ang)-v)W\ge\pi((5+2j)^2-25)/10\ge2.4\pi j$.
Using $\omega^2/2<0.16$, extending the Gaussian integrals to the real line and summing a geometric series for $j\ge1$, we arrive at the upper bound
\[
 4.02K^2\sqrt{\frac{4.1\pi}{0.177}}\,\ee^{0.16-(c-\cos(5\ang))W_*}
 \left(\frac1{\sqrt{\cos(5\ang)}}+\frac{\sqrt{37}}{\ee^{2.4\pi}-1}\right)
\]
for $K^2$ times this contribution.
For $K=11$ and $13$, this expression is less than $0.022$ and $0.343$, respectively.
For $15\le K\le37$ we have $\cos(5\ang)\ge0.5$ and integration of $\sin s\ge s-s^3/6$ gives $(c-\cos(5\ang))W_*\ge(24\pi^2/20)(1-26\pi^2/(12K^2))$.
For $b>0$ the function $K^2\exp(b/K^2)$ has no interior maximum.
The resulting bound is less than $0.68$ at both endpoints and hence throughout the interval.
Adding the three estimates separately for $K=11$, $K=13$ and $K\ge15$ proves the lemma.
\end{proof}

For $K=7,9$ we use a quadratic approximation to the logarithm in $\mathcal L_\theta$.
For a real-valued function $g$ on $[0,L]$ let
\begin{equation}\label{eq:weightedU}
 U(\theta,y;g):=\tfrac12\sum_{j,\eps}g(u)\cos(\eps\theta+\xi y).
\end{equation}
This sum is obtained from $T_y\cos(\theta-\lambda y)-V_y\sin(\theta-\lambda y)$ by replacing $w$ by $g$ in \eqref{eq:TVdef}.

We shall need two integral estimates.
If $0<r<s$ and $F$ is concave on $[r^2,s^2]$, we substitute $v=x^2$, use $1/(2x)\le1/(2r)$ and replace $F$ by its chord to get
\begin{equation}\label{eq:chord}
\int_r^s\ee^{-F(x^2)}\dd x\le\mathcal I(F;r,s):=\frac{s^2-r^2}{2r}
 \frac{\ee^{-F(r^2)}-\ee^{-F(s^2)}}{F(s^2)-F(r^2)}.
\end{equation}
At equal endpoint values the quotient is interpreted by continuity.
For $a,r>0$ and integers $j\ge0$ let $P_j(a,r):=\int_0^r x^j\ee^{-ax^2}\dd x$.
Integration by parts on $[r,\infty)$, using $0<1/x^2\le1/r^2$, gives
\begin{equation}\label{eq:gtail}
 \frac{\ee^{-ar^2}}{2ar+1/r}\le\int_r^\infty\ee^{-ax^2}\dd x
 =\frac{\sqrt\pi}{2\sqrt a}-P_0(a,r)\le\frac{\ee^{-ar^2}}{2ar}.
\end{equation}
Similarly, on $[0,r]$ we get
\begin{equation}\label{eq:gmom}
 2aP_{j+2}(a,r)=(j+1)P_j(a,r)-r^{j+1}\ee^{-ar^2},\qquad
 P_1(a,r)=\frac{1-\ee^{-ar^2}}{2a}.
\end{equation}

For $1/2\le r\le1$ and $0\le v\le\infty$ let
\begin{equation}\label{eq:IGdef}
 I_r(v)=\int_0^v u^2 w_r(u)\dd u,\qquad G_r(v)=\int_0^v u g_r(u)\dd u,
\end{equation}
where $w_r$ and $g_r$ are defined in \eqref{eq:wgdef}, so that $I_1=I$.

\begin{lemma}\label{lem:lb}
Let $5\le K\le37$ and $512<\mu\le n^2/2$.
Then $lB\ge19.1$, where $l$ and $B$ are defined in \eqref{eq:lscale} and \eqref{eq:momdef}.
\end{lemma}
\begin{proof}
By \eqref{eq:Iseries} we have $0.796<I(2)<0.8$.
Expanding $g_1$ in powers of $\ee^{-u}$, we see that $G_1(\infty)-G_1(2)$ is bounded below by $2\sum_{j=1}^4(-1)^{j-1}\ee^{-2j}(2/j+1/j^2)$, whence $G_1(2)<0.876$.
We have $w_c-w_1\ge(1-c)w_1^2$ and $g_1-g_c\ge-(1-c)w_1'$.
By the Cauchy--Schwarz inequality with weight $u^2$ and integration by parts, respectively, we obtain
\[
 I_c(2)\ge I(2)+\frac{3(1-c)}8 I(2)^2,\qquad
 G_c(2)\le G_1(2)-(1-c)(\tanh 1-2w_1(2)) .
\]

Suppose first that $p=1$.
For $u>0$ the ratio $u/(c+\ee^{-u})$ of the integrands increases with $u$, so that $I_c(L)/G_c(L)$ and $I_c(L)/\sqrt{G_c(L)}$ increase with $L$.
By \eqref{eq:quaderrors} we have $l^2G_c(L)\ge\mu-0.375>511.625$.
Therefore, $lB\ge lI_c(L)-1.5/l\ge0.796\sqrt{511.625/0.876}-1.5/16>19.1$.

Suppose now that $L=2$.
By concavity of $\tanh$ we have $g_c(pu)\le g_1(pu)\le1-p\tanh(u/2)$.
Together with $G_1(2)<0.876$ this gives
\[
 511.625<l^2\int_0^2 u g_c(pu)\dd u
 \le l^2\int_0^2u(1-p\tanh(u/2))\dd u
 \le l^2(2-1.124p).
\]
Let $P(p)=\int_0^2u^2w_1(pu)\dd u$.
The function $-w_1'(u)/u=w_1(u)\tanh(u/2)/u$ decreases for $u>0$, so that $x\mapsto w_1(\sqrt{x})$ is convex.
Using its tangent at $x=u^2$ and integrating by parts, we find that
\[
 P(p)\ge I(2)+\tfrac12(3I(2)-8w_1(2))(1-p^2)
 \ge 0.796+0.354(1-p^2).
\]
For $1/4\le p\le1$ the derivative of $(1.15-0.354p^2)/\sqrt{2-1.124p}$ has the sign of the quadratic $1.124(1.15-0.354p^2)-1.416p(2-1.124p)$.
This quadratic decreases on $[1/4,1]$, so the quotient attains its minimum at an endpoint.
For $0\le p\le1/4$, $2w_1(pu)=1-\tanh^2(pu/2)\ge1-p^2u^2/4$ gives the sharper bound $P(p)\ge4/3-0.8p^2$.
In either case $lP(p)\ge19.2$ and consequently $lB\ge lP(p)-1.5/l\ge19.1$.
\end{proof}

For the rest of this section we let $7\le K\le37$ and use the notation of Sections~\ref{sec:integral} and~\ref{sec:opposite} with
\begin{equation}\label{eq:unirange}
 \mu_0<\mu\le n^2/2,\qquad
 \mu_0=\begin{cases}194&K=7,\\285&K=9,\\512&11\le K\le37.\end{cases}
\end{equation}
Let $A=lB$.
We divide the sum in \eqref{eq:integral} by $8\beta\ang$, with $\beta$ as in \eqref{eq:betadef}.

\begin{lemma}\label{lem:unibounds}
Suppose that \eqref{eq:unirange} holds.
For $K\ge11$ suppose in addition that $K^2\le10\min\{l,W\}$.
Then we have the following lower bounds for $l$ and $A=lB$.
\[
\begin{array}{|c|c|c|c|c|c|}\hline
 &\multicolumn{2}{c|}{l}&\multicolumn{3}{c|}{A}\\ \hline
 K& L=2 & L>2 & L=2 & 2<L\le3.3 & L>3.3\\ \hline
 7&10&10.95&12&11.6&22.5\\
 9&12&13.4&14.2&14.2&22.5\\
 11\text{--}37&\multicolumn{2}{c|}{\max\{16,K^2/10\}}&\max\{19.1,0.078K^2\}&19.1&35\\ \hline
\end{array}
\]
For $K=7,9$, we have $B\le1.42$ for $L=2$ and $B\le3.5$ for $L>2$.
Moreover, $W/l\ge0.79$ for $K=7$, $W/l\ge0.77$ for $K=9$, and $W\ge\max\{31.96\omega,K^2/10\}$ for $K\ge11$.
For $K=9$, the left-hand side of \eqref{eq:trunc} is at least $0.69$.

The sum of the integrals of $|f_\theta(x)|$ in \eqref{eq:integral} over $M\ge1.4$ or $|\theta|\ge5\ang$ ($|\theta|\ge3\ang$ for $K=7,9$), divided by $8\beta\ang$, is less than the corresponding entry below.
\[
\begin{array}{|c|c|c|c|}\hline
 K&L=2 & 2<L\le3.3 & L>3.3\\ \hline
 7&0.28&0.36&0.24\\
 9&0.17&\multicolumn{2}{c|}{0.26}\\
 11\text{--}37&\multicolumn{3}{c|}{0.14}\\ \hline
\end{array}
\]
\end{lemma}
\begin{proof}
For $L=2$ we have $2l=n\ge\sqrt{2\mu}$.
For $L>2$ we have $p=1$, whence $l^2G_c(L)\ge\mu-0.375$ by \eqref{eq:quaderrors} and \eqref{eq:IGdef}, and $G_c(\infty)=\pi^2/6-\ang^2/2$ by the proof of Lemma~\ref{lem:moments}.
This gives the bounds for $l$.
For $K\ge11$, Lemmas~\ref{lem:moments} and~\ref{lem:lb} give $A\ge\max\{19.1,0.078K^2\}$ and \eqref{eq:scale} gives $W\ge31.96\omega$.

For $K=7,9$ we argue as in the proof of Lemma~\ref{lem:lb}.
We use the monotonicity of $I_c(L)/\sqrt{G_c(L)}$ for $p=1$.
For $L=2$ let $P(p)=\int_0^2 u^2w_1(pu)\dd u$ as in the proof of Lemma~\ref{lem:lb}.
The estimates for $p\le1/4$ and $p\ge1/4$ yield $P(p)/\sqrt{2-1.124p}\ge0.796/\sqrt{0.876}$.
In either case we obtain $A\ge0.796\sqrt{(\mu-0.375)/0.876}-1.5/l$.
For $L=2$, $P(p)\ge0.796$ and the Cauchy--Schwarz inequality with weight $u^2$ allow us to multiply the first term in the bound for $A$ by $1+3(1-c)\cdot0.796/8$.

For $L>3.3$ and every $K$ in \eqref{eq:unirange} we use the monotonicity of $I_c(L)/\sqrt{G_c(L)}$ and the inequality $I_c\ge I$.
Integrating $ug_c(u)\ge2cu\ee^{-u}/(1+\ee^{-u})^2$ over $u\ge3.3$, we find that
\[
 A\ge I(3.3)\sqrt{(\mu-0.375)/G_c(3.3)}-1.5/l,\qquad
 G_c(3.3)\le G_c(\infty)-\frac{8.6c\ee^{-3.3}}{(1+\ee^{-3.3})^2}.
\]
Note also that $I(3.3)\ge\pi^2/3-2\ee^{-3.3}(3.3^2+6.6+2)>1.852$.
Substitution yields the lower bounds for $A$ in the first table.
For $K\ge11$ we have $\beta\ge1/K$ and $3.5/(8\pi)<0.14$, so Lemma~\ref{lem:outernew} gives the bound in the second table.

It remains to deal with $K=7,9$.
For $p=1$, $w_c\le2w_1/(1+c)$ and \eqref{eq:quad} give $B\le1.5/l^2+2\pi^2/(3(1+c))$.
For $L=2$ we have $w\le1/(1+c)$, so that $2\pi^2$ may be replaced by $8$.
For $K=9$ the sum in \eqref{eq:trunc} equals $B\ge0.796-1.5/l^2$ if $L=2$, and is at least $0.796-1.5/l^2-1.083/l>0.69$ otherwise.

Let $F(v)=\int_0^v w_c(u)\dd u$ and $W_2=\tfrac12\sum_{j,\eps}w(u)^2$.
We shall use $W\ge W_*$, $W/l\ge d$, $W_2/W\ge b$ and $B\le D$ with the constants in the following table.
The last three columns are upper bounds for the sums $I_0,I_3,I_*$ of integrals $\int\exp(\mathcal L_\theta)\dd x$ with $\mathcal L_\theta$ as in \eqref{eq:EJdef} and both signs of $y$ included.
For $M\le1.4$, $I_0$ is the sum for the five angles with $\cos\theta\le0.223$, and $I_3$ is the sum for $\theta=\pm3\ang$ if $K=9$, with $I_3=0$ if $K=7$.
For $M\ge1.4$, $I_*$ is the sum over all $\theta\in\cT$.
\begin{equation}\label{eq:anglebounds}
\begin{array}{|c|c|c|c|c|c|c|c|c|}\hline
 K&L&W_*&d&b&D&I_0&I_3&I_*\\ \hline
 7&2&10.3&0.79&0.395&1.42&0.035&0&0.077\\
 7&(2,3.3]&11.56&0.79&0.34&3.5&0.0253&0&0.0645\\
 7&(3.3,\infty)&11.56&0.93&0.34&3.5&0.0235&0&0.036\\
 9&2&12.27&0.77&0.385&1.42&0.005&0.047&0.0134\\
 9&(2,\infty)&13.63&0.77&0.33&3.5&0.0033&0.042&0.012\\ \hline
\end{array}
\end{equation}
By \eqref{eq:quad}, $W/l\ge F(L)-1/(6l^2)$.
Here $F(2)=2\arctan(\tanh(1)\tan(\ang/2))/\sin\ang$ exceeds $0.793$ for $K=7$ and $0.780$ for $K=9$, while $F(3.3)\ge\ang/\sin\ang-2\ee^{-3.3}$.
For $L=2$, the argument leading to \eqref{eq:scale} gives $W\ge\omega\sqrt{2\mu-0.75}-1/(6l)$, while $W_2/W\ge W/n$ by the Cauchy--Schwarz inequality.

For $L>2$ the derivative of $F(L)/\sqrt{G_c(L)}$ has the sign of $2G_c(L)-LF(L)(c+\ee^{-L})$.
The last expression decreases if $Lw_c(L)(c+\ee^{-L})<F(L)(c+(1-L)\ee^{-L})$.
This inequality holds at $L=2$.
For $L\ge2$ we have $L\sinh L/(\cosh L+c)\ge L\tanh(L/2)>1$, so that $Lw_c(L)(c+\ee^{-L})$ decreases with $L$, whereas $F(L)(c+(1-L)\ee^{-L})$ increases.
It follows that the infimum of $F(L)/\sqrt{G_c(L)}$ is the smaller of its limits at $2$ and at infinity.
By $G_c(2)<0.876$ and $F(\infty)=\ang/\sin\ang$ the ratio is at least $0.832$ for $K=7$ and $0.81$ for $K=9$.
Combining this with $l^2G_c(L)\ge\mu-0.375$ and $W\ge lF(L)-1/(6l)$ gives $W\ge W_*$.

For $L>2$ we have $p=1$, so that $W_2/W$ is a weighted mean of the decreasing values $w_c(u)$.
Extending both sums to all $j\ge1$ can therefore only decrease the quotient.
Differentiation of $\sinh u/(\cosh u+c)$ gives $\int_0^\infty w_c(u)^2\dd u=(1-cF(\infty))/(1-c^2)$.
By \eqref{eq:quad} we arrive at
\[
 \frac{W_2}W\ge
 \frac{(1-cF(\infty))/(1-c^2)-F(\infty)/(2l^2)}{F(\infty)+1/(6l^2)}
 \ge b ,
\]
where we have used $|(w_c^2)''|\le4w_c^2\le4w_c$.

For $-1\le v\le0.106$ we have $\log(1+v)\le v-0.46v^2$.
Since $\omega(1-c)<0.106$ we can use this in the proof of \eqref{eq:global} for all $\theta\in\cT$ and $|y|\le\pi$ to obtain
\begin{equation}\label{eq:quadraticL}
 \mathcal L_\theta\le-cW-0.46(c^2+0.5)W_2+
U(\theta,y;g)-U(2\theta,2y;0.23w^2),\qquad g:=w+0.92cw^2.
\end{equation}
Both $g$ and $0.23w^2$ are non-increasing, with values at zero less than $0.756$ and $0.064$, respectively.
First we estimate $I_0$.
Let $T_g,V_g,J_g$ denote the sums $T_y,V_y,J$ in \eqref{eq:TVdef} and \eqref{eq:EJdef} with $w$ replaced by $g$.
For $M\le1.4$ we have $|y|=M/l\le0.14$, and partial summation as in \eqref{eq:outerabel} yields $T_g\ge-0.22(W+0.92cW_2)$.
Consequently, $T_g\cos(\lambda y)\cos\theta\le0.223(W+0.92cW_2)$ for $\cos\theta\le0.223$.
By the proof of \eqref{eq:V}, $|V_g\sin(\lambda y)|\le0.378\cdot0.07<0.028$ and $|J_g|\le0.756$.
Using $|U(2\theta,2y;0.23w^2)|\le0.23W_2$, we find that the mean of $\exp(\mathcal L_\theta)$ at opposite angles, or its value at $\pi$, is bounded above by
\[
 \cosh(0.756)\exp\!\big(0.028-(c-0.223)W-0.46(c^2-0.446c)W_2\big).
\]
Let $l_*=W_*/d$, so that $l\le l_*W/W_*$.
After replacing $W_2$ by its lower bound $bW$, we see that the exponential decreases with $W$ even after multiplication by the factor $\sqrt{W/W_*}$ arising from $\dd X=\sqrt{lB}\dd M$.
Substitution of $W=W_*$ and $W_2=bW_*$ and multiplication by $5\cdot2.8\sqrt{Dl_*}$ yield the bounds for $I_0$ in \eqref{eq:anglebounds}.

For $K=9$ we have $\cos(3\ang)=0.5$.
To estimate $I_3$ we use the tangent to the logarithm at $1-(c-0.5)w(u)$.
Now $c-0.5>0.439$.
By its power series $\log(1-0.439v)/v$ is decreasing and concave.
The mean of $w$ with weights $w/(2W)$ is $W_2/W\ge b$, whence
\[
 \mathcal L_{\pm3\ang}\le\frac Wb\log(1-0.439 b)-E'/2\mp J'\sin(3\ang),
\]
where $E'$ and $J'$ are obtained from $E$ and $J$ by replacing $c$ by $0.5$ in the weight.
By the proof of \eqref{eq:V} we have $|J'|\le2/3$.
Moreover, $1-\cos(Mu)\ge0.247M^2u^2$ for $u\le2$, so that $E'\ge0.247\cdot0.69lM^2\ge0.17lM^2$ by the bound for the sum in \eqref{eq:trunc}.
Adding the contributions of the two angles and extending the Gaussian integral to the whole real line, we find that
\begin{align*}
 I_3&\le2\cosh(0.578)(1-0.439b)^{W_*/b}\sqrt{lD}
 \int_{-\infty}^{\infty}\ee^{-0.085lM^2}\dd M\\
 &=2\sqrt{\frac{D\pi}{0.085}}\cosh(0.578)(1-0.439b)^{W_*/b}.
\end{align*}

It remains to bound $I_*$ for $M\ge1.4$.
First we show that $2\sin(|y|/2)|T_g|\le0.756-0.12$ for $1.4\le M\le2$.
To this end, note that $g_0(s):=w_c(s)+0.92cw_c(s)^2$ is convex for $s\ge1.6$.
Since $l\ge10$, we may take $d_s=g_0(s+0.05)-g_0(3.21)$ for $s=1.7,2$ in the proof of \eqref{eq:outerabel}.
The inequality $(1-\sin2.38)d_{1.7}+(\sin2.38-\sin2.8)d_2>0.12$ yields $2\sin(|y|/2)T_g\le0.756-0.12$.
For the lower estimate let $b_j$ be the weights in $T_g$, with $b_{n+1}=0$.
If $L=2$, then $j|y|\le4$ and partial summation yields $2\sin(|y|/2)T_g\ge b_1\sin4>-0.573$.
If $L>2$, then $p=1$ and $\sin(j|y|)\ge0$ for $j\le k=\lfloor3l/2\rfloor$.
In view of $k/l\ge1.5-1/l$, we have $2\sin(|y|/2)T_g\ge-b_{k+1}\ge-g_0(1.4)>-0.42$.

Let $A_*=(c+0.46(c^2+0.5)b)W_*$ and, for $0<r\le16$, let $\mathcal P_r(u)=l_*u/(r(1-r^2/2400))$.
On the intervals with successive endpoints $1.4,1.6,2,2.5,3,5,10,\pi l-4$, let $r$ be the left endpoint and
\[
 S_{r,1}=\sqrt{\mathcal P_r(0.756-0.12\,\mathbf1_{r<2})^2+0.378^2},\qquad
 S_{r,2}=\sqrt{\mathcal P_{2\min\{r,4\}}(0.064)^2+0.032^2}.
\]
Consider the amplitudes of the two trigonometric sums in \eqref{eq:quadraticL}.
For the first we use the estimate for $T_g$ if $r<2$, and \eqref{eq:T} otherwise, together with $|V_g|\le0.378$.
For the second, partial summation gives the denominator $2\sin|y|$ in place of $2\sin(|y|/2)$.
Note that $r/l\le |y|\le\pi-4/l$ implies $\sin|y|\ge\sin(\min\{r,4\}/l)$.
Using $\sin v\ge v-v^3/6$ and $l\ge10$ in both estimates gives the upper bounds $S_{r,1} W/W_*$ and $S_{r,2} W/W_*$, respectively.
On the last interval $\pi l-4\le M\le\pi l$ we use $S_{16,1}$ in view of $\pi l-4>16$ and estimate the second sum by $0.23W_2$.
Combining the bound $0.23W_2$ with $-0.46(c^2+0.5)W_2$ before using $W_2\ge bW$, we may take $S_{16,2}=0.23 bW_*$.

For $S\ge0$ and $\psi\in\mathbb R$ we have
\[
 \exp(S\cos(\theta-\psi))=\sum_{i,j\ge0}\frac{(S/2)^{i+j}}{i!j!}\ee^{\ii(i-j)(\theta-\psi)}.
\]
Summation over $\theta\in\cT$ retains only the terms with $K\mid i-j$, for which $\ee^{\ii(i-j)(\theta-\psi)}=1$ when $\psi\in\cT$.
It follows that $\sum_{\theta\in\cT}\exp(S\cos(\theta-\psi))$ is maximal for $\psi\in\cT$, and this maximum increases with $S$.
In the sum below $r$ runs through $1.4,1.6,2,2.5,3,5,10,16$, with $16$ corresponding to $[\pi l-4,\pi l]$.
Let $\ell_r$ be the interval length for $r<10$ and let $\ell_{10}=\pi l_*$ and $\ell_{16}=4$.
Since $A_*-S_{r,2}-S_{r,1}>5$ for each $r$, the exponentials decrease for $W/W_*\ge1$ even with the factor $(W/W_*)^{3/2}$ arising from the interval length and the change of variable.
Taking $W/W_*=1$ in this bound gives
\begin{equation}\label{eq:angleaverage}
 I_*\le 2\sqrt{Dl_*}\sum_r\ell_r\ee^{S_{r,2}-A_*}
 \sum_{j=0}^{K-1}\exp(S_{r,1}\cos(2\pi j/K)).
\end{equation}
Substitution in \eqref{eq:angleaverage} yields the bounds for $I_*$ in \eqref{eq:anglebounds}.

Finally, $|f_\theta|=2|\cosh(\lambda z+\ii\theta)|\exp(\mathcal L_\theta)$, with $|\cosh(\lambda z+\ii\theta)|\le\cosh(|\lambda|/l)<1.001$.
For $K=9$, $M\le1.4$ and $|\theta|=3\ang$ we have $|\cosh(\lambda z+\ii\theta)|\le\sqrt{\cos^2(\pi/3-1.4\cdot7/216)+\sinh^2(7/216)}<0.54$.
We have $\beta\ge1/K$ and, for $L=2$, $\beta\ge(1+(K-2)f(2))/K$.
The upper bound $(1.001(I_0+I_*)+0.54I_3)/(4\beta\ang)$ together with \eqref{eq:anglebounds} proves the assertion.
\end{proof}

\section{The main integrals and the difference inequality}\label{sec:conclusion}

In view of Lemma~\ref{lem:unibounds}, it remains to estimate the sum of the integrals for $\theta=\pm\ang$ and, if $K\ge11$, also for $\theta=\pm3\ang$, in the range $M\le1.4$.
The main contribution comes from a neighbourhood of $y=0$ in the integrals for $\theta=\pm\ang$.
For a lower bound on the real part in \eqref{eq:opposite}, we estimate the phase $\phi$ in \eqref{eq:phase} and the factor $A_\theta$ separately.
For the application in Section~\ref{sec:direct} we allow $K\ge5$ and $0<\mu\le n^2/2$ up to and including Lemma~\ref{lem:unitail}, subject to the further assumptions in each statement.

We first describe how the two estimates will be combined.
Let $Y=Y_1+\ii Y_2$, where $Y_1,Y_2$ are continuous real-valued functions of $X$.
Suppose that on $0\le X\le R$ we have
\[
 \ee^{-a_1X^2}\le H\le\ee^{-a_2X^2},\quad
 -d_1 X^3\le\phi\le0,\quad Y_1\ge s_0-u_0X^2,\quad Y_2\ge-v_0-w_0X ,
\]
where the constants are non-negative, $a_1,a_2>0$, $s_0\ge u_0R^2$ and $d_1 R^3\le\pi/2$.
Note that $Y_1\ge0$, $\cos\phi\ge\max\{0,1-d_1^2X^6/2\}$ and $0\le-\sin\phi\le d_1X^3$.
Consequently $HY_1\cos\phi$ is bounded below by $\ee^{-a_1X^2}(s_0-u_0X^2)(1-d_1^2X^6/2)$.
Since $-HY_2\sin\phi\ge-d_1X^3(v_0+w_0X)\ee^{-a_2X^2}$, we get
\begin{equation}\label{eq:sinint}
 \int_0^R H\operatorname{Re}(\ee^{\ii\phi}Y)\dd X
 \ge s_0P_0-u_0P_2-\tfrac12d_1^2(s_0P_6-u_0P_8)-d_1(v_0P_3+w_0P_4),
\end{equation}
where $P_j=P_j(a_1,R)$ for $j=0,2,6,8$ and $P_j=P_j(a_2,R)$ for $j=3,4$.
In applying \eqref{eq:gmom} to the even indices we use the lower bound for $P_0$ in \eqref{eq:gtail} for positive summands and the upper bound for negative ones.
For the odd indices we start with $P_1$.

We use the notation $U=\cosh s$, $V=\sinh s$, $\kappa=\cos r$ and $N_\theta$ of \eqref{eq:innerden}.
\begin{lemma}\label{lem:innerphase}
For $\theta=\ang$ and $0\le M=ly\le0.65$ the functions $\phi$ and $H$ in \eqref{eq:phase} satisfy
\[
 -0.18\sqrt{B_4/(lB^2)}\,X^3\le\phi\le0,\qquad
 \log H\ge\frac{1+c}{4M^2}\log\left(1-\frac{1-\cos(2M)}{1+c}\right)X^2\ge-0.556X^2,
\]
where the middle bound at $M=0$ is understood by continuity.
\end{lemma}
\begin{proof}
For each $\xi$ let $s=t\xi$, $r=y\xi$, $N=N_{\ang}$ and $D=U+c$.
The factors at $\pm\ang$ have product $2\ee^{-\xi z}(\cosh(\xi z)+c)$.
Recall that the choice of $t$ in \eqref{eq:saddle} makes the linear term in the argument of $\ee^{-\ii\mu y}G_{\ang}(z)$ vanish.
We can therefore write
\[
 \phi=-\frac12\sum_\xi\left(\arg(\cosh(s+\ii r)+c)-\frac{Vr}{D}\right),
 \qquad
 \log H=\frac14\sum_\xi\log\frac{N}{D^2},
\]
where the arguments are continuous from $r=0$ and the sum includes both values of $\xi$ for each $j$.
Differentiation of the expression in parentheses with respect to $r$ gives
\begin{equation}\label{eq:innerarg}
 \frac{\mathrm d}{\mathrm d r}\left(\arg(\cosh(s+\ii r)+c)-\frac{Vr}{D}\right)
 =\frac{1-\kappa}{D}\frac{V(c(U-c)+1+\kappa)}{N}.
\end{equation}

We claim that the last fraction in \eqref{eq:innerarg} lies in $[0,1.08]$.
Its non-negativity follows from $U\ge1$, $V\ge0$ and $\kappa\ge-1$.
For $\kappa\ge0$, we note that $U(U-V)\ge1/2$, $1-c^2\le0.36$ and $(1-c)V(2-U)\le0.2\sqrt{3(U-1)}(2-U)\le2/15$ for $1\le U\le2$.
Noticing also that $U-1-c\ge0$ for $U\ge2$ and $2Uc\ge V$, we infer that
\[
 N-V(c(U-c)+1+\kappa)=U(U-V)-(1-c^2)+(1-c)V(U-1-c)+(2Uc-V)\kappa+\kappa^2\ge0.
\]
If $\kappa<0$, then $r>\pi/2$ and $s=\xi/l>\pi/1.3$, so that $U>5.5$ and $-\kappa\le0.05U$ as in the proof of Lemma~\ref{lem:innerdelta}.
Using $c(U-c)+1+\kappa\le U+\kappa$ and $N\ge(U+\kappa)^2-0.36$, we see that the fraction does not exceed $1/(0.95(1-0.36/(0.95\cdot5.5)^2))<1.08$.
Integrating \eqref{eq:innerarg} with $1-\cos r\le r^2/2$ and using the Cauchy--Schwarz inequality and the definitions of $B,B_4$, we arrive at
\[
 0\le-\phi\le 0.18 X^3\frac{\sum_\xi \xi^3w(u)}{2\sigma^3}
 \le 0.18 X^3\sqrt{\frac{B_4}{lB^2}}.
\]

It remains to estimate $\log H$.
For $M=0$ we have $H=1$, so we may assume $M>0$.
Let $b_1=(1-\cos r)/D$.
For $\xi\le2l$ we have $r\le2M\le1.3$, while for $\xi>2l$ we have $D>4$.
In either case $b_1<1$, so that \eqref{eq:innerden} gives $\log(N/D^2)\ge2\log(1-b_1)$.

For $\xi\le2l$ we see from the logarithmic series that $-D\log(1-b_1)/r^2$ decreases with $D$.
We may therefore replace $D$ by $1+c$ in estimating this quotient from above.
For $D=1+c$ the ratio of the derivatives of $-(1+c)\log((c+\cos r)/(1+c))$ and $r^2$ is $(1+c)\sin r/(2r(c+\cos r))$.
The derivative of this ratio has the sign of $r-\sin r\cos r-c(\sin r-r\cos r)\ge(1+\cos r)(r-\sin r)\ge0$.
Since both functions vanish at zero, $-(1+c)\log((c+\cos r)/(1+c))/r^2$ increases with $r$ on $(0,1.3]$ and tends to $1/2$ as $r\to0$.

For $\xi>2l$ we have $s=\xi/l>2$, and $1+s^2/2+s^4/24\ge s^2-1/2$ implies $D\ge s^2$.
In particular, $b_1\le M^2/2<0.212$.
Note that $r^2/2-(1-\cos r)-(1-\cos r)^2/6$ vanishes with its first derivative at zero and has second derivative $2(1-\cos r)^2/3$.
We can now bound the logarithm by
\[
 -\log(1-b_1)\le b_1+b_1^2/(2(1-b_1))\le b_1+Db_1^2/6\le r^2/(2D).
\]
In both cases $-D\log(1-b_1)/r^2$ is bounded above by its value at $(D,r)=(1+c,2M)$, and in turn by its value at $(1.809,1.3)$, which is smaller than $0.556$.
Summing over $\xi$ and recalling that $\sum_\xi r^2/(2D)=X^2$ completes the proof.
\end{proof}

We next turn to the factor $A_\theta$ in \eqref{eq:opposite}.
For $y\ge0$ let
\begin{equation}\label{eq:ampvars}
 A=lB,\quad s=nt,\quad r=ny=LM,\quad P=\frac{|1-2\delta|f(s)}{\beta},\quad
 \gamma=\frac{|\lambda|}{l\beta},\quad Y=\frac{A_\theta}{\beta\theta}.
\end{equation}
For $\lambda>0$ we use $\delta\ge1/K$ and the fact that $(K-2)v/((K-1+v)(1+v))$ attains its maximum for $v>0$ at $\sqrt{K-1}$.
From \eqref{eq:betadef} and \eqref{eq:ampvars} we infer that
\begin{equation}\label{eq:innerP}
 \frac{\delta}{\beta}=1-P,\quad
 \gamma\le\frac{K-2}{2l}(1-P),\quad
 P\le\frac{K-2}{K-1+\ee^s},\quad
 P(1-f(s))\le\frac{\sqrt{K-1}-1}{\sqrt{K-1}+1}.
\end{equation}
For $\lambda<0$, on the other hand, $\beta\ge\delta(1-f(s))$, and we have $\delta/\beta=1+P$, $\gamma\le(1-2/K)/l$ and $P\le(2-1/\delta)\ee^{-s}\le\ee^{-s}$.

We return to the function $g$ in \eqref{eq:gdef} and to $b=\min\{\delta,1-\delta\}$ in \eqref{eq:deltaerr}.
Let $\eta$ denote the right-hand side of \eqref{eq:deltaerr}.
For $M\le0.65$ and $0<\theta\le0.86$ we take $C_0=5.3$ by Lemma~\ref{lem:innerdelta}.
If $\lambda>0$, then by \eqref{eq:innergreal} and \eqref{eq:innerge},
\begin{equation}\label{eq:innerdr}
 1-\eta-P\theta^2/6-0.615P(1-f(s))L^2X^2/A
 \le\frac{\Delta_1}{\beta\theta}\le1+\eta .
\end{equation}
For $\lambda<0$ the quotient is at least $1-\eta$.
The logarithms in $g$ yield
\begin{equation}\label{eq:innerlog}
 4\operatorname{Im} g(s-\ii r)=\log\frac{\cosh s+\cos(r-\theta)}{\cosh s+\cos(r+\theta)}.
\end{equation}
In particular, $\operatorname{Im} g(s-\ii r)\ge0$ for $0\le r\le\pi$ whenever the logarithms are defined.

In estimating $Y$ we will retain only the constant and linear terms in $\lambda z$.
For $0<\theta\le0.86$, using $|\sin\Delta|\le|\Delta|\cosh\Delta_2$ and $|\cos\Delta|\le\cosh\Delta_2$ in the expansion of $A_\theta$, we get
\begin{align}
 Y&=\frac{c_\theta\sin\Delta-\lambda z\sin\theta\cos\Delta}{\beta\theta}+\epsilon,\notag\\
 |\epsilon|&\le\frac{\cosh\Delta_2}{\beta\theta}
 \big(c_\theta|\Delta|(\cosh|\lambda z|-1)+\sin\theta(\sinh|\lambda z|-|\lambda z|)\big).\label{eq:innerlinear}
\end{align}
Here $\operatorname{Im}\cos\Delta=-\sin\Delta_1\sinh\Delta_2$ and the real and imaginary parts of $\beta\theta(Y-\epsilon)$ are, respectively,
\begin{equation}\label{eq:innerar}
 \begin{aligned}
 c_\theta\sin\Delta_1\cosh\Delta_2&-\lambda\sin\theta(t\operatorname{Re}\cos\Delta+y\operatorname{Im}\cos\Delta),\\
 c_\theta\cos\Delta_1\sinh\Delta_2&-\lambda\sin\theta(t\operatorname{Im}\cos\Delta-y\operatorname{Re}\cos\Delta).
 \end{aligned}
\end{equation}

\begin{lemma}\label{lem:extension}
For $L=2$, $0\le M=ly\le0.9$ and $\theta=\ang$ we may use $C_0=29$ in \eqref{eq:deltaerr}.
With $g$ as in \eqref{eq:gdef} and $s,r$ as in \eqref{eq:ampvars}, we have
\[
 -0.38\theta f(s)\le\operatorname{Re} g(s-\ii r)\le\theta f(s),\qquad
 0\le\operatorname{Im} g(s-\ii r)\le3.45\theta f(s)(1-f(s)).
\]
If $\lambda<0$ and the right-hand side $\eta$ of \eqref{eq:deltaerr} is less than $1$, then
\begin{equation}\label{eq:realshortall}
 1-\eta\le\frac{\Delta_1}{\beta\theta}\le
 1+\eta+\begin{cases}1.38\cdot0.282& (K\le9),\\ 0.46&(K>9).\end{cases}
\end{equation}
\end{lemma}
\begin{proof}
The inequality $\theta+2M<\pi$ ensures the continuity of the logarithms.
For $0\le v\le n$ we have $\cos(vy)>-0.228$, so that $|\cosh(vz)+c|\ge\max\{0.58,0.32(\cosh(vt)+c)\}$ by \eqref{eq:innerden}.
Substituting these estimates in the bound for $|g'''|$ in Lemma~\ref{lem:innerdelta} gives $2(1+3/0.58+0.70/0.58^2)/(0.32(1+c))<29$ as an upper bound for the required constant $C_0$.

Writing $\rho=\ee^{-s}$, we see that twice the real part of $g(s-\ii r)$ is the argument of $1+2\rho\ee^{\ii\theta}\cos r+\rho^2\ee^{2\ii\theta}$.
By $\cos(2\theta)>0$ and $\cos r>-0.228$ we have $1+2\rho c\cos r+\rho^2\cos(2\theta)>0$.
If the argument is negative, then $\rho<0.228/c<0.282$, and the absolute value of the argument can be bounded above by $2\cdot0.228\rho\theta/(1-2\cdot0.228\cdot0.282-0.282^2)\le0.76\theta f(s)$.
For $r\le1.3$, both $\cos r>0$ and $1+\rho^2\cos(2\theta)>0$ hold even for $0<\theta\le0.86$, and we have $\operatorname{Re}g(s-\ii r)\ge0$.
By \eqref{eq:innerlog}, $2\operatorname{Im} g(s-\ii r)=\operatorname{arctanh}(\sin r\sin\theta/(\cosh s+c\cos r))$.
The desired bound for the imaginary part now follows by using $\operatorname{arctanh}u\le1.33u$ for $0\le u\le0.589/0.772$ and $1.33(\cosh s+1)/(\cosh s-0.228)<3.45$.

In order to complete the estimate of the real part and prove \eqref{eq:realshortall}, let $U=\cosh s$.
Integration as in the proof of \eqref{eq:innerge} yields
\[
 0\le g(s)-\operatorname{Re} g(s-\ii r)
 \le\frac{\sin\theta}{2(U+c)}\,\frac{1.228\sinh s}{U-0.419}.
\]
In particular, $\operatorname{Re}g(s-\ii r)\le g(s)\le\theta f(s)$ by \eqref{eq:innergreal}, which also gives the lower bound in \eqref{eq:realshortall} for $\lambda<0$.
For the upper bound we make use of $f(s)\sin\theta\le g(s)$ from \eqref{eq:innergreal} and $f(s)\sinh s/(U-0.419)=\rho(1-\rho)/(1+\rho^2-0.838\rho)\le0.303$, the latter by the quadratic discriminant.
With $2\tan(\theta/2)/\theta<1.035$ and $\beta\ge\delta(1-f(s))$, we infer from \eqref{eq:deltaerr} that
\[
 \frac{\Delta_1}{\beta\theta}\le1+\eta+P\theta^2/6+
 1.035\cdot1.228\cdot0.303(2-1/\delta).
\]
For $K\le9$ we have $2-1/\delta\le7/8$ and, by $f(s)\le1/2$, $P\le7/9$.
Substituting these estimates for $K\le9$ and using $P\le1$ for $K>9$ proves \eqref{eq:realshortall}.
\end{proof}

For $L>2$ we have $t>0$, so the logarithms are continuous for $M\le1.4$.
Let $0<\theta\le0.86$ and $U=\cosh(vt)$ for $0\le v\le n$.
Since $lt=1$, we have $v|y|=Mvt\le1.4vt$.
We subdivide the range of $vt$ at $1,1.4,1.7$ and use the values of $U$ at the left endpoints, together with the lower bounds $\cos1.4,\cos1.96,\cos2.38,-1$ for $\cos(vy)$ on the four intervals.
In this way we get from \eqref{eq:innerden}
\begin{equation}\label{eq:uniden}
 |\cosh(vz)+c_\theta|\ge U+c_\theta-1+\cos(vy)
 \ge\begin{cases}
 \max\{0.97,0.41(U+c_\theta)\}&(\theta\le\pi/5),\\
 \max\{0.81,0.37(U+c_\theta)\}&(\pi/5<\theta\le0.86).
 \end{cases}
\end{equation}
For a bound $\max\{a_0,b_0(U+c_\theta)\}$ in \eqref{eq:uniden}, the formula for $g'''$ yields
\[
 C_0=\frac{2\tan(\theta/2)}{b_0\theta}
 \left(1+\frac{3c_\theta}{a_0}+\frac{2(1-c_\theta^2)}{a_0^2}\right),
\]
where $2\tan(\theta/2)/\theta$ increases with $\theta$ and the derivative of the expression in parentheses is $(4c_\theta-3a_0)\sin\theta/a_0^2>0$ on each of the two intervals.
Consequently we may take $C_0=11$ for $\theta\le\pi/5$ and $C_0=19$ for $\theta\le0.86$ in \eqref{eq:deltaerr}.
The logarithmic series and $|\sin(j\theta)|\le j\theta$ yield
\begin{equation}\label{eq:longg}
 |g(L-\ii r)|\le\theta/(\ee^L-1)\le1.314\theta f(L).
\end{equation}

For the estimation of the tails of the integrals we need bounds on $A$ and $E$ which will also be used in the case $K=5$.
Let $L>2$ and $l\ge7.18$.
Then $n=lL\ge15$ and $B\ge I(L)-1.5/l^2$.
Arguing as in the proof of \eqref{eq:ratiofour}, we find that
\begin{align}
 &B_4/B\le0.61L^2,\qquad B_4/B^2\le5.7,\label{eq:unimom}\\
 &B\ge L^2/6\quad(2<L\le3.3),\qquad B\ge\min\{L^2,16\}/7\quad(L>3.3).\label{eq:innerB}
\end{align}
To see \eqref{eq:innerB}, note that $v/(\cosh v+1)$ decreases for $v\ge2$.
For $j=6$ on $[2,3.3]$ and $j=7$ on $[3.3,4]$, the minimum of $I(v)-v^2/j$ is therefore attained at an endpoint.
For $L\ge4$ we use $I(L)\ge I(4)$.
It suffices to use $I(2)>0.796$, $I(3.3)\ge\pi^2/3-2\ee^{-3.3}(3.3^2+6.6+2)>1.852$ and $I(4)>2.33$.
For the second inequality in \eqref{eq:unimom} we use $B\ge0.108L^2$ for $L\le5$ as in Lemma~\ref{lem:moments}.
For $L>5$ we have $B>2.79-1.5/l^2$, and extension to infinity gives $B_4/B\le(48+4\cdot4^4\ee^{-4}/l)/(\pi^2/3-1.5/l^2)<15.6$.

Let $J_0(v)=(1-\cos\sqrt v)/v$ and $V(v)=3(1-\pi\sqrt v/\sinh(\pi\sqrt v))/\pi^2$, with $J_0(0)=1/2$ and $V(0)=0$.
\begin{lemma}\label{lem:unitail}
Let $K\ge5$, $L>2$, $l\ge7.18$ and $M\le1.4$.
Let $E$ be as in \eqref{eq:EJdef} and let $a_*,\kappa_*>0$.
Assume $\kappa_*\ge B_4/(lB^2)$ if $L\le3.3$, and $a_*\le A=lB$ if $L>3.3$.
For $d_*=4.62\sqrt{0.61}$ we have
\[
 E\ge
 \begin{cases}
 X^2J_0(\min\{\kappa_*X^2,d_*^2\}) &(L\le3.3),\\
 \max\{a_*V(X^2/a_*),X^2V(1.96)/1.96\}-1/l &(L>3.3).
 \end{cases}
\]
The functions $vJ_0(\kappa_*v)$ on $[0,d_*^2/\kappa_*]$ and $V(v)$ on $[0,\infty)$ are concave.
\end{lemma}
\begin{proof}
On $0\le x\le4.62$ the function $J_0(x^2)=(\sin(x/2)/(x/2))^2/2$ decreases and
\[
 4x^6J_0''(x^2)=x^2\cos x-5x\sin x+8(1-\cos x)\ge0 .
\]
To verify the inequality, note that the expression and its derivative vanish at zero.
Its second derivative is $x(\sin x-x\cos x)\ge0$ up to $\pi$, and its first derivative $(3-x^2)\sin x-3x\cos x$ is non-negative on $[\pi,4.62]$.
If $L\le3.3$, then $Mu\le4.62$.
Applying Jensen's inequality with weights proportional to $u^2w(u)$ gives $E\ge X^2J_0(M^2B_4/B)$, where $M^2B_4/B\le\min\{\kappa_*X^2,d_*^2\}$ by \eqref{eq:unimom}.
For $v>0$ and $x=\sqrt{\kappa_*v}$ we have $\frac{\mathrm d}{\mathrm dv}(vJ_0(\kappa_*v))=\sin x/(2x)$.
Now $\sin x-x\cos x$ increases on $[0,\pi]$ and then decreases to a positive value at $d_*$.
This proves the required concavity.

For the estimate when $L>3.3$, we use the identity
\begin{equation}\label{eq:unicos}
 \int_0^\infty\frac{\cos(Ms)}{\cosh s+\cos\omega_0}\dd s
 =\frac{\pi\sinh(\omega_0 M)}{\sin\omega_0\,\sinh(\pi M)}
 \qquad(0<\omega_0<\pi,\ M>0).
\end{equation}
The integral of $\ee^{\ii Ms}/(\cosh s+\cos\omega_0)$ over a rectangle of height $2\pi$ above the real axis tends to $2(1-\ee^{-2\pi M})$ times the integral on the left as the vertical sides recede to infinity.
The residues at $\ii(\pi\pm\omega_0)$ sum to $2\ee^{-\pi M}\sinh(\omega_0 M)/(\ii\sin\omega_0)$.
Letting $\omega_0$ tend to zero by dominated convergence with majorant $\operatorname{sech}s$ for $\omega_0\le\pi/2$, we find that $\int_0^\infty w_1(u)(1-\cos(Mu))\dd u=I(\infty)V(M^2)$.
The inequality $V''(v)\le0$ reduces for $v>0$ and $x=\pi\sqrt v$ to $x^2(\cosh(2x)+3)-x\sinh(2x)-\cosh(2x)+1\ge0$.
The expansion starts in degree six, with coefficient $2^{2j-2}(2j+1)(2j-4)/(2j)!$ at $x^{2j}$ for $j\ge3$.

By concavity we have $V(M^2)/M^2\ge V(1.96)/1.96>0.138$ for $0<M\le1.4$.
Moreover, $J_0(x^2)$ decreases as $x$ increases from $0$ to $2\pi$, and $J_0(x^2)\le2/x^2$ for $x\ge2\pi$.
By $1-\cos(Mu)<M^2u^2/2$ for $M,u>0$, the integral of $w_1(u)(1-\cos(Mu))$ is strictly less than $M^2 I(\infty)/2$, whence $V(M^2)/M^2<1/2=J_0(0)$.
Since $2/(2\pi)^2<0.138$, we conclude that $1-\cos(Mu)-u^2V(M^2)$ changes sign just once on $u>0$, from positive to negative.
Its integral over $[0,\infty)$ with weight $w_1$ is zero.
Comparing the non-increasing ratio $\mathbf1_{[0,L]}w_c/w_1$ with its value at the change of sign, we see that the integral with weight $w_c$ on $[0,L]$ is non-negative.

The function $-w_c'$ is unimodal and $|w_c'|\le4|w_1'|/(1+c)^2\le4/(3\sqrt3(1+c)^2)<0.25$, so that $\int_0^\infty|w_c''|\le0.5$.
Using $V(1.96)<0.272$, $\int_0^\infty w_c=\ang/\sin\ang<1.069$ and $w_c(0)<0.553$ in \eqref{eq:quad}, we can bound the error in passing to $E-AV(M^2)$ by
\[
 \frac{1+1.4^2\cdot1.069+2.8\cdot0.553}{8l}+\frac{0.272\cdot1.5}{l}<\frac1l .
\]
Finally, the concavity of $V$ gives $AV(M^2)\ge a_*V(X^2/a_*)$.
For $M=0$ the assertion is immediate.
\end{proof}

Under the assumptions of Lemma~\ref{lem:unitail}, let $\ang\le\theta<\pi/2$ and $0<v\le\cos\theta$.
We take $e_*\ge1/l$ if $L>3.3$ and define
\[
 (F(u),x_*,e)=
 \begin{cases}
  (vuJ_0(\kappa_*u),d_*/\sqrt{\kappa_*},0)&(2<L\le3.3),\\
  (va_*V(u/a_*),1.4\sqrt{a_*},e_*)&(L>3.3).
 \end{cases}
\]
For $0\le X\le1.4\sqrt A$ it follows from \eqref{eq:decay} and Lemma~\ref{lem:unitail} that
\[
 H\le\ee^{ve-F(X^2)}\quad(X\le x_*),\qquad
 H\le\ee^{ve-a_1X^2}\quad(X\ge x_*),\qquad a_1=F(x_*^2)/x_*^2.
\]
For the values in the table below we divide $[R,x_*]$ at $2.3,2.7,3.1,3.5,4,4.5,5$.
Applying \eqref{eq:chord} on each subinterval and \eqref{eq:gtail} on $[x_*,\infty)$, we arrive at
\begin{equation}\label{eq:tailsplit}
 \int_R^{1.4\sqrt A}H\dd X\le
 \ee^{ve}\left(\sum_{[r_1,r_2]}\mathcal I(F;r_1,r_2)+
              \frac{\ee^{-a_1 x_*^2}}{2a_1 x_*}\right),
\end{equation}
where the sum extends over the eight subintervals, with the positive majorant integrated up to $x_*$ even if $1.4\sqrt A<x_*$.
Substitution in \eqref{eq:tailsplit} yields the following upper bounds for $\int_R^{1.4\sqrt A}H\dd X$.
\begin{equation}\label{eq:tailbounds}
\begin{array}{|c|c|c|c|c|c|}\hline
 v&(\kappa_*,a_*,e_*)&\multicolumn{2}{c|}{2<L\le3.3}&\multicolumn{2}{c|}{L>3.3}\\
 \cline{3-6}
 &&R&\text{upper bound}&R&\text{upper bound}\\ \hline
 0.9 &(0.34,22.5,0.11)&2.2&0.124&2.2&0.189\\
 0.959 &(0.23,35,0.07)&2.2&0.073&2.2&0.101\\
 0.65 &(0.23,35,0.07)&2.2&0.220&2.2&0.284\\
 0.809 &(0.44,16,0.15)&1.88&0.313&2.13&0.386\\ \hline
\end{array}
\end{equation}

\begin{proposition}\label{prop:middle}
Let $7\le K\le37$ be odd, $1\le a<K$ and $\gcd(a,K)=1$.
Under \eqref{eq:unirange}, with $K^2\le10\min\{l,W\}$ if $K\ge11$, we have $[q^m]D_n>0$.
\end{proposition}
\begin{proof}
By Lemma~\ref{lem:unibounds} it remains to estimate the integrals for $M\le1.4$ at $\pm\ang$ and, when $K\ge11$, at $\pm3\ang$.
Let $\theta=(2j+1)\ang$, where $j=0$ for $K=7,9$ and $j=0,1$ for $K\ge11$.
Combining the contributions of $\pm\theta$ and both signs of $y$ by \eqref{eq:opposite} and conjugation, we obtain after division by $8\beta\ang$ the integrand
\begin{equation}\label{eq:uniang}
 (-1)^j(2j+1)R_\theta H\operatorname{Re}(\ee^{\ii\phi}Y)
\end{equation}
with respect to $X$ on the positive half of the interval, where $R_\theta,H,\phi$ are defined in \eqref{eq:phase} and $Y$ in \eqref{eq:ampvars}.
We use this formula for $M\le1.4$ if $L>2$, and for $M\le0.9$ at $\ang$ and $M\le0.65$ at $3\ang$ ($K\ge11$) if $L=2$.
In the latter case $\theta+2M<\pi$ in both ranges.

We first bound the integral at $\theta=\ang$ on $[0,R]$, with $R=2.25$ for $L=2$ and $R=2.2$ for $L>2$.
By Lemma~\ref{lem:unibounds}, $A\ge12$ and $A\ge11.6$, respectively, whence $M\le0.65$.
For $L=2$ we have $l=n/2\ge10$, so the first two inequalities in \eqref{eq:ratiofour} yield $B_4/B\le2.42$.
For $L>2$ we infer $B_4/B^2\le5.7$ from \eqref{eq:unimom}.
By Lemma~\ref{lem:innerphase}, \eqref{eq:E} and \eqref{eq:decay} the bounds on $H,\phi$ in \eqref{eq:sinint} hold with
\[
 (a_1,a_2,d_1)=
 \begin{cases}(0.556,0.41,0.082)&(L=2),\\
 (0.556,0.35,0.130)&(L>2).
 \end{cases}
\]
Here $d_1$ bounds $0.18\sqrt{B_4/(lB^2)}$, while $a_2$ is smaller than $0.9(0.5-0.101\cdot0.65^2)$ in the first case and $0.9(0.5-5.7R^2/(24\cdot10.95))$ in the second.

For $L=2$ let $\beta_*=(1+(K-2)f(2))/K$, so $\beta\ge\beta_*$.
We shall need the following upper bounds for $\gamma$ in \eqref{eq:ampvars} and the right-hand side $\eta$ of \eqref{eq:deltaerr}.
\[
 \begin{array}{|c|c|c|c|}\hline
 &\gamma\ (\lambda>0)&\gamma\ (\lambda<0)&\eta\ (M\le0.65)\\ \hline
 L=2&0.16&0.072&0.007\\ \hline
 L>2&0.326(1-P)&0.066&0.010\\ \hline
 \end{array}
\]
For $\lambda>0$ we use $\gamma\le(K-2)/(2lK\beta_*)$ if $L=2$ and \eqref{eq:innerP} otherwise.
In both cases we substitute the bounds on $l$ from Lemma~\ref{lem:unibounds} for $K=7,9,11,13$, noting that $(K-2)/K^2$ decreases for $K\ge13$.
For $\lambda<0$ we use $\gamma\le(1-2/K)/l$.
The bound for $\eta$ follows on taking $C_0=5.3$ in \eqref{eq:deltaerr}, with $b(1-2b)/\beta\le1$ and, for $L=2$, also $b(1-2b)/\beta\le1/(8\beta_*)$.
For $\theta=\ang$ we infer from \eqref{eq:innergi} and $Lf(s)(1-f(s))\le1/2$ that $|\Delta_2|\le(0.010+1.27M/2)\theta$.
For $0<\theta\le0.86$ and $|\Delta_2|\le0.45\theta$, the inequalities $\sin\theta/\theta\le1-\theta^2/6+\theta^4/120$ and $\cosh(0.45\theta)\le1+0.105\theta^2$ imply $c_\theta\cosh\Delta_2\le(\sin\theta/\theta)\cosh\Delta_2\le1$.

Suppose first that $\lambda>0$.
In \eqref{eq:innerdr} the coefficient of $-X^2$ in the lower bound does not exceed $0.093$ for $L=2$ and $0.12$ otherwise.
For $L=2$ we use \eqref{eq:innerP} for $K=7,9$ and $11\le K\le37$ to bound this coefficient by
\[
 0.615\cdot4\max\{0.421/12,0.478/14.2,(5/7)/19.1\}<0.093
\]
as required.
Since $\sqrt{K-1}<\ee^2$, for $s=L>2$ we have $P(1-f(s))\le(K-2)\ee^2/((K-1+\ee^2)(1+\ee^2))$.
For $2<L\le3.3$ the bound therefore follows from \eqref{eq:innerB} and
\[
 0.615\cdot6\max\{0.33/10.95,0.41/13.4,0.51/16,(5/7)/22.5\}<0.12,
\]
where the four entries correspond to $K=7$, $K=9$, $K=11,13$ and $15\le K\le37$, respectively.
By \eqref{eq:innerB} and the decrease of $L^2/(K-1+\ee^L)$ for $L\ge4$, we have $L^2P/B\le7(K-2)/(K-1+\ee^{3.3})$ for $L>3.3$.
This gives
\[
 0.615L^2P/A\le0.615\cdot7\max\left\{\frac{5}{33\cdot10.95},\frac{7}{35\cdot13.4},\frac{11}{39\cdot16},\frac{35}{63\cdot22.5}\right\}<0.12 .
\]

Substituting these bounds and $X\le R$ in \eqref{eq:innerdr} and using $\beta\le1/2$, we infer $0<\Delta_1\le0.505\theta$.
For the imaginary part, \eqref{eq:deltaerr} and \eqref{eq:innerlog} give $\Delta_2/(\beta\theta)\ge-\eta$ when $LM\le\pi$.
Otherwise $L>3.3$.
By Lemma~\ref{lem:unibounds} we have $A\ge22.5$ for $K=7,9$ and $A\ge35$ for $K\ge11$.
Therefore $L>\pi\sqrt A/R>6.77$ for $K=7,9$ and $L>\pi\sqrt A/R>8.44$ for $K\ge11$.
By \eqref{eq:longg} we have $|g(L-\ii r)|\le\theta/(\ee^L-1)$, where $(K-2)/(\ee^L-1)<0.010$ in both cases.
Combining the two cases, we have
\[
 \frac{\Delta_2}{\beta\theta}\ge
 \begin{cases}
 -0.007 &(L=2),\\
 -0.020 &(L>2).
 \end{cases}
\]

To estimate the error in \eqref{eq:innerlinear} we need an upper bound for $|\Delta|$.
When $L=2$, \eqref{eq:innergi} and $P(1-f(s))\le5/7$ yield $|\Delta_2|/(\beta\theta)\le0.007+1.27\cdot1.3\cdot5/7$, whereas $\Delta_1/(\beta\theta)\le1.007$ by \eqref{eq:innerdr}.
For $L>2$ the second inequality in \eqref{eq:longg} yields $|\Delta|/(\beta\theta)\le1.010+0.314P$.
In both cases $|\Delta|/(\beta\theta)\le1.7$.
Together with $|\lambda|/l\le1/28$ this gives $|\epsilon|<0.003$ by \eqref{eq:innerlinear}.
In \eqref{eq:innerar} the contributions from $\operatorname{Im}\cos\Delta$ are non-negative if $\Delta_2\ge0$, and otherwise $|\operatorname{Im}\cos\Delta|\le0.505\theta\sinh(0.020\beta\theta)<0.0011$.
With $b_0=c(1-0.043\theta^2)$ we therefore have
\[
 Y_1\ge b_0\frac{\Delta_1}{\beta\theta}-\gamma-0.004,\qquad
 Y_2\ge\begin{cases}-0.020&(L=2),\\-0.030&(L>2).\end{cases}
\]
For $L=2$ we have $P\theta^2\le(1-2/K)\theta^2\le5\pi^2/343$, so $0.9(1-0.043\pi^2/49)(0.993-5\pi^2/2058)-0.16-0.004>0.70$ implies $Y_1\ge0.70-0.093X^2$.
For $L>2$ we deduce $Y_1\ge0.62-0.12X^2$ from
\[
 b_0(0.990-P\theta^2/6)-\frac{K-2}{2l}(1-P)-0.004>0.62.
\]
The left-hand side is affine in $P$ and exceeds $0.84$ at $P=1$.
For $P=0$ we use $(K-2)/(2l)\le0.229,0.262,0.282,0.326$ for $K=7,9,11$ and $K\ge13$, respectively.

Next let $\lambda<0$.
For $L=2$ the proof of Lemma~\ref{lem:extension} gives $0\le\operatorname{Re} g(s-\ii r)\le\theta f(s)$.
Together with $P(1-f(s))\le f(s)$ this implies $0.993\beta\theta\le\Delta_1\le1.01\theta$ and $|\Delta_2|/(\beta\theta)\le0.007+1.27M$.
For $L>2$ we use \eqref{eq:innerge}, \eqref{eq:longg} and $P\le\ee^{-L}$ to deduce $0.990\beta\theta\le\Delta_1\le1.17\theta$ and $|\Delta_2|/(\beta\theta)\le0.010+1.314\ee^{-2}<0.189$.
Using $\beta\ge1/2$ for $L=2$ and $1.010+2.314P<1.33$ for $L>2$, we find that $|\Delta|/(\beta\theta)\le2.3$.
By \eqref{eq:innerlinear} we have $|\epsilon|<0.003$.
For $L=2$, $\cos\Delta_1\cosh\Delta_2>0$ and $|\operatorname{Im}\cos\Delta|\le1.01\theta\sinh(0.45\theta)<0.094$, so \eqref{eq:innerar} yields
\begin{align*}
 Y_1&\ge 0.993c(1-(1.01\theta)^2/6)-0.072\cdot0.65\cdot0.094-0.003>0.82,\\
 |Y_2|&\le 0.010+1.27M+0.072(0.094+M)\le0.020+0.40X .
\end{align*}
Similarly, for $L>2$ we have
\begin{align*}
 Y_1&\ge 0.990c(1-(1.17\theta)^2/6)-0.066\cdot1.193-0.003>0.73,\\
 |Y_2|&\le0.189+0.066\cdot1.193+0.003<0.29 .
\end{align*}

Note that $R_{\ang}=1$ in \eqref{eq:uniang}.
The constants in the table satisfy $s_0>u_0R^2$, and we have $d_1R^3<\pi/2$ for both choices of $R$, as required in \eqref{eq:sinint}.
By \eqref{eq:gtail}, \eqref{eq:gmom} and \eqref{eq:sinint} we arrive at the lower bounds in the last column, rounded down to six decimal places.
\[
 \begin{array}{|c|c|c|c|c|c|c|}\hline
 &\operatorname{sgn}\lambda&s_0&u_0&v_0&w_0&\text{lower bound for }\int_0^R H\operatorname{Re}(\ee^{\ii\phi}Y)\dd X\\ \hline
 L=2&+&0.70&0.093&0.020&0&0.718704\\
 L=2&-&0.82&0&0.020&0.40&0.841015\\ \hline
 L>2&+&0.62&0.12&0.030&0&0.592043\\
 L>2&-&0.73&0&0.29&0&0.738726\\ \hline
 \end{array}
\]
In particular, the integral over $[0,R]$ for $\theta=\ang$ exceeds $0.71$ for $L=2$ and $0.59$ for $L>2$.

\medskip\noindent
\textit{Case 1. $L=2$.}
We use \eqref{eq:uniang} for $\theta=\ang$ on $R\le X\le0.9\sqrt A$ and, when $K\ge11$, for $\theta=3\ang$ on $0\le X\le0.65\sqrt A$.
For $\theta=\ang$ and $M\le0.9$, Lemma~\ref{lem:extension} and \eqref{eq:deltaerr} with $b(1-2b)/\beta\le\min\{1,1/(8\beta_*)\}$ give $\eta\le0.05$.
In particular, $|\Delta_2|\le(0.05+3.45/4)\theta<0.913\theta$ and
\[
 \frac{|\Delta|}{\beta\theta}\le
 \begin{cases}
 \sqrt{1.05^2+(0.05+3.45P(1-f(s)))^2}&(\lambda>0),\\
 \sqrt{1.51^2+(0.05+3.45/2)^2}&(\lambda<0)
 \end{cases}
\]
by \eqref{eq:realshortall} and $-0.38\theta f(s)\le\operatorname{Re} g(s-\ii r)\le\theta f(s)$.
For $0<\theta\le\pi/7$, the inequalities $\cosh(0.913\theta)\le1+0.424\theta^2$ and $\sin\theta/\theta\le1-0.164\theta^2$ imply $c\cosh\Delta_2\le1$ and $(\sin\theta/\theta)\cosh\Delta_2\le1.06$.
For $\lambda>0$ we use $P(1-f(s))\le0.421$ for $K=7$ and $P(1-f(s))\le5/7$ for $K\ge9$.
For either sign of $\lambda$ we thus obtain
\[
 |Y|\le1.002\left(\frac{|\Delta|}{\beta\theta}+1.06\cdot1.346\gamma\right)
 \le\begin{cases}2.6&(K=7),\\3&(K\ge9),\end{cases}
\]
since $|\lambda z|\le1.346/28$.
For $K\ge11$, $\theta=3\ang$ and $M\le0.65$ we have $r\le1.3$ and $\theta\le0.86$.
With $\eta\le0.007$, $r=2M$ and $f(s)(1-f(s))\le1/4$, we infer from \eqref{eq:innerdelta} and \eqref{eq:innergi} that $|\Delta_2|\le(0.007+1.35M/2)\theta<0.45\theta$.
Since $\cos r>0$ and $1+\ee^{-2s}\cos(2\theta)>0$, the argument in the proof of Lemma~\ref{lem:extension}, together with \eqref{eq:innerge} and \eqref{eq:innergreal}, yields $0\le\operatorname{Re}g(s-\ii r)\le\theta f(s)$.
Applying \eqref{eq:innergi} for the two signs of $\lambda$, we can bound $|\Delta|/(\beta\theta)$ from above by
\[
 \max\left\{\sqrt{1.007^2+(0.007+1.755\cdot5/7)^2},
 \sqrt{2.007^2+(0.007+1.755/2)^2}\right\}<2.2
\]
so that $|Y|\le1.002(2.2+1.193\cdot0.16)<2.4$.

Let $v=\cos\theta$ and take $b_1=0.9$ for $\theta=\ang$ and $b_1=0.65$ for $\theta=3\ang$ ($K\ge11$).
Let $R'_\theta=\exp(-(c-v)W)$.
We now estimate the mean of $|f_{\pm\theta}|$ for $b_1\le M\le1.4$.
Since $|\lambda y|\le0.05$ and $|\lambda t|\le1/28$, the mean square of $|\cosh(\lambda z\pm\ii\theta)|$ is $v^2-\cos(2\theta)\sin^2(\lambda y)+\sinh^2(\lambda t)\le v^2+0.004$.
Moreover, $|J|\le\omega<0.527$ implies $\cosh(2J\sin\theta)\le\exp(0.556(1-v^2))$, and $(1.004-u)\ee^{0.556u}$ decreases on $[0,1]$.
By \eqref{eq:global} and Cauchy--Schwarz the factor multiplying $2R'_\theta\ee^{-vE}$ is bounded above by $\sqrt{(v^2+0.004)\cosh(2J\sin\theta)}\le1.01$.
The mean therefore does not exceed $2.02R'_\theta\ee^{-vE}$.

For $(b_1,d_2,s_1)=(0.9,0.338,0.57),(0.65,0.193,0.53)$ we have
\begin{equation}\label{eq:midlinear}
 E/A\ge M^2(0.5-0.101M^2)\ge d_2+s_1(\min\{M,1.18\}-b_1)
 \qquad(b_1\le M\le1.4)
\end{equation}
where the first inequality follows from \eqref{eq:E} and $B_4/B\le2.42$.
For the second inequality, note that the derivative $M-0.404M^3$ exceeds $s_1$ at $b_1$, increases up to $M=1/\sqrt{1.212}$ and then decreases but stays positive up to $M=1.4$.
It therefore suffices to compare values at $b_1,1.18$.
Let $A_*$ be the lower bound for $A$ in Lemma~\ref{lem:unibounds}.
Since $vd_2A_*>1/2$, $\sqrt A\ee^{-vd_2 A}$ decreases for $A\ge A_*$.
Using \eqref{eq:midlinear} and integrating in $M$, we can bound the absolute value of the normalized contribution by
\[
 R'_\theta\,\frac{1.01\sqrt{A_*}}{\ang\beta_*}\ee^{-vd_2 A_*}
 \left(\frac1{vs_1 A_*}+0.22\ee^{-vs_1 A_*(1.18-b_1)}\right).
\]
For $\theta=\ang$ the bounds are $0.18,0.094,0.025$ for $K=7,9$ and $K\ge11$, respectively.
For $\theta=3\ang$, using $W\ge\max\{31.96\omega,K^2/10\}$ gives the bound $0.022$.
For $K\ge17$ we have $A_*=0.078K^2$, $K\beta_*$ is non-decreasing and $2vd_2A_*>3$.
Moreover, $(c-\cos(3\ang))K^2=2K^2\sin(2\ang)\sin\ang$ increases with $K$.
In both estimates it therefore suffices to substitute values up to $K=17$.

It remains to add the bounds from \eqref{eq:uniang}.
For $\theta=\ang$ and $R\le X\le0.9\sqrt A$ we infer $H\le\ee^{-0.418cX^2}$ from \eqref{eq:E}.
For $K=7$, \eqref{eq:gtail} and $|Y|\le2.6$ give an upper bound of $0.23$ for the absolute value of the integral over this interval.
Using $|Y|\le3$ for $K\ge9$, we obtain the bounds $0.24$ for $K=9$ and $0.22$ for $K\ge11$.
For $\theta=3\ang$ and $M\le0.65$ we have $H\le\ee^{-0.457vX^2}$.
By \eqref{eq:decay} we have $R_\theta\le R'_\theta<0.007$ for $K=11$.
For $K\ge13$, $W\ge K^2/10$ and the increase of $(c-v)K^2$ with $K$ imply $R_\theta\le R'_\theta\le\exp(-(c-v)K^2/10)<0.0235$.
Using $v>0.65$ and $v>0.748$ in these two ranges, we get $3R_\theta\cdot2.4\sqrt{\pi/(4\cdot0.457v)}<0.26$.
Adding the bounds of Lemma~\ref{lem:unibounds}, we find that the absolute contributions apart from the integral on $[0,R]$ for $\theta=\ang$ sum to less than
\[
 \max\{0.28+0.18+0.23,\ 0.17+0.094+0.24,\ 0.14+0.025+0.022+0.22+0.26\}=0.69<0.71 .
\]

\medskip\noindent
\textit{Case 2. $L>2$.}
For $M\le1.4$ we claim that $|Y|\le1.65$ for $\theta=\ang$ and, when $K\ge11$, also for $\theta=3\ang$.
By \eqref{eq:uniden} we can take $C_0=11$ for $\theta=\ang$ with $l\ge10.95$, and $C_0=19$ for $\theta=3\ang$ with $l\ge16$.
In either case \eqref{eq:deltaerr} gives $\eta<0.059$.
By \eqref{eq:longg}, $|\Delta_2|\le(0.059+1/(\ee^2-1))\theta<0.216\theta$, and we have $|\Delta|/(\beta\theta)\le1.059+0.314P$ for $\lambda>0$, with the upper bound $1.059+2.314\ee^{-2}$ for $\lambda<0$.
Using $|\lambda z|\le1.721/28$ and the respective bounds $\gamma\le0.326(1-P)$ and $\gamma\le0.066$, we infer
\[
 |Y|\le1.004\left(\frac{|\Delta|}{\beta\theta}+1.721\gamma\right)<1.65
\]
as desired.

For $\int_R^{1.4\sqrt A}H\dd X$ we use the row $v=0.9$ of \eqref{eq:tailbounds} for $K=7,9$.
For $K\ge11$ we use $v=0.959$ for $\theta=\ang$ and $v=0.65$ for $\theta=3\ang$.
For $L\le3.3$, \eqref{eq:unimom} and \eqref{eq:innerB} imply $B_4/(lB^2)\le0.61\cdot6/l\le\kappa_*$.
For $L>3.3$ we have $A\ge a_*$ by Lemma~\ref{lem:unibounds} and $1/l\le e_*$.
For $K\ge11$ and $\theta=3\ang$ we also need the integral of $H$ on $[0,R]$.
On this interval we use $B_4/(lB^2)\le5.7/16<0.36$ in \eqref{eq:E} and \eqref{eq:decay}.
Adding the bound for the integral from $R$ to $1.4\sqrt A$, we find that the integral of $H$ over $0\le X\le1.4\sqrt A$ is less than
\[
 \sqrt{\frac{\pi}{4\cdot0.65(0.5-0.36R^2/24)}}+0.284<2 .
\]
As in Case 1, $R_{3\ang}<0.0235$ for $K\ge11$.
By \eqref{eq:uniang} and Lemma~\ref{lem:unibounds} the absolute contributions apart from the main integral sum to less than
\[
 \max\{0.36+1.65\cdot0.124,\ 0.26+1.65\cdot0.189,\
 0.14+1.65(0.101+3\cdot0.0235\cdot2)\}=0.57185<0.59 .
\]
The normalized sum is therefore positive, completing the proof.
\end{proof}

\begin{proposition}\label{prop:dprior}
Let $K\ge7$ be odd, $1\le a<K$, $\gcd(a,K)=1$ and $n\ge0$.
Then $D_n(q)\succeq0$.
Moreover, for $K=7,9,11$ the coefficient $[q^m]D_n(q)$ is positive whenever $\min\{\mu,n^2-\mu\}>\mu_0$, with $\mu$ as in \eqref{eq:mu} and $\mu_0$ as in \eqref{eq:unirange}.
\end{proposition}
\begin{proof}
By \eqref{eq:gauss} and \eqref{eq:reverse}, $[q^m]D_n(q)=0$ for $m<0$ or $m>n^2-(h-1)^2$.
For $n<K+h$ we have $D_n(q)\succeq0$ by \eqref{eq:smallnD}.
For $K=7,9,11$, note that by \eqref{eq:mu} the condition $\min\{\mu,n^2-\mu\}>\mu_0$ implies $n\ge K+h$ and $0\le m\le n^2-(h-1)^2$.
We may therefore assume that $n\ge K+h$ and $0\le m\le n^2-(h-1)^2$.
By \eqref{eq:reverse} we may also assume that $\mu\le n^2/2$, replacing $(a,m)$ by $(K-a,n^2-(h-1)^2-m)$ if necessary.

We now return to the notation of Proposition~\ref{prop:comb}.
Writing $w:=2m+(h-1)^2-n^2$, we have $y^2=n^2-|w|\le2m+(h-1)^2=2\mu-2h\lambda<2\mu+K$.
The substitution in \eqref{eq:reverse} changes $w$ to $-w$ and leaves $y^2$ unchanged.

For $K=7,9,11$ and $\mu\le\mu_0$, the inequality $y^2\le2\mu_0+2h|\lambda|$ gives the following bounds.
\[
 \begin{array}{|c|c|c|c|}\hline
 K&7&9&11\\ \hline
 \mu_0&194&285&512\\
 \text{Upper bound for }y^2&392&574&1035\\ \hline
 \end{array}
\]
For $K=7,9$ we now infer $[q^m]D_n(q)\ge0$ from Proposition~\ref{prop:dends}, replacing $(a,m)$ by $(K-a,n^2-(h-1)^2-m)$ if $a>h$.
For $K=11$ the non-negativity of $[q^m]D_n(q)$ follows from Proposition~\ref{prop:comb}.
For $K=7,9,11$ suppose now that $\mu>\mu_0$.
For $K=11$, \eqref{eq:scale} gives $l\ge16$ and $W\ge31.96/(1+c)$, so $K^2\le10\min\{l,W\}$.
Proposition~\ref{prop:middle} gives strict positivity for all three values of $K$.

Suppose finally that $K\ge13$, and let $Y$ be as in Proposition~\ref{prop:comb}.
If $y^2\le Y^2+2K$, the result is contained in that proposition.
Otherwise, $2\mu>Y^2+K$, so that $\mu>512$ and $2l>Y$ by \eqref{eq:scale}.
For $13\le K\le37$, we have $Y=K^2/5$.
Since $2Y/(3l)+1/(9l^2)<K-0.75$, we infer from \eqref{eq:scale} that $2W\ge\sqrt{2\mu-0.75}-1/(3l)>Y$.
This implies $K^2<10\min\{l,W\}$, as required in Proposition~\ref{prop:middle}.

For $K\ge39$, we have $Y=2K^2/(3\log K)\ge7K$.
This implies $l>128$ and $K^2<3l\log K$.
For $39\le K\le199$, the sum over $|\theta|\le0.65$ and $M\le0.65$ exceeds $0.4/K^2$ by Proposition~\ref{prop:angles}, whereas the sum of the integrals of $|f_\theta|$ over the remaining region is less than $0.4/K^2$ by Lemma~\ref{lem:outer}.
For $K\ge201$ the same two strict inequalities hold with $1/K^3$ in place of $0.4/K^2$.
By \eqref{eq:integral}, the coefficient of $q^m$ in $D_n(q)$ is therefore positive in this case as well.
\end{proof}

\section{The case \texorpdfstring{$K=5$}{K = 5}}\label{sec:direct}

For $K=5$, $1\le a\le4$ and $85<\mu\le n^2/2$, $l$ in \eqref{eq:lscale} can be as small as $7$.
We shall therefore need sharper estimates away from the two main peaks in \eqref{eq:integral}.
We write
\begin{equation}\label{eq:extint}
 f^*_\theta(x)=\ee^{\ii h\theta-\ii\mu y}F_\theta(z)/|F_{\ang}(t)|,\qquad
 |f_\theta(x)|=2|\cosh(\lambda z+\ii\theta)|\,|f^*_\theta(x)|.
\end{equation}
By \eqref{eq:EJdef}, $|f^*_\theta(x)|=\exp(\mathcal L_\theta)$.

We first consider $L=2$, where $n^2>170$ implies $l=n/2\ge7$.
For $s\ge0$ let $z_0=\operatorname{sech}s$, $b_0(s)=(z_0-\log(1+z_0))/2$ and $a_0(s)=\log(1+cz_0)+b_0(s)$.
For $-1\le v\le1$ we have $\log(1+z_0v)\le z_0v-2b_0(s)v^2$.
The quadratic agrees with the logarithm at $v=0,1$ and has the same derivative at $v=0$.
By positivity of the third derivative the error has the sign of $v^2(v-1)$, with a limit for $z_0=1$, $v=-1$.
Substituting $s=t\xi=pu$ and $v=\cos(\eps\theta+\xi y)$ and making use of $2v^2=1+\cos(2\eps\theta+2\xi y)$ together with \eqref{eq:weightedU}, we arrive at
\begin{equation}\label{eq:fivequad}
 \mathcal L_\theta\le -Z_0+U(\theta,y;\operatorname{sech}(p\,\cdot))
                  -U(2\theta,2y;b_0(p\,\cdot)),\qquad
 Z_0=\tfrac12\sum_{j,\eps}a_0(pu).
\end{equation}

\begin{lemma}\label{lem:fivequad}
Let $K=5$, $85<\mu\le n^2/2$ and $L=2$.
With $f^*_\theta$ as in \eqref{eq:extint}, let $I_1,I_2,I_3$ be the sums over $\theta\in\cT$ of the integrals of $|f^*_\theta(x)|/(4\beta\ang)$ with respect to $x$ over the respective regions
\[
 \{M\le1.4,\ |\theta|\ge3\ang\},\quad
 \{1.4\le M\le\pi l-4\},\quad
 \{\pi l-4\le M\le\pi l\}.
\]
Then, componentwise,
\[
 (I_1,I_2,I_3)<
 \begin{cases}
 \dfrac{0.328}{\beta}(0.011,0.181,0.047)&(p\le0.65),\\[2mm]
 \dfrac{0.271}{\beta}(0.011,0.250,0.048)&(p>0.65).
 \end{cases}
\]
\end{lemma}
\begin{proof}
We first estimate the constant term in the exponent.
Let $A_0(p)=\int_0^2a_0(pu)\dd u$, $G(p)=\int_0^2u g_c(pu)\dd u$ and $Z=l A_0(p)$.
We claim that
\begin{equation}\label{eq:fiveZ}
 Z\ge Z_*,\quad A_0(p)\ge d_*,\quad B\le D,\quad\beta\ge\beta_*,\quad
 \frac1{2l}\sum_{j,\eps}\operatorname{sech}(pu)\le C ,
\end{equation}
where $(Z_*,d_*,D,\beta_*,C)$ is $(9.44,1.20,1.51,0.328,2)$ for $p\le0.65$ and $(9.80,0.985,1.23,0.271,1.61)$ for $p>0.65$.

Let $f_0(v)=\log(1+cv)+(v-\log(1+v))/2$, so that $a_0(s)=f_0(z_0)$.
We have $0<f_0'\le c$ and $-0.66\le f_0''\le0$ on $[0,1]$.
Together with $|z_0'|\le1/2$ and $-1\le z_0''=z_0-2z_0^3\le0.273$, these inequalities imply $-1\le a_0''\le0.222$.
By \eqref{eq:quad} we infer that $|Z_0-Z|\le1/(4l)<0.04$, and integration gives $A_0''\le0.6$.
Note that $A_0$ decreases from $A_0(0)>1.492$.
For $p=0.65$ and $p=1$ the midpoint sum $\frac15\sum_{i=1}^{10}a_0(p(2i-1)/10)$ exceeds $1.206$ and $0.989$, respectively.
The error does not exceed $1/300$, whence $A_0(0.65)>1.20$ and $A_0(1)>0.985$.
By $g_c''\ge0$, $G$ is convex.
From $G(0)=2$ and $G(1)\le0.876-0.19(\tanh 1-2w_1(2))<0.812$ in the proof of Lemma~\ref{lem:lb} we infer $G(p)\le2-1.188p$.
Comparing $A_0$ with its chords by means of $A_0''\le0.6$ gives
\[
 A_0(p)\ge
 \begin{cases}
 0.4G(p)+0.692-0.6\cdot0.65^2/8>0.4G(p)+0.659 &(0\le p\le0.65),\\
 0.5G(p)+0.579-0.6\cdot0.35^2/8>0.5G(p)+0.569 &(0.65\le p\le1).
 \end{cases}
\]
By \eqref{eq:quad}, $l^2G(p)\ge\mu-0.375>84.625$.
The arithmetic-geometric mean inequality gives $Z\ge2\sqrt{0.4\cdot0.659\cdot84.625}>9.44$ and $Z\ge2\sqrt{0.5\cdot0.569\cdot84.625}>9.80$ on the two intervals, respectively.
Furthermore, $\beta\ge0.2+0.6/(1+\ee^{2p})$ and $B\le8/(3(1+c))+1.5/l^2<1.51$.
For $p>0.65$ we have
\[
 B\le\int_0^2\frac{u^2\dd u}{1+c+0.65^2u^2/2}+\frac{1.5}{l^2}<1.23,\qquad
 \frac1{2l}\sum_{j,\eps}\operatorname{sech}(pu)
 \le\frac{\arctan(\sinh 1.3)}{0.65}+\frac{1}{4l^2}<1.61
\]
by \eqref{eq:quad} and the inequality $|(\operatorname{sech}s)''|\le1$.

In \eqref{eq:fivequad} let $T_1,V_1$ denote $T_y,V_y$ in \eqref{eq:TVdef} with weight $\operatorname{sech}(pu)$, and $T_2,V_2$ the corresponding sums at $2y$ with weight $b_0(pu)$.
Both weights are non-increasing, and the decrease of $\log(1+z_0)/z_0$ implies $b_0(s)\le0.154\operatorname{sech}s$.
It follows that $|V_1|\le(1-\operatorname{sech}2)/2<0.37$, $|V_2|\le0.077$ and $|U(2\theta,2y;b_0(p\,\cdot))|\le0.154Cl$.
We start with the range $M\le1.4$ and $|\theta|\ge3\ang$.
Since $n|y|\le2.8$, partial summation gives $T_1\ge0$, while $|\lambda y|\le0.06$ implies $\cos(\theta-\lambda y)\le-0.24$.
If $M\le0.78$, then $\cos(2h_jy)\le\cos(h_jy)$ and $\cos(h_jy)\ge0$, so that another application of partial summation yields $0\le T_2\le0.154T_1$.
If $0.78\le M\le1.4$, then $|T_2|\le0.154/(2\sin|y|)<0.102l$.
The last two terms in \eqref{eq:fivequad} therefore contribute at most $0.447+0.102l$.

For $1.4\le M\le3$ we have $|y|\le3/7$, so the argument of \eqref{eq:outerabel} gives $T_1\ge-0.218Cl/(1-9/1176)>-0.222Cl$.
To sharpen the upper bound, let $a_j$ be the mean of the weights $\operatorname{sech}(pu)$ for index $j$ and let $a_{n+1}=0$.
By partial summation,
\begin{equation}\label{eq:sinecap}
 2\sin(|y|/2)T_1=\sum_{j=1}^n(a_j-a_{j+1})\sin(j|y|).
\end{equation}
The inequalities $|(\operatorname{sech}s)'|\le1/2$ and $a_n\ge\operatorname{sech}2>0.265$ imply that the differences for $j<n$ lie in $[0,1/(2l)]$ and have sum $\rho=a_1-a_n\le0.735$.
Distributing each difference uniformly over the interval of length $1/l$ centred at $j/l$ gives a density bounded by $1/2$.
Its integral against $\sin(Mu)$ equals the sum through $n-1$ in \eqref{eq:sinecap} times $\sin(|y|/2)/(|y|/2)$.
For $1.4\le M\le1.6$ the sine takes its largest values on $[0,2]$ in the interval of length $2\rho$ centred at $\pi/(2M)$.
Placing the entire mass there with density $1/2$, we see that the integral is bounded above by $\sin(M\rho)/M$.
For $1.6\le M\le3$ the positive part on $[0,\pi/M]$ contributes no more than $1/M$ and $a_n\sin(2M)\le0$.

Let $l_*=Z_*/d_*$, $P_r=l_*/(r(1-r^2/1176))$, and
\[
 S_r=\begin{cases}
 \max\left\{0.222Cl_*,\,P_r\left(0.265\sin(2r)+
 \dfrac{\sin(0.735r)}{r(1-r^2/1176)}\right)\right\} & (r=1.4,1.5),\\[2mm]
 \max\{0.222Cl_*,P_r/(r(1-r^2/1176))\}& (r=1.6,2,2.5),\\
 P_r &(r=3,4,6,10,16).
 \end{cases}
\]
On the intervals with successive endpoints $1.4,1.5,1.6,2,2.5,3,4,6,10,\pi l-4$ and left endpoint $r$ we claim that $|T_1|\le S_r Z/Z_*$.
For $r=1.4,1.5$ we have $a_n\le1-\rho$ and $\max\{\sin(2M),0\}\le\sin(2r)$.
Since $\cos(0.735r)\ge\sin(2r)$, the function $(1-\rho)\sin(2r)+\sin(r\rho)/(r(1-r^2/1176))$ is increasing up to $\rho=0.735$.
For $0\le\rho\le0.735$, $\sin(M\rho)/M$ is non-increasing in $M$ on $[1.4,3]$, whereas $M(1-M^2/1176)^j$ increases on this interval for $j=1,2$.
For $r<3$ the estimate follows from \eqref{eq:sinecap}.
For $r\ge3$ we use \eqref{eq:T} and $l\le l_*Z/Z_*$ from \eqref{eq:fiveZ}.
Since $l\ge7$, we may take $r=16$ on $[\pi l-4,\pi l]$.

Let $J_*=2\sqrt{Dl_*}\,\ee^{0.04-Z_*}/(4\beta_*\ang)$, $v_r=\sqrt{S_r^2+0.37^2}$ and
\[
 D_r=\ee^{v_r}+2\ee^{(c-1/2)v_r}+2\ee^{-cv_r},\qquad
 B^*_r=\sqrt{(0.154P_{2\min\{r,4\}})^2+0.077^2}.
\]
For $r=1.4,1.5,1.6,2,2.5,3,4,6$ let $\ell_r$ be the length of the interval with left endpoint $r$, and let $\ell_{10}=\pi l_*-14$.
For $2|y|>\pi$ the relation $h_j=j-1/2$ implies $\cos(h_j(2\pi-2|y|))=-\cos(2h_jy)$.
We can therefore estimate $|T_2|$ for $0<|y|<\pi$ by partial summation as in \eqref{eq:T}, with $2\min\{|y|,\pi-|y|\}$ in place of $|y|$.
On the intervals with $r<16$ we have $\min\{M,\pi l-M\}\ge\min\{r,4\}$, whence $|T_2|\le0.154P_{2\min\{r,4\}} Z/Z_*$.
In the sum over $r<16$ below, $r$ runs through the nine left endpoints from $1.4$ to $10$.
Subdividing $[\pi l-4,\pi l]$ at $\pi l-2,\pi l-1,\pi l-1/2$, we can bound $\beta I_1/\beta_*$, $\beta I_2/\beta_*$ and $\beta I_3/\beta_*$ by the respective terms of
\[
 \begin{aligned}
 J_*\Big(&4.2\ee^{0.447+0.102l_*}
 +\sum_{r<16}\ell_r D_r\ee^{B^*_r}\\
 &+D_{16}\big(2\ee^{B^*_2}+\ee^{B^*_1}+
 \tfrac12\ee^{B^*_{0.5}}+\tfrac12\ee^{0.154Cl_*}\big)\Big).
 \end{aligned}
\]
The factor $4.2$ accounts for the three angles $|\theta|\ge3\ang$ on $M\le1.4$.
In the other terms the angular maximum preceding \eqref{eq:angleaverage} gives $D_r$ for $K=5$.
For $1/2\le\pi l-M\le4$, the bounds $B^*_2,B^*_1,B^*_{0.5}$ result from \eqref{eq:T} applied as above and $|V_2|\le0.077$.
For $0\le\pi l-M\le1/2$ we use $|U(2\theta,2y;b_0(p\,\cdot))|\le0.154Cl$ directly.

We now justify the use of $Z_*$ and $l_*$ in these estimates.
Let $v=Z/Z_*\ge1$, so that $l\le l_*v$.
By monotonicity in the amplitude we can replace $v_r,B^*_r$ by $vv_r,vB^*_r$ in the angular sum and $Z_*,l_*$ by $vZ_*,vl_*$ in the exponentials.
Including the factor $\ee^{-vZ_*}$, the coefficient of $v$ in each exponent is less than $-1$, and less than $-6$ for $r=10$.
For $r=10$ we also have $\pi l_*v/(\pi l_*v-14)<3$.
Thus, by logarithmic differentiation, the bounds decrease with $v$ even with the factor $\sqrt v$ and, in this last case, the length $\pi l_*v-14$.
Substituting the two sets of values in \eqref{eq:fiveZ}, we arrive at the upper bounds
\[
 (0.0102,0.1795,0.0469)\quad\text{and}\quad(0.0108,0.2493,0.0476)
\]
for $\beta(I_1,I_2,I_3)/\beta_*$, as desired.
\end{proof}

\begin{proposition}\label{prop:five2}
Let $K=5$, $L=2$ and $85<\mu\le n^2/2$.
Then $[q^m]D_n(q)>0$.
\end{proposition}
\begin{proof}
We divide \eqref{eq:integral} by $8\beta\ang$.
We have $l\ge7$, $|\lambda|\le0.3$ and $\beta\ge0.271$, with $\beta\ge0.423$ for $a\ne1$.
From \eqref{eq:extint}, Lemma~\ref{lem:fivequad} and the inequality $\cosh(0.3/7)<1.001$ we infer that the absolute contribution from $M\ge1.4$ or $|\theta|\ge3\ang$ is bounded above by $1.001(I_1+I_2+I_3)\le1.001(0.011+0.250+0.048)<0.31$.
For $a\ne1$ both $1.001(0.011+0.181+0.047)\cdot0.328/0.423$ and $1.001(0.011+0.250+0.048)\cdot0.271/0.423$ are less than $0.20$.

For the remaining integrals let $\theta=\ang$, $Y=Y_1+\ii Y_2=A_\theta/(\beta\theta)$ and $A=lB$ as in \eqref{eq:ampvars}.
By conjugation we combine the contributions from the two signs of $y$ and henceforth take $y\ge0$.
We first show that $A\ge8.3$.
To this end let $P_c(p)=\int_0^2u^2w_c(pu)\dd u$.
By the proof of Lemma~\ref{lem:lb}, $P_c(1)\ge I(2)+3(1-c)I(2)^2/8>0.841$.
The decrease of $-w_c'(u)/u=(\tanh(u/2)/u)(\cosh u+1)/(\cosh u+c)^2$ for $u>0$ implies the convexity of $v\mapsto w_c(\sqrt v)$.
Using the tangent at $v=u^2$ and integrating by parts, we find that
\[
 P_c(p)\ge P_c(1)+\tfrac12(3P_c(1)-8w_c(2))(1-p^2)\ge0.841+0.386(1-p^2).
\]
For $0.3\le p\le1$ we use $l^2(2-1.188p)>84.625$ from the proof of Lemma~\ref{lem:fivequad}.
The derivative of $(1.227-0.386p^2)/\sqrt{2-1.188p}$ has the sign of the quadratic $1.188(1.227-0.386p^2)-1.544p(2-1.188p)$, which decreases on this interval.
The quotient therefore attains its minimum at an endpoint.
For $p\le0.3$ we use $P_c(p)\ge4/3-0.8p^2$ as in Lemma~\ref{lem:lb}.
In both cases we conclude that $A\ge lP_c(p)-1.5/l\ge8.3$ and $B\ge0.841-1.5/49>0.81$.

We next estimate $\mathcal L_\theta$ and $\mathcal L_{-\theta}$ simultaneously.
For $0\le M\le1.4$ let $D_\xi=1-\cos(\xi y)$, $P_*(M)=M^2(0.5-0.1025M^2)$ and $F(M)=0.878P_*(M)+0.057P_*(M)^2$.
Differentiating and comparing values at $0,0.106$, we get $\log(1+v)\le v-0.46v^2$ for $-1<v\le(1-c)/(1+c)<0.106$.
By Cauchy--Schwarz, $\tfrac12\sum_{j,\eps}w(u)^2D_\xi^2\ge E^2/n$.
Moreover, $w(u)\ge1/(\cosh2+c)$ for $0\le u\le2$ and $A/n=B/2>0.405$.
The first two inequalities in \eqref{eq:ratiofour} with $L=2$ and $l\ge7$ yield $B_4/B\le2.45$, so by \eqref{eq:E} we have $E\ge A P_*(M)\ge0$ for $0\le M\le1.4$.
Taking $v=w(u)(\cos(\pm\eps\theta+\xi y)-c)$, we find that the part of the resulting upper bound for $\mathcal L_{\pm\theta}$ independent of the sign satisfies
\[
 -cE-\frac{0.46}2\sum_{j,\eps}w^2
       \big(2(1-c^2)D_\xi+(2c^2-1)D_\xi^2\big)
 \le-0.878E-0.46(2c^2-1)E^2/n\le-AF(M).
\]
The initial values of $w+0.92cw^2$ and $0.23w^2$ are below $0.781$ and $0.071$, respectively.
By the estimate for $J$ following \eqref{eq:V} at $y$ and $2y$, the sum of the terms changing sign is bounded in modulus by $0.781\sin\theta+0.071\sin(2\theta)$.
For $M\le0.9$ it follows from \eqref{eq:opposite} and \eqref{eq:phase} that the contribution of $\pm\theta$ after division by $8\beta\ang$ is $\int_0^{0.9\sqrt A}H\operatorname{Re}(\ee^{\ii\phi}Y)\dd X$, where $H\le\ee^{-AF(M)}$.
For $0.9\le M\le1.4$ we use $|\lambda y|\le0.06$ to bound the mean modulus of $f_{\pm\theta}$ divided by $2\beta\theta$ from above by
\begin{equation}\label{eq:fiveMean}
 \frac{\sqrt{\cos^2(\theta-0.06)+\sinh^2(0.3/7)}}{\beta\theta}
 \cosh(0.781\sin\theta+0.071\sin(2\theta))\ee^{-AF(M)}
 \le d\ee^{-AF(M)},
\end{equation}
where $d=5.7$ for $a=1$ and $d=3.65$ otherwise.

We claim that $-0.10X^3\le\phi\le0$ for $M\le0.9$.
For each $\xi$ let $s=t\xi$, $r=y\xi$, $U=\cosh s$, $V=\sinh s$, $\kappa=\cos r$ and $N=N_{\ang}$ as in \eqref{eq:innerden}.
In \eqref{eq:innerarg} we have $\kappa\ge\cos1.8>-0.228$.
The inequality $2.2(Uc+\kappa)>V$ shows that $1.1N-V(c(U-c)+1+\kappa)$ increases with $\kappa$.
For $\kappa=-0.228$, substituting $v=\ee^s-1$ in $U=\cosh s$ and $V=\sinh s$ gives
\[
 4\ee^{2s}\big(1.1N-V(c(U-c)+1+\kappa)\big)
 \ge 0.29v^4-0.49v^2-0.74v+1.48
 \ge 0.29v^4-0.86v^2+1.11>0 .
\]
Since $c(U-c)+1+\kappa>0$, integration as in Lemma~\ref{lem:innerphase} yields $0\le-\phi\le(1.1/6)\sqrt{2.45/8.3}\,X^3<0.10X^3$ for $X>0$.

For $M\le0.9$ we also claim that $|Y|\le1.9$ and $|\epsilon|<0.003$, where $\epsilon$ is defined in \eqref{eq:innerlinear}.
For $nt=2p$ we have $P=|1-2\delta|f(2p)/\beta$ by \eqref{eq:ampvars}.
If $\lambda>0$ then $P\le0.6$ and $P(1-f(2p))\le1/3$ by \eqref{eq:innerP}.
If $\lambda<0$, maximizing $0.6v(1-v)/(0.8-0.6v)$ on $[0,1/2]$ gives $P(1-f(2p))\le0.30$.
With $b=\min\{\delta,1-\delta\}$ we have $b(1-2b)/\beta\le0.6$ for $\lambda>0$, while for $\lambda<0$ we have $\beta\ge1/2$ and the bound reduces to $0.24$.
By Lemma~\ref{lem:extension} the relative error in \eqref{eq:deltaerr} does not exceed $29(1+0.9^2)^{3/2}\cdot0.6/(8\cdot49)<0.11$.
The estimate for the imaginary part in Lemma~\ref{lem:extension} now implies that $|\Delta_2|/\theta\le0.11+3.45\cdot0.6/4<0.63$ and $|\Delta_2|/(\beta\theta)\le0.11+3.45P(1-f(2p))$.
Combining the latter inequality with $-0.38\theta f(2p)\le\operatorname{Re}g(nz)\le\theta f(2p)$ for $\lambda>0$ and \eqref{eq:realshortall} for $\lambda<0$, we infer
\[
 \frac{|\Delta|}{\beta\theta}\le
 \begin{cases}
 \sqrt{1.11^2+(0.11+3.45/3)^2}&(\lambda>0),\\
 \sqrt{(1.11+1.38\cdot0.282)^2+(0.11+3.45\cdot0.30)^2}&(\lambda<0)
 \end{cases}
 <1.89 .
\]
Using $|\lambda z|<0.058$, $|\lambda|/(l\beta)\le0.159$, $c\cosh(0.63\theta)<0.88$ and $(\sin\theta/\theta)\cosh(0.63\theta)<1.02$, we arrive at $|Y|\le1.002(0.88\cdot1.89+1.02\cdot0.159\sqrt{1+0.9^2})<1.9$.
The error bound follows from $|\cosh(\lambda z)-1|<0.00169$ and $|\sinh(\lambda z)-\lambda z|\le0.00057|\lambda z|$.
Note also that $l^2(2-1.188p)>84.625$ and $p^2(2-1.188p)$ increases with $p$ on $[0,1]$ to its maximum $0.812$.
For $\lambda>0$ this implies $\lambda t/\beta\le(0.3/0.271)\sqrt{0.812/84.625}<0.109$.

We now estimate the main integral for $R=1.87$.
For $X\le R$ we have $M\le0.65$, so Lemma~\ref{lem:innerphase} and $F(M)\ge0.40M^2$ yield $\ee^{-0.556X^2}\le H\le\ee^{-0.40X^2}$.
By \eqref{eq:innerdelta} with $l\ge7$ the relative error is at most $0.014$ for $\lambda>0$ and $0.006$ for $\lambda<0$.
In both cases $|\Delta_2|\le(0.014+1.27\cdot0.6\cdot1.3/4)\theta<0.17$.
For $\lambda>0$, using $P\le0.6$ and $P(1-f(2p))\le1/3$ in \eqref{eq:innerdr} gives
\[
 0.986-0.6\theta^2/6-\frac{0.615\cdot4X^2}{3\cdot8.3}
 \le\frac{\Delta_1}{\beta\theta}\le1.014,\qquad
 \frac{\Delta_2}{\beta\theta}\ge-0.014,
\]
where the last bound follows from $\operatorname{Im}g(nz)\ge0$.
In particular, $0<\Delta_1\le0.507\theta$ and $\operatorname{Im}\cos\Delta\le0.507\theta\sinh(0.014\beta\theta)<0.0015$.
By \eqref{eq:innerar}, $Y_2\ge-0.020$ and
\[
 Y_1\ge c(1-0.043\theta^2)\frac{\Delta_1}{\beta\theta}-0.109-0.004
 \ge0.637-0.080X^2 .
\]
For $\lambda<0$ we have $0\le\operatorname{Re}g(nz)\le\theta f(2p)$ by \eqref{eq:innergreal}, \eqref{eq:innerge} and the proof of Lemma~\ref{lem:extension} for $ny\le1.3$.
Since $\delta\le0.8$, we infer from \eqref{eq:innerdelta} that $0.994\beta\theta\le\Delta_1\le0.806\theta$.
By \eqref{eq:innergi} with $1.27$ in place of $1.35$ and $P(1-f(2p))\le0.30$ we also have $|\Delta_2|/(\beta\theta)\le0.006+0.762M$.
Moreover, $|\lambda|/(l\beta)<0.086$, $\cos\Delta_1\cosh\Delta_2>0$ and $|\operatorname{Im}\cos\Delta|\le0.806\theta\sinh(0.17)<0.087$.
The linear approximation now yields
\begin{align*}
 Y_1&\ge 0.994c(1-(0.806\theta)^2/6)-0.086\cdot0.65\cdot0.087-0.003>0.75,\\
 |Y_2|&\le 0.83(0.006+0.762M)+0.086(0.087+M)+0.003\le0.020+0.30X .
\end{align*}
In \eqref{eq:sinint} we take $(a_1,a_2,d_1)=(0.556,0.40,0.10)$ and $(s_0,u_0,v_0,w_0)=(0.637,0.080,0.020,0)$ for $\lambda>0$ or $(0.75,0,0.020,0.30)$ for $\lambda<0$.
By \eqref{eq:gtail} and \eqref{eq:gmom}, the integral of $H\operatorname{Re}(\ee^{\ii\phi}Y)$ over $[0,R]$ exceeds $0.642071$ for $\lambda>0$ and $0.772542$ for $\lambda<0$, and hence exceeds $0.64$ in both cases.

For $a=1$ we can exploit the signs of $\sin\phi$ and $\cos\phi$ up to $X=2.5$.
For $M\le0.9$ we have $\operatorname{Im}g(nz)\ge0$ and $\operatorname{Re}g(nz)\le\theta f(2p)$ by Lemma~\ref{lem:extension}.
Together with the relative error bound $0.11$ in \eqref{eq:deltaerr}, these inequalities imply $\Delta_2\ge-0.11\beta\theta$ and $\Delta_1\le1.11\beta\theta\le0.555\theta$.
If $\operatorname{Re} g(nz)\ge0$, then $\Delta_1/(\beta\theta)\ge0.89-P\ge0.29$.
Otherwise $\ee^{-2p}<0.282$ and $\operatorname{Re} g(nz)\ge-0.38\theta f(2p)$ by the proof of Lemma~\ref{lem:extension}.
Then $P=3/(4+\ee^{2p})<0.40$, so $\Delta_1/(\beta\theta)\ge0.89-1.38P>0.29$.
In either case $\operatorname{Im}\cos\Delta=-\sin\Delta_1\sinh\Delta_2\le0.555\theta\sinh(0.11\beta\theta)<0.013$.
Using \eqref{eq:innerlinear} and \eqref{eq:innerar}, we get
\begin{align*}
 Y_1&\ge 0.29c(1-(0.555\theta)^2/6)-1.02\cdot0.109-0.159\cdot0.9\cdot0.013-0.003>0,\\
 Y_2&\ge-0.11\cdot1.01c-0.109\cdot0.013-0.003>-0.11 .
\end{align*}
In view of $2.5<0.9\sqrt A$ and $0.10\cdot2.5^3<\pi/2$, we have $\operatorname{Re}(\ee^{\ii\phi}Y)\ge-0.11$ for $X\le2.5$.

Using $H\le\ee^{-AF(M)}$ and $|Y|\le1.9$ for $M\le0.9$, and \eqref{eq:fiveMean} for $0.9\le M\le1.4$, we see that the combined contribution of $\pm\theta$ from $R\le X\le1.4\sqrt A$ is at least $-I_4(A)$, where
\[
 I_4(A)=\int_R^{0.9\sqrt A} \gamma(X)\ee^{-AF(X/\sqrt A)}\dd X
 +d\sqrt A\int_{0.9}^{1.4}\ee^{-AF(M)}\dd M
\]
and $\gamma(X)=0.11$ if $a=1$ and $X\le2.5$, with $\gamma(X)=1.9$ otherwise.
We claim that $I_4(A)$ decreases for $A\ge8.3$.
Differentiation shows that $F(M)/M^2$ decreases on $(0,1.4]$.
For each $X$ in the first integral, $M=X/\sqrt A$ decreases as $A$ increases, so that $AF(X/\sqrt A)=X^2F(M)/M^2$ increases.
Hence the first integrand decreases with $A$.
For $0.9\le M\le1.4$ we have $0<P_*'(M)\le0.61$ and $P_*(M)<0.60$, which imply $0.30<F(0.9)\le F(M)$ and $0<F'(M)\le0.60$.
In estimating $I_4'(A)$ from above, we may therefore retain only the contribution from the upper limit $0.9\sqrt A$ in differentiating the first integral.
Using $F(M)\le F(0.9)+0.60(M-0.9)$ in the second integral, we arrive at
\[
 2\sqrt A\,I_4'(A)\le\ee^{-AF(0.9)}
 \left(1.9\cdot0.9-d(0.60A-1)\frac{1-\ee^{-0.30A}}{0.60A}\right)<0
\]
since $A\ge8.3$ and $d\ge3.65$.
To estimate $I_4(8.3)$ we use the convexity of $\exp(-8.3 F(M))$ on $[R/\sqrt{8.3},1.4]$.
For $M\le1$ in this interval, $P_*'(M)>0.53$ and $F''(M)<1.1$ imply $8.3F'(M)^2>F''(M)$.
For $M\ge1$ we have $P_*''(M)\le-0.23$ and $F''(M)<0$.
Integrating the chords over four equal subdivisions of each of the intervals $[R,0.9\sqrt{8.3}]$ and $[0.9,1.4]$ gives the upper bounds $0.109$ and $0.049$ with $\gamma$ and $d$ omitted, retaining the factor $\sqrt{8.3}$ in the second integral.
The chord on $[2.5,0.9\sqrt{8.3}]$ gives an upper bound $0.009$ without $\gamma$.
Therefore $I_4(A)\le I_4(8.3)<0.11\cdot0.109+1.9\cdot0.009+5.7\cdot0.049<0.31$ for $a=1$ and $I_4(A)<1.9\cdot0.109+3.65\cdot0.049<0.39$ otherwise.
Since $0.64-0.31-0.31>0$ and $0.64-0.39-0.20>0$, the proposition follows.
\end{proof}

For $L>2$ we have $p=1$.
We extend the products to infinity and replace the quadratic in \eqref{eq:fivequad} by a cubic polynomial.

\begin{lemma}\label{lem:outerfive}
Let $K=5$, $85<\mu\le n^2/2$ and $L>2$.
The sum of the integrals of $|f^*_\theta(x)|$ in \eqref{eq:extint} over $M\ge1.4$ or $|\theta|\ge3\ang$, divided by $4\beta\ang$, is less than $0.25$.
\end{lemma}
\begin{proof}
Let $r=\ee^{-L}<0.136$, so that $t=1/l$ and $nt=L$.
For $s\ge2$ we have $\ee^s g_c(s)=2(c+\ee^{-s})/(1+2c\ee^{-s}+\ee^{-2s})\ge1.52$ by the decrease of the quotient with $\ee^{-s}$.
By \eqref{eq:quaderrors} and the integral of $s g_c(s)$ in Lemma~\ref{lem:moments},
\begin{equation}\label{eq:fivearcscale}
 84.625<l^2\int_0^L s g_c(s)\dd s
 \le l^2\big(\pi^2/6-\ang^2/2-1.52(L+1)r\big)
 <l^2(1.448-4.56r).
\end{equation}
This implies $l>7.64$, $B\le2I(L)/(1+c)+1.5/l^2<3.67$ and $\beta\ge0.2$.
For $L\le3$ the alternating series in \eqref{eq:Iseries} yields $I(L)\le I(3)\le\pi^2/3-34\ee^{-3}+25\ee^{-6}<1.66$.
Then $B<1.87$ and $\beta\ge0.2+0.6/(1+\ee^3)>0.228$.

By $|f^*_\theta(-x)|=|f^*_{-\theta}(x)|$ it suffices to consider $y\ge0$, with angles taken modulo $2\pi$.
Let $\mathcal L^\infty_\theta$ denote the result of extending both products in $\mathcal L_\theta$ to infinity.
The error can be estimated as follows.
\begin{equation}\label{eq:fivearctail}
 \mathcal L_\theta\le\mathcal L^\infty_\theta+lr\,D(y),\qquad
 D(y)=1.70+\frac{2.002}{\sqrt{1+4l^2\sin^2(y/2)}}.
\end{equation}
For $j>n$ let $\rho=\ee^{-\xi/l}<r$.
The inequality $2c^2>1$ implies $1+2c\rho+\rho^2\le\ee^{2c\rho}$.
The contribution of the denominator is bounded above by $\sum_{j>n,\,\eps}c\rho=cr\cosh(\lambda/l)/\sinh(1/(2l))$.
For the numerator we expand $\log(1+\ee^{\ii\eps\theta-\xi z})$ and sum the geometric series for the linear terms, obtaining
\[
 \left|\sum_{j>n,\,\eps}\ee^{\ii\eps\theta-\xi z}\right|
 \le\frac{r\cosh(\lambda/l)}{|\sinh(z/2)|}
 \le\frac{2lr\cosh(\lambda/l)}{\sqrt{1+4l^2\sin^2(y/2)}}.
\]
The absolute contribution of the higher powers can be bounded above by $\sum_{j>n,\,\eps}\rho^2/(2(1-r))=r^2\cosh(2\lambda/l)/(2(1-r)\sinh(1/l))$.
Using $|\lambda|\le0.3$, $l>7.64$ and $r<0.136$, we find that $2\cosh(\lambda/l)<2.002$ and $2c\cosh(\lambda/l)+r\cosh(2\lambda/l)/(2(1-r))<1.70$, which proves \eqref{eq:fivearctail}.

For $s\in\mathbb R$ let $z_0=\operatorname{sech}s$, $U=z_0/(1-z_0^2/2)$, $V=\sqrt2\operatorname{arctanh}(z_0/\sqrt2)$ and
\[
 b_1(s)=(U+3V)/4,\qquad b_2(s)=z_0U/4,\qquad b_3(s)=(U-V)/4.
\]
For $s>0$ and $v\in\mathbb R$ we have
\begin{equation}\label{eq:fivearccubic}
 \log(1+2\ee^{-s}\cos v+\ee^{-2s})
 \le\tfrac12\log(1+\ee^{-4s})
       +\sum_{d=1}^3(-1)^{d-1}b_d(s)\cos(dv).
\end{equation}
With $u=\cos v$, the right-hand side is a cubic polynomial in $u$ which agrees with $\log(1+2\ee^{-s}u+\ee^{-2s})$ in value and first derivative at $u=\pm1/\sqrt2$.
The fourth derivative of the logarithm with respect to $u$ is negative.
The interpolation error is therefore non-positive, being $(u^2-1/2)^2/24$ times this derivative at an intermediate point.

With $s=t\xi$ and $v=\eps\theta+\xi y$, we sum half of \eqref{eq:fivearccubic} over $j\ge1,\eps=\pm1$ and subtract the logarithm of the denominator.
The function $\log(1+2c\ee^{-s}+\ee^{-2s})$ has derivative $-g_c(s)$, so integration by parts gives $\pi^2/6-\ang^2/2$ for its integral on the half-line.
Expanding $\tfrac12\log(1+\ee^{-4s})$ gives $\pi^2/96$ for the other integral.
The derivatives of these two integrands increase from $-1$ to $0$ as $s$ runs from $0$ to infinity.
By \eqref{eq:quad} we get an upper bound of $1/(4l)$ for the total error.
The constant term is therefore bounded above by
\[
 -l(\pi^2/6-\ang^2/2-\pi^2/96)+1/(4l)<-1.3447l+0.033 .
\]

To estimate the cosine sums we first compute the transforms $\widehat b_d(v)=\int_0^\infty b_d(s)\cos(vs)\dd s$.
We extend the definition $w_u(s)=1/(\cosh s+u)$ to $-1<u\le1$.
Note that $2U=w_{-1/\sqrt2}(s)+w_{1/\sqrt2}(s)$, $\sqrt2 z_0U=w_{-1/\sqrt2}(s)-w_{1/\sqrt2}(s)$ and $\sqrt2 V=\int_{-1/\sqrt2}^{1/\sqrt2}w_u(s)\dd u$.
To derive \eqref{eq:fivearctransforms}, we substitute $\omega_0=\pi/4,3\pi/4$ in \eqref{eq:unicos} and integrate with $u=\cos\omega_0$.
For $v>0$ and $w=\pi v/4$ we have
\begin{align}
 \widehat b_1(v)&=\frac{\pi}{4\sqrt2}\frac{\cosh w+3\sinh(w)/v}{\cosh(2w)},&
 \widehat b_2(v)&=\frac{\pi}{8\cosh w},\notag\\
 \widehat b_3(v)&=\frac{\pi}{4\sqrt2}\frac{\cosh w-\sinh(w)/v}{\cosh(2w)}.\label{eq:fivearctransforms}
\end{align}
For $v=0$ we take limits.

By Fourier expansion we obtain, for $d=1,2,3$,
\begin{equation}\label{eq:fivearcsum}
 \frac12\sum_{j\ge1,\,\eps}b_d(t\xi)\cos(d(\eps\theta+\xi y))
 =l\sum_{k\in\mathbb Z}\widehat b_d(|dM-2\pi kl|)\cos(d\theta+2\pi k\delta).
\end{equation}
For $\eps=1$ we have $\xi=j-1+\delta$ and for $\eps=-1$ we have $\xi=j-\delta$.
By evenness of $b_d$ the left-hand side is half the real part of $\ee^{\ii d\theta}\sum_{m\in\mathbb Z}b_d((m+u)/l)\ee^{\ii d(m+u)y}$ at $u=\delta$.
The periodic sum and its first two derivatives converge uniformly on $[0,1]$ by exponential decay.
Multiplying the sum by $\ee^{-2\pi\ii ku}$ and integrating over $[0,1]$ with $s=(m+u)/l$ gives the Fourier coefficient $2l\widehat b_d(|dM-2\pi kl|)$, proving \eqref{eq:fivearcsum}.

The terms with $k=0$ contribute, after division by $l$,
\[
 V_\theta(M)=\widehat b_1(M)\cos\theta-\widehat b_2(2M)\cos(2\theta)
                            +\widehat b_3(3M)\cos(3\theta).
\]
For $v>0$, $\tanh w\le w<v$ implies the non-negativity of the transforms.
Both $\cosh w/\cosh(2w)$ and $\tanh(w)/w$ decrease, and so does $\widehat b_1$.
We claim that
\begin{equation}\label{eq:fivearcsign}
 V_{\pm\ang}(M)\le 0.81\widehat b_1(M),\qquad
 V_{\pm3\ang}(M)\le0,\qquad V_\pi(M)\le0.
\end{equation}
The first and last inequalities follow from the signs of the cosines.
For the second, \eqref{eq:fivearctransforms} gives $\widehat b_1(v)/\widehat b_2(2v)\ge\sqrt2(1+3\pi/4)>4.74$ and
\[
 \frac{\widehat b_3(3v)}{\widehat b_2(2v)}
 =\sqrt2\,\frac{\cosh(3w)\cosh(2w)}{\cosh(6w)}
              \left(1-\frac{\tanh(3w)}{3v}\right)<0.65 .
\]
For $0<v\le0.5$ we have $\cosh(3w)\cosh(2w)\le\cosh(6w)$ and $\tanh(3w)/(3v)\ge\tanh(3\pi/8)/1.5>0.55$.
For $v\ge0.5$ the quotient is bounded above by $\ee^{-\pi/8}(1+\ee^{-3\pi/4})(1+\ee^{-\pi/2})/\sqrt2<0.65$.
It follows that $V_{3\ang}(M)\le(-0.309\cdot4.74+0.81\cdot1.65)\widehat b_2(2M)<0$.

Among the terms with $k\ne0$, we retain those with $k=1$ and $d=2,3$.
For each $d=1,2,3$ we sum separately over $k\le-1$ and $k\ge1$, omitting $k=1$ in the latter sum for $d=2,3$.
For $0\le M\le\pi l$ the first distance $|dM-2\pi kl|$ in each of the six tails is at least $\pi l$.
In each tail this distance increases by $2\pi l$ whenever $|k|$ increases by $1$.
By \eqref{eq:fivearctransforms} we have $\widehat b_d(v)\le\ee^{-\pi v/4}$ for $v\ge9$.
After division by $l$ the absolute contribution of the six tails does not exceed $6\ee^{-\pi^2l/4}/(1-\ee^{-\pi^2l/2})<10^{-6}$.
Combining \eqref{eq:fivearctail} and \eqref{eq:fivearcsum}, we infer
\begin{align}
 \mathcal L_\theta
 &\le 0.036-l(1.3445-rD(y))+lV_\theta(M)\notag\\
 &\quad-l\widehat b_2(2\pi l-2M)\cos(2\theta+2\pi\delta)\notag\\
 &\quad+l\widehat b_3(|2\pi l-3M|)\cos(3\theta+2\pi\delta).\label{eq:fivearcmain}
\end{align}

We now turn to the integration of \eqref{eq:fivearcmain}.
Let $s_\rho=\sqrt{84.625/(1.448-4.56\rho)}$ for $0\le\rho\le0.136$.
For $j\in\{1/2,3/2\}$, $0\le u\le0.447$ and $0\le b\le3.71$ let
\begin{equation}\label{eq:fiveJ}
 \mathcal J_j(u,b)=\frac{2\sqrt{3.67}\,\ee^{0.036}}{0.8\ang}
 \max_{\rho,\eta,\,s}
 \eta s^j\exp\left(-\left(1.344-u-\frac{1.448b}{4.56}\right)s
                         -\frac{84.625b}{4.56s}\right),
\end{equation}
where $(\rho,\eta)\in\{(0.136,0.63),(0.05,1)\}$ and $s_0\le s\le s_\rho$.
Then
\begin{equation}\label{eq:fivearcmax}
 \frac{2\sqrt B}{4\beta\ang}l^j\ee^{0.036-l(1.344-u-br)}
 \le\mathcal J_j(u,b).
\end{equation}
For $L\le3$ we have $r<0.136$ and $\sqrt{B/3.67}\cdot0.2/\beta<0.63$, and for $L>3$ we have $r<0.05$.
By \eqref{eq:fivearcscale}, $l>s_0$ and $r\le(1.448-84.625/l^2)/4.56$.
This proves \eqref{eq:fivearcmax} for $l\le s_\rho$.
For $l\ge s_\rho$ the function $l^j\exp(-(1.344-u-b\rho)l)$ decreases with $l$, since $1.344-u-b\rho>j/s_\rho$.
For each pair $(\rho,\eta)$ in \eqref{eq:fiveJ} the logarithmic derivative $j/s-1.344+u+(1.448+84.625/s^2)b/4.56$ decreases with $s$.
It suffices to compare the endpoint values with the value at any interior root of $(1.344-u-1.448b/4.56)s^2-js-84.625b/4.56=0$.

For $M\le6$ we have $2\pi l-2M\ge2\pi l-3M>30$, so the sum of the last two transforms in \eqref{eq:fivearcmain} is less than $0.0005$.
With $\dd X=\sqrt{lB}\dd M$ the factor $2\sqrt{lB}/(4\beta\ang)$ accounts for both signs of $y$ and the normalization.
For $M\le1.4$ and $|\theta|\ge3\ang$ we have $D(y)<3.71$ and $V_\theta(M)\le0$ by \eqref{eq:fivearcsign}.
These three angles contribute no more than $4.2\mathcal J_{1/2}(0,3.71)<0.014$.

Next, we subdivide the interval $[1.4,6]$ at $1.6,2,2.5$ and $3.5$.
On the five intervals in increasing order we have $0.81\widehat b_1(M)\le u$ and $D(y)\le b$ with
\[
 (u,b)=(0.447,2.87),\quad(0.357,2.77),\quad(0.232,2.60),\quad
 (0.139,2.45),\quad(0.054,2.26).
\]
Both functions decrease with $M$, and at the left endpoint $v$ we have $2l\sin(v/(2l))\ge v(1-v^2/(24\cdot7.64^2))$.
By \eqref{eq:fivearcsign} and \eqref{eq:fivearcmax} the contribution of an interval of length $d$ does not exceed $d(2\mathcal J_{1/2}(u,b)+3\mathcal J_{1/2}(0,b))$.
The five bounds $0.0384$, $0.0277$, $0.0088$, $0.0082$ and $0.0124$ add up to less than $0.096$.

Consider, for instance, the interval $2\le M\le2.5$.
For $j=1/2$ and $b=2.60$, the positive root of the quadratic lies in $(13.882,13.883)$ when $u=0.232$ and in $(10.142,10.143)$ when $u=0$.
Since $10.110<s_{0.136}<10.111$ and $8.328<s_{0.05}<8.329$, both roots exceed both right endpoints.
Substituting $s_{0.136}$ with $\eta=0.63$ and $s_{0.05}$ with $\eta=1$ gives, including the prefactor, $0.007402,0.006399$ as upper bounds for $u=0.232$ and $0.000709,0.000927$ for $u=0$.
Thus the contribution is less than $0.007402+1.5\cdot0.000927<0.0088$.

Finally, for $6\le M\le\pi l$ we have $D(y)<2.05$ and $V_\theta(M)\le0.81\widehat b_1(6)<0.0061$.
Let $u=\pi l-M$ and $v=|2\pi l-3M|$.
If $u\le5$, then $v\ge\pi l-15>9$, while $u>5$ implies $2u>10$.
In either case at least one of $\widehat b_2(2u),\widehat b_3(v)$ is below $\ee^{-9\pi/4}<0.0009$.
Since $5\delta=a$ and $5\nmid6$, the angles $2\theta+2\pi\delta$ run through the multiples of $2\pi/5$ and $3\theta+2\pi\delta$ through $\cT$ modulo $2\pi$.
Each of $-\cos(2\theta+2\pi\delta)$ and $\cos(3\theta+2\pi\delta)$ is positive for just two angles and equals $c$ there.
Bounding the smaller transform by $0.0009$ and summing with the other cosine yields
\[
 \sum_{\theta\in\cT}|f^*_\theta(x)|
 \le \ee^{0.036-l(1.344-0.008-2.05r)}
 \left(5+2(\ee^{cl\widehat b_2(2u)}-1)+2(\ee^{cl\widehat b_3(v)}-1)\right).
\]

By the series for $\operatorname{arctanh}$ we have $U\ge V$, so $b_d\ge0$ for $d=2,3$.
The transforms are non-negative by \eqref{eq:fivearctransforms}, and $b_d\ge0$ implies $\widehat b_d(s)\le\widehat b_d(0)$.
By convexity, $\ee^{cl\widehat b_d(s)}-1\le(\ee^{cl\widehat b_d(0)}-1)\widehat b_d(s)/\widehat b_d(0)$.
In $\int_0^\infty\ee^{-\epsilon s}\widehat b_d(s)\dd s$, $\epsilon>0$, integration first in $s$ and rescaling give $\int_0^\infty b_d(\epsilon v)/(1+v^2)\dd v$.
For $\epsilon\downarrow0$ the integrand on the left increases to $\widehat b_d(s)$, while on the right we can use $\sup_{u\ge0}b_d(u)/(1+v^2)$ as a majorant.
By monotone and dominated convergence, respectively, we get $\int_0^\infty\widehat b_d(s)\dd s=\pi b_d(0)/2$.
By \eqref{eq:fivearctransforms}, $\widehat b_2(0)=\pi/8$ and $\widehat b_3(0)=\pi(1-\pi/4)/(4\sqrt2)<0.1192$.
Accounting for both branches of $v$, we infer
\[
 \int_6^{\pi l}\frac{\widehat b_2(2u)}{\widehat b_2(0)}\dd M
 \le\frac{\pi b_2(0)}{4\widehat b_2(0)}=1,\qquad
 \int_6^{\pi l}\frac{\widehat b_3(v)}{\widehat b_3(0)}\dd M
 \le\frac{\pi b_3(0)}{3\widehat b_3(0)}<1.7 .
\]
We have $0.008+c\widehat b_2(0)<0.327$ and $0.008+c\widehat b_3(0)<0.105$.
By \eqref{eq:fivearcmax} with $j=3/2$ for the length $\pi l-6\le\pi l$ and $j=1/2$ for the differences, we get
\[
 5\pi\mathcal J_{3/2}(0.008,2.05)
 +2\mathcal J_{1/2}(0.327,2.05)+3.4\mathcal J_{1/2}(0.105,2.05)<0.132 .
\]
Adding the three estimates gives $0.014+0.096+0.132=0.242<0.25$, as desired.
\end{proof}

\begin{proposition}\label{prop:dfivelong}
Let $K=5$, $1\le a\le4$, $85<\mu\le n^2/2$ and $L>2$.
Then $[q^m]D_n(q)>0$.
\end{proposition}
\begin{proof}
Let $\theta=\ang$, $A=lB$ and $Y=Y_1+\ii Y_2=A_\theta/(\beta\theta)$ as in \eqref{eq:ampvars}.
We estimate the integrals separately for $2<L\le3.3$ and $L>3.3$.
With $I_c,G_c$ as in \eqref{eq:IGdef}, we infer from \eqref{eq:fivearcscale}, \eqref{eq:quad} and the increase of $I_c(L)/\sqrt{G_c(L)}$ in the proof of Lemma~\ref{lem:lb} that $l>7.64$ and
\[
 A\ge I_c(L)\sqrt{84.625/G_c(L)}-1.5/l\ge0.841\sqrt{84.625/0.812}-1.5/l>8.38,
\]
since $I_c(2)>0.841$ and $G_c(2)<0.812$.
Using $g_c(u)\ge2c\ee^{-u}/(1+\ee^{-u})^2$, we get $G_c(3.3)\le G_c(\infty)-8.6c\ee^{-3.3}/(1+\ee^{-3.3})^2<1.21$, whence $l>8.36$ for $L\le3.3$.
For $L>3.3$ three terms of the alternating series in \eqref{eq:Iseries} yield $I(3.3)>1.890$.
We infer $A>16$ from
\[
 I_c(3.3)\ge I(3.3)(1+3(1-c)I(3.3)/3.3^3)>1.946,\qquad
 A\ge I_c(3.3)\sqrt{84.625/1.21}-1.5/l.
\]

We divide \eqref{eq:integral} by $8\beta\theta$.
Since $t>0$, the factors of $F_{\pm\theta}(z)$ never vanish.
By \eqref{eq:opposite}, \eqref{eq:phase} and conjugation, the contribution of $\pm\theta$ for $M\le1.4$ is $\int_0^{1.4\sqrt A}H\operatorname{Re}(\ee^{\ii\phi}Y)\dd X$.
We have $|\cosh(\lambda z+\ii v)|\le\cosh(0.3/l)<1.001$ for real $v$, and the estimates in the proof of Lemma~\ref{lem:outerfive} sum to $0.242$.
For $L>3.3$ we have $\ee^{-L}<0.037$.
Repeating the proof of Lemma~\ref{lem:outerfive} with only $(\rho,\eta)=(0.037,1)$ in \eqref{eq:fiveJ}, we find that the contribution of the three angles $\pm3\ang,\pi$ on $M\le1.4$ does not exceed $0.0053$.
On summing over all angles, we obtain the upper bounds $0.057$ for $1.4\le M\le6$ and $0.130$ for $6\le M\le\pi l$.
By \eqref{eq:extint} the integrals apart from those for $\pm\theta$ on $M\le1.4$ contribute in absolute value less than $0.25$ for $2<L\le3.3$ and $0.20$ for $L>3.3$.
For $\lambda<0$ we have $\beta\ge0.6-0.2f(2)>0.576$ and $\sqrt{1.87/3.67}\cdot0.2/0.576<0.4\cdot0.63$.
For the terms with $\eta=1$ in \eqref{eq:fiveJ} we have $0.2/\beta<0.4$.
Thus for $\lambda<0$ we may multiply both bounds $0.25$ and $0.20$ by $0.4$.

For $M\le1.4$ we use $C_0=11$ in \eqref{eq:deltaerr} by \eqref{eq:uniden}.
Let $b=\min\{\delta,1-\delta\}$ as in \eqref{eq:deltaerr}.
For $\lambda>0$ and $\lambda<0$, the bounds $0.6$ and $0.24$ on $b(1-2b)/\beta$ give relative errors bounded by $0.082$ and $0.033$, respectively.
For $M\le0.65$, Lemma~\ref{lem:innerdelta} with $C_0=5.3$ yields the upper bounds $0.0131$ for $\lambda>0$ and $0.0053$ for $\lambda<0$.

Since $nt=L$, we have $P=|1-2\delta|f(L)/\beta$ by \eqref{eq:ampvars}.
We have $P\le3/(4+\ee^L)$ for $\lambda>0$ and, in view of $\delta\le0.8$, $P\le0.75\ee^{-L}$ for $\lambda<0$.
By \eqref{eq:longg} we have $|g(nz)|\le\theta/(\ee^L-1)$, whence
\[
 \frac{|\Delta|}{\beta\theta}\le
 \begin{cases}
 1.082+P(\coth(L/2)-1)&\text{if }\lambda>0,\\
 1.033+P(\coth(L/2)+1)&\text{if }\lambda<0.
 \end{cases}
\]
Combining these estimates with $|\Delta_2|\le(0.082+1/(\ee^L-1))\theta$, we obtain
\[
 \frac{|\sin\Delta|}{\beta\theta}\le\frac{|\Delta|\cosh\Delta_2}{\beta\theta}
 \le\begin{cases}1.30 &(2<L\le3.3),\\1.10 &(L>3.3).\end{cases}
\]
We next show that for $M\le1.4$,
\begin{equation}\label{eq:fiveY}
 |Y|\le
 \begin{cases}1.04 &(\lambda>0),\\1.21 &(\lambda<0)\end{cases}
 \quad\text{if }2<L\le3.3,\qquad
 |Y|\le
 \begin{cases}0.92 &(\lambda>0),\\1.07 &(\lambda<0)\end{cases}
 \quad\text{if } L>3.3.
\end{equation}
Let $\gamma=|\lambda|/(l\beta)$.
For $\lambda<0$ we have $\gamma\le0.079$, $|\lambda z|\le0.068$ and $|\cos\Delta|\le\cosh(0.24\theta)$, so the assertion follows from the bounds on $|\sin\Delta|$.
Suppose now that $\lambda>0$.
Recall that $0.2+0.6f(L)\le\beta\le0.425$ and $P\le3/(4+\ee^L)$.
For $2<L\le3.3$ we have $l>8.36$ and hence $\gamma\le0.163$ and $P\le0.264$, whereas for $L>3.3$ we have $l>7.64$, $\gamma\le0.197$ and $P\le0.097$.
Integration as in \eqref{eq:innerge} gives $\operatorname{Re} g(nz)\le g(L)\le\theta f(L)$.
Together with $|g(nz)|\le\theta/(\ee^L-1)$ and the relative error bound $0.082$ this implies
\[
 0.30\le 1-0.082-2.314P\le\frac{\Delta_1}{\beta\theta}\le1.082,\qquad
 \frac{|\Delta_2|}{\beta\theta}\le0.082+\frac3{\ee^L-1}
 \le\begin{cases}0.552 &(L\le3.3),\\0.197 &(L>3.3).\end{cases}
\]
By $|\lambda z|\le0.068$ and $|\Delta|\cosh\Delta_2\le1.30\beta\theta$ the error in \eqref{eq:innerlinear} is below $0.003$.
Note that
\[
 |\operatorname{Im}\cos\Delta|\le0.29\sinh(0.24\theta),\qquad
 \cos\Delta_1\cosh\Delta_2\ge\cos(0.46\theta).
\]
It follows that the real part of $(1-\ii M)(\sin\theta/\theta)\cos\Delta$ is at least $0.82$ and the absolute value of its imaginary part is less than $1.39$.
Consequently
\[
 \begin{aligned}
 0<Y_1&\le0.894-0.82\gamma,\qquad &|Y_2|&\le0.462+1.39\gamma &&(2<L\le3.3),\\
 0<Y_1&\le0.886-0.82\gamma, &|Y_2|&\le0.166+1.39\gamma &&(L>3.3).
 \end{aligned}
\]
For the lower bound on $Y_1$ we used $0.809\cdot0.30(1-(0.46\theta)^2/6)-0.197\cdot0.936(1.012+1.4\cdot0.29\sinh(0.24\theta))-0.003>0$, and for the upper bounds we used $|\Delta_2|\le0.24\theta$ for $2<L\le3.3$ and $|\Delta_2|\le0.121\theta$ for $L>3.3$.
In each case the sum of the squares of the upper bounds for $Y_1$ and $|Y_2|$ is convex in $\gamma$.
It therefore suffices to substitute $\gamma=0,0.163$ for $2<L\le3.3$ and $\gamma=0,0.197$ for $L>3.3$.

We now estimate the main integral by \eqref{eq:sinint}.
By \eqref{eq:unimom} and \eqref{eq:innerB}, $B_4/(lB^2)\le0.61\cdot6/8.36<0.44$ for $2<L\le3.3$ and $B_4/(lB^2)\le5.7/7.64$ for $L>3.3$.
It follows from Lemma~\ref{lem:innerphase}, \eqref{eq:decay} and \eqref{eq:E} that we may take
\begin{equation}\label{eq:fiveR}
 (R,a_1,a_2,d_1)=
 \begin{cases}
  (1.88,0.556,0.34,0.12)&(2<L\le3.3),\\
  (2.13,0.556,0.28,0.156)&(L>3.3),
 \end{cases}
\end{equation}
where $M=X/\sqrt A\le0.65$ for $0\le X\le R$ in both cases.

For $0\le X\le R$ and $\lambda>0$ we use \eqref{eq:innerdr} with $\eta=0.0131$ and $P(1-f(L))\le0.233$.
For $2<L\le3.3$ the coefficient of $-X^2$ in the lower bound does not exceed $0.615\cdot6\cdot0.233/8.36<0.103$.
For $L>3.3$ we use the decrease of $L^2/(4+\ee^L)$ on $[3.3,\infty)$ to bound the factor multiplying $-X^2$ in \eqref{eq:innerdr} by $0.615\cdot3\cdot3.3^2/(16(4+\ee^{3.3}))<0.041$.
By \eqref{eq:innerlog} we have $\Delta_2/(\beta\theta)\ge-0.0131$ when $LM\le\pi$.
If $LM>\pi$, then $L>3.3$ since $M\le0.65$, and hence $M\le2.13/4$ by $A>16$.
It follows that $L>4\pi/2.13>5.89$ and $\Delta_2/(\beta\theta)\ge-0.0131-3/(\ee^{5.89}-1)>-0.022$.
We have $0<\Delta_1\le1.0131\beta\theta\le0.431\theta$.
For $\Delta_2<0$ the two estimates imply $|\operatorname{Im}\cos\Delta|\le0.431\theta\cdot1.01\cdot0.022\beta\theta$.
With the error in \eqref{eq:innerlinear} below $0.003$, the argument for \eqref{eq:innerar} yields
\[
 Y_1\ge0.809\cdot0.987\Delta_1/(\beta\theta)-\gamma-0.005,\qquad
 Y_2\ge\begin{cases}-0.025 &(L\le3.3),\\-0.032 &(L>3.3).\end{cases}
\]

It remains to consider $\lambda<0$.
The maximum of $|\sin v|/(\cosh L+c\cos v)$ is attained at $\cos v=-c/\cosh L$.
With $nz=L-\ii ny$ we infer from \eqref{eq:innerlog} that
\[
 |\operatorname{Im} g(nz)|\le\tfrac12\operatorname{arsinh}\!\left(\frac{\sin\theta}{\sinh L}\right)
 \le\frac{\theta}{2\sinh L},\qquad
 \frac{|1-2\delta|\,|\operatorname{Im} g(nz)|}{\beta\theta}\le\frac P{1-\ee^{-L}}\le\frac{0.75}{\ee^2-1}
\]
by $P\le0.75\ee^{-L}$.

Moreover, \eqref{eq:innerge} and $|g(nz)|\le\theta/(\ee^2-1)$ imply $0.9947\beta\theta\le\Delta_1\le0.9\theta$.
The inequality $|\Delta_2|/(\beta\theta)\le0.0053+0.75/(\ee^2-1)$ implies $c\cosh\Delta_2<0.83$.
Substituting these bounds, $\gamma<0.079$ and $\sqrt{1+M^2}<1.193$ in \eqref{eq:innerlinear}, we get
\begin{align*}
 Y_1&\ge 0.809\cdot0.9947(1-(0.9\theta)^2/6)-0.079\cdot1.193-0.003>0.657,\\
 |Y_2|&\le 0.83(0.0053+0.75/(\ee^2-1))+0.079\cdot1.193+0.003<0.20 .
\end{align*}

Substituting the constants from \eqref{eq:fiveR} and the values of $s_0,u_0,v_0,w_0$ in the table into \eqref{eq:sinint}, we infer from \eqref{eq:gtail} and \eqref{eq:gmom} the lower bounds in the last column.
\[
 \begin{array}{|c|c|c|c|c|c|c|}\hline
 &\operatorname{sgn}\lambda&s_0&u_0&v_0&w_0&\text{lower bound for }\int_0^R H\operatorname{Re}(\ee^{\ii\phi}Y)\dd X\\ \hline
 2<L\le3.3&+&0.60&0.084&0.025&0&0.594346\\
 2<L\le3.3&-&0.657&0&0.20&0&0.688566\\ \hline
 L>3.3&+&0.575&0.034&0.032&0&0.596296\\
 L>3.3&-&0.657&0&0.20&0&0.650533\\ \hline
 \end{array}
\]
In particular, $\int_0^R H\operatorname{Re}(\ee^{\ii\phi}Y)\dd X$ exceeds $0.59$ for $\lambda>0$ and $0.64$ for $\lambda<0$.

Finally, we apply \eqref{eq:tailsplit} with $v=0.809$.
For $2<L\le3.3$ we have $B_4/(lB^2)<0.44$, and for $L>3.3$ we have $A>16$ and $1/l<0.15$.
The row $v=0.809$ of \eqref{eq:tailbounds} therefore yields $\int_R^{1.4\sqrt A}H\dd X\le0.313$ for $2<L\le3.3$ and $\int_R^{1.4\sqrt A}H\dd X\le0.386$ for $L>3.3$.
In view of the bounds on $|Y|$ in \eqref{eq:fiveY}, the positivity of the normalized sum now follows from
\[
 \begin{aligned}
 0.59&>\max\{0.25+1.04\cdot0.313,0.20+0.92\cdot0.386\},\\
 0.64&>\max\{0.10+1.21\cdot0.313,0.08+1.07\cdot0.386\}.
 \end{aligned}
\]
\end{proof}

\begin{corollary}\label{cor:dfive}
For $K=5$ and $1\le a<5$ we have $D_n(q)\succeq0$ for every $n\ge0$.
Moreover, $[q^m]D_n(q)>0$ whenever $\min\{\mu,n^2-\mu\}>85$, with $\mu$ as in \eqref{eq:mu}.
\end{corollary}
\begin{proof}
By \eqref{eq:reverse} we may assume $1\le a\le2$.
For $n<7$ we have $D_n\succeq0$ by \eqref{eq:smallnD}, and for $m<0$ or $m>n^2-1$ the coefficient vanishes by \eqref{eq:gauss} and \eqref{eq:reverse}.
In all these cases $\min\{\mu,n^2-\mu\}\le85$.
Otherwise, let $w=2m+1-n^2$ and $y^2=n^2-|w|$ as in Proposition~\ref{prop:dends}.
By \eqref{eq:mu}, $2\mu-n^2=w+4\lambda$.
If $\min\{\mu,n^2-\mu\}\le85$, then $y^2\le170+4|\lambda|$.
Since $y^2$ is odd, the bounds $171.2$ for $a=1$ and $170.4$ for $a=2$ reduce to $171$ and $169$.
Proposition~\ref{prop:dends} then gives $[q^m]D_n(q)\ge0$.
If $\min\{\mu,n^2-\mu\}>85$, we use \eqref{eq:reverse} if necessary to ensure $\mu\le n^2/2$.
The strict inequality follows from Proposition~\ref{prop:five2} for $L=2$ and Proposition~\ref{prop:dfivelong} for $L>2$.
\end{proof}

\section{A combinatorial proof for modulus three}\label{sec:three}

It remains to prove Theorem~\ref{thm:diff} for $K=3$, in which case we may assume $a=1$ by \eqref{eq:reverse}.
Our $D_n(q)=A_n(q)-B_n(q)$ differs from the polynomial denoted by $D_n(q)$ in \cite{Wang}.
Throughout this section let $X=q^3$, $[r]_X=(1-X^r)/(1-X)$ for $r\ge1$, and
\begin{equation}\label{eq:threeT}
 S_i=1+q^i+q^{2i},\qquad T_i=\prod_{v=2}^i S_v\quad(i\ge1),
\end{equation}
with $T_1=1$.
For $n\ge2$, $T_{n-1}$ is the product in Wang's formula \cite[(3.12)]{Wang}.
For Laurent polynomials in several indeterminates, $\succeq$ is understood coefficientwise in all the indeterminates.
All intervals of degrees in this section consist of integers.

\begin{theorem}\label{thm:new}
For $K=3$ and $a=1$, the polynomial $D_n(q)=A_n(q)-B_n(q)$ has non-negative coefficients for all $n\ge0$.
Moreover, for $n\ge5$ and $T_{n-1}$ as in \eqref{eq:threeT} we have
\[
 D_n(q)\succeq\frac1{20}(q^2+q^n+q^{n+2})T_{n-1}.
\]
\end{theorem}

For $n\ge5$ the polynomial $T_{n-1}$ is palindromic of degree $n^2-n-2$.
It follows from \eqref{eq:reverse} that for $a=2$ the lower bound becomes $(1+q^2+q^n)T_{n-1}/20$.

We start with Andrews' expansions in Lemma~\ref{lem:andrews}.
For $n\ge1$ we set $A_{n,j},B_{n,j},C_{n,j}$ equal to zero whenever $j$ lies outside the corresponding range in Lemma~\ref{lem:andrews}.
We have
\begin{equation}\label{eq:Dparts}
 D_n=\sum_{j=0}^{\lfloor n/3\rfloor}D_{n,j},\qquad
 D_{n,j}:=A_{n,j}-B_{n,j}\quad(j\ge0).
\end{equation}
Then $D_{n,j}=0$ for $3j>n$, and for $n\ge2$ cancellation of the common factors yields
\begin{equation}\label{eq:Dleading}
 D_{n,0}=(q^2+q^n+q^{n+2})T_{n-1}.
\end{equation}
Replacing $q$ by $1/q$ in the expansions in Lemma~\ref{lem:andrews} and using $(q^{-1};q^{-1})_r=(-1)^rq^{-r(r+1)/2}(q;q)_r$, we find that
\begin{equation}\label{eq:inversion}
 q^{n^2}A_{n,j}(1/q)=A_{n,j}(q),\qquad q^{n^2}B_{n,j}(1/q)=qC_{n,j}(q).
\end{equation}

Our aim is to bound the negative contributions from $D_{n,j}$, $j\ge1$, in terms of the coefficients of $D_{n,0}$.
The factorization used for this purpose depends on $n$ and $j$.
For $n\ge6j+3$ we can regard $q^n$ as an independent variable, whereas for $3j\le n\le6j+2$ we will associate certain factors $1-q^{3i}$ with $S_{i+j}$.
In either case we need lower bounds for the coefficients of $T_i$.

For $i\ge1$ let $\tau_i=\deg T_i=i(i+1)-2$.
For $i\ge6$ we define $f_i(s)$ for integers $s\le\tau_i/2$, with $f_i(s)=0$ for $s<0$.
For $i=6,9$ and $0\le s\le\tau_i/2$ let $f_i(s)$ be the smallest of the numbers $[q^v]T_i$ for $s\le v\le\tau_i-s$.
For $i=7,8$ and $i\ge10$ let
\begin{equation}\label{eq:threeprofile}
 f_i(s)=f_{i-1}(\min\{s,\tau_{i-1}/2-i\})+f_{i-1}(s-i)+f_{i-1}(s-2i).
\end{equation}
It follows by induction that $f_i$ is non-decreasing and $[q^v]T_i\ge f_i(s)$ for $s\le v\le\tau_i-s$.
In fact, by symmetry we may assume $s\le v\le\tau_i/2=\tau_{i-1}/2+i$.
Then $\min\{v,\tau_{i-1}-v\}\ge\min\{s,\tau_{i-1}/2-i\}$ and $v-i,v-2i\le\tau_{i-1}/2$.
The three summands in \eqref{eq:threeprofile} are therefore lower bounds for $[q^v]T_{i-1}$, $[q^{v-i}]T_{i-1}$ and $[q^{v-2i}]T_{i-1}$, whose sum is $[q^v]T_i$.
Starting with $T_1=1$, the recurrence $[q^v]T_i=\sum_{l=0}^2[q^{v-li}]T_{i-1}$ gives the following values for $0\le s\le\tau_i/2$,
\[
\begin{aligned}
 f_6:\ &0,0,1,1,2,2,3,3,4,4,6,6,8,8,9,9,10,10,11,11,13,\\
 f_9:\ &0,0,1,1,2,2,3,4,6,6,9,10,13,15,19,21,27,29,35,39,46,50,58,63,\\
       &72,77,86,92,102,107,118,122,133,138,146,151,160,162,170,172,178,178,181,181,185 .
\end{aligned}
\]

To compare $T_i$ with the $q$-binomial coefficients, let
\begin{equation}\label{eq:profilemax}
 F_i(k)=\max_{\substack{0\le r\le i\\0\le l\le k}}[X^l]\qb ir_X\qquad(i\ge1,\ k\ge0),
\end{equation}
with $F_i(k)=0$ for $k<0$.
By symmetry we may assume $r\le i/2$.
By removing a part $i-r\ge\lceil i/2\rceil$ from each partition containing such a part, we infer that
\begin{equation}\label{eq:pas}
 F_i(k)\le F_{i-1}(k)+F_{i-1}(k-\lceil i/2\rceil)\qquad(i\ge2).
\end{equation}

\begin{lemma}\label{lem:profile}
Let $i\ge18$ and let $k,c$ be integers with $k\ge0$ and $c\ge3$.
Let $\tau_i=i(i+1)-2$ be the degree of $T_i$ in \eqref{eq:threeT} and let $F_i(k)$ be as in \eqref{eq:profilemax}.
If $v$ is an integer with $\min(v,\tau_i-v)\ge3k+c$, then
\[
 [q^v]T_i\ \ge\ \min\{i^2,(c-3)^2/9\} F_i(k).
\]
\end{lemma}
\begin{proof}
For $i=18$ we use $\qb ir_X=\qb{i-1}r_X+X^{i-r}\qb{i-1}{r-1}_X$, with initial values $1$ for $r=0,i$, to obtain the following values of $F_{18}(k)$ for $0\le k\le40$,
\[
\begin{aligned}
 &1,1,2,3,5,7,11,15,22,30,40,52,69,87,111,138,171,207,251,297,352,\\
 &411,476,545,622,699,782,867,954,1040,1128,1210,1292,1368,\\
 &1437,1499,1555,1598,1632,1656,1667 .
\end{aligned}
\]
By symmetry and $r(18-r)\le81$, we have $F_{18}(k)=1667$ for $k>40$.
With $s=\min(v,\tau_{18}-v)$, it suffices to prove
\[
 9f_{18}(s)\ge J(s):=\max_{0\le k\le40}F_{18}(k)\min\{54,\max(0,s-3k-3)\}^2 .
\]
For $s=3$ we have $J(s)=0$.
The two halves of the following table list consecutive intervals $[l,u]$ covering $4\le s\le170$.
On each interval we have $9f_{18}(s)\ge9f_{18}(l)\ge J(u)\ge J(s)$.
\[
\begin{array}{|r|r|r|r||r|r|r|r|}\hline
l&u&f_{18}(l)&J(u)&l&u&f_{18}(l)&J(u)\\ \hline
4&7&2&16&40&52&1687&14520\\
8&10&6&49&53&69&7308&63936\\
11&12&10&81&70&91&33040&290156\\
13&15&17&144&92&119&138571&1204192\\
16&21&36&324&120&157&445082&3989088\\
22&29&114&980&158&170&844781&4659768\\
30&39&429&3564&&&&\\ \hline
\end{array}
\]
For instance, the maximum in $J(157)$ is attained at $k=33$, and by \eqref{eq:threeprofile} we have $J(157)=54^2F_{18}(33)=3989088<9f_{18}(120)=4005738$.

For the induction we treat the middle coefficients of $T_i$ separately.
Let $b_i=\tau_i/2$.
We claim that $[q^v]T_i\ge i^2\,2^{i-18}\cdot1667$ for $i\ge18$ and $|v-b_i|\le i+6$.
For $i=18,19,20,21$ the values of $f_i(b_i-i-6)$ from \eqref{eq:threeprofile} are $741414,2040730,5641305,15653159$.
By symmetry, for $i\ge22$ we may assume $v=b_i+d$ with $0\le d\le i+6$.
For $0\le r\le3$ let $q^{(1-e_r)(i-r)}$ be the term chosen from $S_{i-r}$, where $e_r\in\{-1,0,1\}$.
Then the required degree in $T_{i-4}$ is $b_{i-4}+d+\sum_{r=0}^3 e_r(i-r)$.
For $\sum_r e_r=0,-1,-2$, the sums $\sum_r e_r(i-r)$ lie in $[-4,4],[-i-2,-i+5],[-2i,-2i+6]$, respectively, and the numbers of choices are $19,16,10$ by expansion of $(x^{-1}+1+x)^4$.
Consequently, $|d+\sum_r e_r(i-r)|\le i+2$ for at least $19+16$ choices if $d\le i-2$ and at least $16+10$ choices if $d\ge i-1$.
The induction step from $i-4$ to $i$ now follows from $26(i-4)^2\ge16i^2$.
Together with the bound $F_i(k)\le2^{i-18}\cdot1667$ from \eqref{eq:pas}, this proves the lemma for these degrees.

For the remaining degrees we proceed by induction on $i$.
Let $i\ge19$ and assume by symmetry that $3k+c\le v<b_i-i-6=b_{i-1}-6$.
Let $A=F_{i-1}(k)$ and $B=F_{i-1}(k-\lceil i/2\rceil)$.
By the definition of $F_{i-1}$ we have $B=0$ for $k<\lceil i/2\rceil$.
If $c-3\le3(i-1)$, the coefficients of $q^v$ and $q^{v-i}$ in $T_{i-1}$ are at least $(c-3)^2A/9$ and $(c-3)^2B/9$ by the induction hypothesis for the non-zero bounds, since $3\lceil i/2\rceil\ge i$.
The result follows by \eqref{eq:pas}.

If $c-3>3(i-1)$, we also use the coefficient of $q^{v-2i}$.
We use $(k,c)$ for $v$ and $(k,c-i)$ for $v-i$ in the induction hypothesis.
If $k\ge\lceil i/2\rceil$, we also use the index $k-\lceil i/2\rceil$ with $c$ for $v-i$ and $c-2i+3\lceil i/2\rceil$ for $v-2i$.
After division by $(i-1)^2$, the three coefficients are bounded below by $A$, $\max\{B,2A/5\}$ and $2B/3$, respectively, where the two fractions come from the inequalities
\[
 \left(1-\frac{i}{3(i-1)}\right)^2\ge\frac25,\qquad
 \left(1-\frac{i}{6(i-1)}\right)^2\ge\frac23.
\]
According as $B\le2A/5$ or $B\ge2A/5$, we find that the sum is at least $25(A+B)/21$.
This completes the induction in view of $25(i-1)^2/21\ge i^2$ and \eqref{eq:pas}.
\end{proof}

Let us now consider $n\ge6j+3$.
For $j\ge1$, let
\begin{equation}\label{eq:WG}
 W_j(X):=\frac{1}{[3j+1]_X}\qb{3j+1}j_X
       =\frac{1}{[j]_X}\qb{3j}{j-1}_X,\qquad G_j:=\qb{3j}j_X.
\end{equation}
Since $\gcd(3j+1,j)=1$, the polynomials $[3j+1]_X$ and $[j]_X$ have no common root, so $W_j$ is a polynomial.
By symmetry of the $q$-binomial coefficients, it is palindromic of degree $2j(j-1)$.
By \eqref{eq:unimodal}, $(1-X)\qb{3j}{j-1}_X$ has non-negative coefficients through degree $j(j-1)$.
Multiplication by $\sum_{l\ge0}X^{jl}$ and symmetry now give $W_j\succeq0$.

Let $r_1=3j+1$ and $r_2=3j+2$.
Using Lemma~\ref{lem:andrews}, \eqref{eq:Dparts}, \eqref{eq:Dleading} and $(1-q^{n-3j})S_{n-3j}=1-q^{3(n-3j)}$, we extract the common factor $\prod_{i=r_2+1}^{n-3j}S_i$ from $D_{n,j}$ and $D_{n,0}$.
On replacing $q^n$ by an independent variable $Y$ in the remaining factors, we arrive at the following Laurent polynomials $P=P_j(q,Y)$ and $U=\mathcal U_j(q,Y)$, respectively,
\begin{equation}\label{eq:laurentPU}
\begin{aligned}
 P&=q^{3j^2}\prod_{v=j+1}^{3j-1}(1-Y^3q^{-3v})
 \big\{G_j(1-Y^2)S_{r_1} S_{r_2}\\
 &\hspace{45mm}{}-q^{3j}W_j(1-Yq^{-3j})([r_2]_X S_{r_1}+Yq[r_1]_X S_{r_2})\big\},\\
 U&=(q^2+Y+Yq^2)T_{r_2}\prod_{v=1}^{3j-1}(1+Yq^{-v}+Y^2q^{-2v}) .
\end{aligned}
\end{equation}
For any $\rho\ge0$, the inequality $P_j\succeq-\rho\mathcal U_j$ implies $D_{n,j}\succeq-\rho D_{n,0}$ on substituting $Y=q^n$ and multiplying by the common product, which has non-negative coefficients.

\begin{lemma}\label{lem:high}
Let $P_j$ and $\mathcal U_j$ be as in \eqref{eq:laurentPU}.
For $j=2,3,4,5$ we have $b_j P_j\succeq-\mathcal U_j$ with $(b_2,b_3,b_4,b_5)=(4,10,16,32)$.
For every $j\ge6$ we have $(j-1)^2P_j\succeq-\mathcal U_j$.
\end{lemma}
\begin{proof}
In the product for $P=P_j(q,Y)$ in \eqref{eq:laurentPU}, let $I$ consist of the indices $v$ for which we choose $-Y^3q^{-3v}$.
Let $t$ be the exponent of $Y$ contributed by the factor in braces.
Let $V_0=G_jS_{r_1}S_{r_2}$ and $V_r=[r]_XW_jS_{r_1+r_2-r}$ for $r=r_1,r_2$.
Including the sign $(-1)^{|I|}$, the negative contributions for each $I,t$ are given in absolute value by the following table, apart from the factor $Y^{3|I|+t}q^{-3\sum_{v\in I}v}$.
\[
\begin{array}{|c|c|c|c|}
\hline
 \text{parity of }|I|&t=0&t=1&t=2\\ \hline
 \text{even}&q^{3j^2+3j}V_{r_2}&q^{3j^2+3j+1}V_{r_1}&q^{3j^2}V_0\\
 \text{odd}&q^{3j^2}V_0&q^{3j^2}V_{r_2}&q^{3j^2+1}V_{r_1}\\ \hline
\end{array}
\]
For an entry $q^zV_r$ let $d$ be the degree in $X$ of $G_j$ if $r=0$ and of $[r]_XW_j$ otherwise, i.e., $d=2j^2$ or $2j(j-1)+r-1$, respectively.
We will bound the coefficient of $X^k$ in either polynomial in terms of $k'=\min(k,d-k)$, $0\le k\le d$.
By palindromicity we need only consider degree $k'$.
For $j,k\ge0$ let $p_j(k)$ count the partitions of $k$ into parts not exceeding $j$.
For $2\le j\le5$ conjugation of partitions shows that $[X^{k'}]G_j$ is bounded above by $p_j(k')$.
For $[r]_XW_j$ we have
\[
 [X^{k'}]([r]_XW_j)\le [X^{k'}]\frac{\qb{3j}{j-1}_X}{1-X^j}\le p_j(k'),
\]
where we used $[r]_XW_j=(1-X^r)\qb{3j}{j-1}_X/(1-X^j)$ and the fact that $1/(1-X^j)$ allows any number of parts $j$.

We next specify how to obtain the power $Y^{3|I|+t}$ in $U$.
For $1\le v\le3j-1$ let $(Yq^{-v})^{\xi_v}$, $\xi_v\in\{0,1,2\}$, be the term chosen from the $v$th factor of the last product in $U$.
Let $\delta=1$ if $j+1\in I$ and $\delta=0$ otherwise.
For $0\le i\le j-2$ we associate with the indices $j+2+2i,j+3+2i$ the triple $(\xi_{3+3i},\xi_{4+3i},\xi_{5+3i})$.
If neither index belongs to $I$ we take $(0,0,0)$, and if both do we take $(2,2,2)$.
For the smaller index alone we allow $(2,1,0),(2,0,1),(1,2,0)$, and for the larger alone their reverses.
The triples determine $I\setminus\{j+1\}$ and contribute $Y^{3(|I|-\delta)}$.
If $|I|-\delta$ is odd, some pair contains exactly one index of $I$, so there are at least three choices.
Let $w=3\sum_{v\in I\setminus\{j+1\}}v-\sum_{v=3}^{3j-1}v\xi_v$.
If just one of $j+2+2i,j+3+2i$ belongs to $I$, the contribution of this pair to $w$ is $3(j-1-i)-1$ or $3(j-1-i)-2$.
If both indices belong to $I$, the contribution is $6(j-1-i)-3$.
If neither belongs to $I$, the contribution is zero.
Summing over $0\le i\le j-2$, we obtain $0\le w\le3(j-1)^2$.

It remains to choose $Y^\epsilon q^e$ from $q^2+Y+Yq^2$ and $\xi_1,\xi_2\in\{0,1,2\}$ with $\xi_1+\xi_2+\epsilon=3\delta+t$.
This equation determines $\delta,t$ by division by $3$, so distinct pairs $(I,t)$ give disjoint sets of choices.
Let $c=z-3(j+1)\delta+\xi_1+2\xi_2-e$.
For $r=0$ we make the same choices in $S_{r_1}S_{r_2}$ in $U$ as in $V_0$, leaving degree $c-w+3k$ in $T_{3j}$.
For $r\ne0$ the required degree in $T_{r_2}$ is $c-w+3k$ plus the exponent chosen from $S_{r_1+r_2-r}$.
Subtracting $c-w$ and reducing modulo $3$ determines this exponent, since $3\nmid r_1r_2$ and the three exponents have distinct residues modulo $3$.
In either case we can now recover $k$.
Let $s=\min\{c-3(j-1)^2,\ \tau_{3j}-3d-c+2r\}$.
By the bounds on $w$, the required degree in $T_{3j}$ for $r=0$ lies in $[s+3k',\tau_{3j}-s-3k']$.
For $r\ne0$ the required degree in $T_{r_2}$ lies in $[s+3k',\tau_{r_2}-s-3k']$, since $\tau_{r_2}-\deg S_{r_1+r_2-r}=\tau_{3j}+2r$.

To count the choices for a given lower bound on $s$, we multiply the number of choices of $(\epsilon,e,\xi_1,\xi_2)$ by that of the triples.
For $r=r_1,r_2$ there is at least one choice with $s\ge3j+1$, except when $|I|$ is odd, $t=1$ and $\delta=1$, in which case there are at least three with $s\ge3j-2$.
For $r=0$ there are at least three choices with $s\ge3j$ if $|I|-\delta$ is odd, and at least six with $s\ge3j-4$ if $|I|-\delta$ is even.

Both expressions in the minimum defining $s$ are linear in $j$ with slopes at least $3$, so it suffices to check these assertions for $j=2$.
For each of the pairs $(\epsilon,e)=(0,2),(1,0),(1,2)$, in this order, we let $\xi_1$ run through $0,1,2$ and retain the choices for which $\xi_2=3\delta+t-\epsilon-\xi_1\in\{0,1,2\}$.
For instance, for $r=0$, $|I|$ odd, $\delta=1$ and $t=0$ the eight values of $s$ at $j=2$ are $3,2,\ 4,3,2,\ 2,1,0$, six of which are at least $3j-4=2$.

For $j\ge6$ we compare $G_j$ and $[r]_XW_j$ for $r=r_1,r_2$ with $q$-binomial coefficients.
By \eqref{eq:WG}, $[3j+1]_XW_j=\qb{3j+1}j_X$ and
\[
 [3j+2]_XW_j=\qb{3j+1}j_X+X^{3j+1}W_j
 \preceq\qb{3j+1}j_X+X^{2j+2}\qb{3j+1}{j-1}_X=\qb{3j+2}j_X,
\]
since $X^{j-1}W_j\preceq[j]_XW_j=\qb{3j}{j-1}_X\preceq\qb{3j+1}{j-1}_X$.
Consequently, the coefficients of $X^k$ in $G_j$ and $[r]_X W_j$ are bounded above by $F_{3j}(k')$ and $F_{3j+2}(k')$, respectively.
In Lemma~\ref{lem:profile} we replace $k$ by $k'$ and take $i=3j+2$ for $r\ne0$ and $i=3j$ for $r=0$.
Substituting the four lower bounds on $s$ and multiplying by the numbers of choices, we obtain the factors
\[
 (j-2/3)^2,\qquad 3(j-5/3)^2,\qquad 3(j-1)^2,\qquad 6(j-7/3)^2 .
\]
Each is at least $(j-1)^2$, proving the second assertion.

For $2\le j\le5$ we compute $p_j(k)$ successively from $p_0(0)=1$ and $p_0(k)=0$ for $k\ne0$, using $p_j(k)=p_{j-1}(k)+p_j(k-j)$ for $j\ge1$, $k\ge0$, with $p_j(k)=0$ for $k<0$.
For $j=2$ we have $[q^7]T_8=f_8(8)=4$, so that we may use $4$ in place of $f_8(7)=3$ in the comparison below.
Similarly, for $j=3$ we have $f_{11}(11)=10$ and the terms $1,q^{10}$ in $S_{10}$ give $[q^{10}]T_{11}\ge f_9(10)+1=10$, so that we may use $10$ in place of $f_{11}(10)=9$.
In the recurrence \eqref{eq:threeprofile} we always use the original values of $f_i$.
The four counts give at least $\ell_j(k')$ choices in $U$, where $\ell_2(0)=4$, $\ell_3(0)=10$ and, for all other $(j,k)$ with $2\le j\le5$ and $0\le k\le\lfloor(2j^2+j+1)/2\rfloor$,
\[
 \ell_j(k)=\min\{ f_{3j+2}(3j+1+3k),\ 3 f_{3j+2}(3j-2+3k),\
 3f_{3j}(3j+3k),\ 6f_{3j}(3j-4+3k)\},
\]
with the last two expressions omitted for $k>j^2$, as $G_j$ has degree $2j^2$.
For each $j$ the second column lists the right endpoints $v$ of consecutive intervals $[u,v]$ of integers.
The first interval starts at $0$, and each subsequent interval starts at the preceding right endpoint plus $1$.
The entries in the last two columns correspond to these intervals in the same order.
The recurrences for $f_i$ and $p_j$ yield
\[
\begin{array}{|c|l|l|l|}
\hline
 j&\text{right endpoints }v&\ell_j(u)&p_j(v)\\ \hline
 2&1,5&4,13&1,3\\
 3&1,3,7,11&10,32,82,330&1,3,8,16\\
 4&1,3,6,12,18&17,60,163,576,3222&1,3,9,34,84\\
 5&1,3,5,8,14,25,28&36,112,304,734,2259,13199,103901&1,3,7,18,70,377,540\\ \hline
\end{array}
\]
Since $k'\le\lfloor(2j^2+j+1)/2\rfloor$, for some interval $[u,v]$ in the table we have $u\le k'\le v$.
The monotonicity of $\ell_j$ and $p_j$ gives $\ell_j(k')\ge \ell_j(u)\ge b_j p_j(v)\ge b_jp_j(k')$ as desired.
\end{proof}

We now estimate the summands $D_{n,1}$ and $D_{n,2}$ in \eqref{eq:Dparts} together.

\begin{lemma}\label{lem:joint}
For $n\ge15$ we have $D_{n,1}+D_{n,2}\succeq-D_{n,0}/2$.
\end{lemma}
\begin{proof}
For $j=1,2$ we use the Laurent polynomials $P_j(q,Y)$ and $\mathcal U_j(q,Y)$ defined in \eqref{eq:laurentPU}.
On expanding $-P_1(q,Y)$, we find that its positive coefficients are $1$ and $2$.
For each exponent $u$ of $Y$, the following table lists the exponents $v$ of $q$ for which $[q^vY^u](-P_1)>0$.
\[
\begin{array}{|c|l|l|}
\hline
 u&\text{exponents with coefficient }1&\text{exponents with coefficient }2\\ \hline
 0&26&\\
 1&18,21,26&\\
 2&3,6,8,13,14,17,21,22,24,27&11,16,19\\
 3&-3,1,2,7,8,10,11,13,15,18,21&5\\
 4&-3,0,3,5,8,13&\\
 5&-2&\\ \hline
\end{array}
\]
At the exponents in the second column, the smallest coefficients of $[Y^u]\mathcal U_1$ are $2,5,3,2,2,3$ for $0\le u\le5$, respectively, and in the last column they are $25$ for $u=2$ and $24$ for $u=3$.
A comparison with the table now shows that $\mathcal U_1+2P_1\succeq0$.

In order to combine this with Lemma~\ref{lem:high}, let $L=S_6S_7S_8$ and $V=\prod_{s=3}^5(1+Yq^{-s}+Y^2q^{-2s})$, so that $\mathcal U_2=LV\mathcal U_1$.
Let $(v,u)$ denote the position of $q^vY^u$.
We claim that $[q^vY^u]\big(LV(\mathcal U_1+4P_1)\big)\ge0$ except possibly at $(v,u)=(68,0),(69,2),(-27,9),(-27,10),(-26,11)$.
Using the preceding table and the product for $\mathcal U_1$, we list the positions and absolute values of all negative coefficients of $\mathcal U_1+4P_1$ in the first two columns below.
For $\epsilon=-1$ in the first two rows and $\epsilon=1$ in the others, the third column lists $[q^{v+\epsilon s}Y^u](\mathcal U_1+4P_1)$ for $s=6,7,8$.
\[
\begin{array}{|c|r|c|c|c|}\hline
(v,u)&\text{absolute value}&s=6,7,8 &(v',u)&s=3,4,5\\ \hline
(26,0)&2&5,8,5&(68,0)&11,16,15\\
(27,2)&1&14,21,17&(69,2)&7,9,14\\
(-3,3)&2&16,20,16&(-3,3)&4,5,8\\
(-3,4)&2&10,16,14&(-3,4)&8,6,11\\
(-2,5)&1&9,15,10&(-2,5)&10,14,11\\ \hline
\end{array}
\]
For a negative contribution to $L(\mathcal U_1+4P_1)$ let $q^{sa_s}$, $a_s\in\{0,1,2\}$, be the term chosen from $S_s$ for $s=6,7,8$.
At the first $s$ with $a_s-\epsilon\in\{0,1,2\}$ we replace $a_s$ by $a_s-\epsilon$ and use the coefficient at $(v+\epsilon s,u)$.
The total exponents of $q$ and $Y$ are unchanged.
The fifteen positions $(v+\epsilon s,u)$ are distinct, so each determines the row and $s$.
We then recover the original choice $q^{sa_s}$ by adding $\epsilon$ to $a_s-\epsilon$.
The coefficient available at this position is at least the absolute value in the second column.
Only one triple in each row admits no replacement, giving $(v',u)$ in the fourth column.

For multiplication by $V$ we use the coefficients of $L(\mathcal U_1+4P_1)$ at $(v'+\epsilon s,u-\epsilon)$ in the last column.
They are obtained by summing the coefficients of $\mathcal U_1+4P_1$ at $(v'+\epsilon s-6a-7b-8c,u-\epsilon)$ for $0\le a,b,c\le2$.
The fifteen positions $(v'+\epsilon s,u-\epsilon)$ in $L(\mathcal U_1+4P_1)$ are also distinct, and the absolute value of any negative coefficient at $(v',u)$ does not exceed the number in the second column.
For $s=3,4,5$ let $(Yq^{-s})^{a_s}$, $a_s\in\{0,1,2\}$, be the term chosen from the corresponding factor of $V$.
This time we replace $a_s$ by $a_s+\epsilon$ at the first index $s$ for which $a_s+\epsilon\in\{0,1,2\}$.
The inverse is obtained by subtracting $\epsilon$ at this index.
Only the choice of all three exponents $a_s$ equal to $0$ for $\epsilon=-1$, or to $2$ for $\epsilon=1$, admits no replacement.
This gives the five possible exceptions claimed.

By the product formula the $q$-exponents in $P_2$ lie between $-24$ and $66$, so the five corresponding coefficients of $P_2$ vanish.
At these five positions $\mathcal U_2+2LVP_1+2P_2$ has non-negative coefficients by $\mathcal U_1+2P_1\succeq0$.
Elsewhere this follows by writing the sum as $\tfrac12 LV(\mathcal U_1+4P_1)+\tfrac12(\mathcal U_2+4P_2)$ and using the claim and Lemma~\ref{lem:high}.
Substituting $Y=q^n$ and multiplying by $\prod_{i=9}^{n-6}S_i$ proves the lemma.
\end{proof}

We next consider the range $j\ge1$, $3j\le n\le6j+2$.
Here it will be convenient to factor $A_{n,j}$ and $B_{n,j}$ separately.
For $e=0,1$ let
\begin{equation}\label{eq:shortpar}
\begin{aligned}
 P&=\begin{cases}A_{n,j}&(e=0),\\ B_{n,j}&(e=1),\end{cases}
 \qquad t=n-3j-e,\qquad d=3j(j+e),\\
 Z_0&=1-q^{2n},\qquad Z_1=1-q^{3j+2}+q^{n+1}(1-q^{3j+1}).
\end{aligned}
\end{equation}
For $t<0$ we have $P=0$, and for $t=0$ Lemma~\ref{lem:andrews} gives
\begin{equation}\label{eq:zeroT}
 q^{-d}P=\prod_{\substack{1\le i\le3j\\3\nmid i}}(1-q^i).
\end{equation}
If $1\le t<3j+e$, let $k=\lfloor t/3\rfloor$, $N=2j+e+k$.
After cancelling $(q;q)_t$ against $(q;q)_{3j}$ and collecting powers of $X$, we can combine the first $k$ factors after $(X;X)_{2j+e}$ in $(X;X)_{2j+e+t-1}$ with the denominator $(X;X)_k$ to give $\qb Nk_X$.
This yields
\begin{equation}\label{eq:smallprod}
 q^{-d}P= Z_e\qb Nk_X
 \prod_{i=N+1}^{2j+e+t-1}(1-X^i)
 \prod_{\substack{t<i\le3j\\3\nmid i}}(1-q^i).
\end{equation}
For $t\ge3j+e$ we use $G_j,W_j$ from \eqref{eq:WG} and obtain
\begin{equation}\label{eq:largeprod}
 q^{-d}P=Z_e H_e\prod_{i=t+1+e}^{t+2j-1+e}(1-X^i)
 \prod_{i=3j+1}^t S_i,
 \quad H_0=G_j,\quad H_1=[3j+2]_XW_j .
\end{equation}
Here $(1-X^i)/(1-q^i)=S_i$ for $3j<i\le t$.
If $e=1$ then $t=3j+1$ and the additional factor $1-X^{t+1}$ combines with $G_j/(1-X^{2j+1})$ to give $H_1$.

For $t\ge1$ we associate each factor $1-X^i$ in the explicit products of \eqref{eq:smallprod} and \eqref{eq:largeprod} with $S_{i+j}$ in $T_{n-1}$, assigning $1,-X^i$ to $1,q^{2(i+j)}$, respectively.
For $t=0$ there are no such factors in \eqref{eq:zeroT}.
In all three cases the indices $i+j$ run from $R+1$ to $n-1$, where
\begin{equation}\label{eq:matchR}
 R=\begin{cases}
 n-1 & (t=0),\\
 N+j & (1\le t<3j+e),\\
 t+j+e & (t\ge3j+e).
 \end{cases}
\end{equation}
For a term of degree $m$ in the expansion of $P$ before cancellation, let $v$ be $m$ minus the sum of the assigned exponents.
Adding degrees in the products, we see that the exponents in $P$ lie in $[d,n^2-d]$ even before cancellation.
Replacing $-X^i$ by $1$ decreases $m$ by $3i$ and the assigned exponent by $2(i+j)$, so it decreases $v$ by $i-2j\ge0$.
We therefore have
\[
 d\le v\le n^2-d-\sum_{u=R+1}^{n-1}2u=\tau_R+n+2-d.
\]

Let $r,s$ be integers with $6\le r\le R$, $s\ge0$ and $\tau_r-2s\ge\max(r,n-3)$.
For $l\ge r$ we have $\tau_l-2s\ge l$, so the translates of $[s,\tau_l-s]$ by $0,l+1,2l+2$ cover $[s,\tau_{l+1}-s]$.
By \eqref{eq:threeprofile} and induction on $l$ we infer that $[q^w]T_R\ge f_r(s)$ for $s\le w\le\tau_R-s$.
Since $\tau_R-2s\ge n-3$, the translates of $[s,\tau_R-s]$ by $2$ and $n$ cover $[s+2,\tau_R+n-s]$.
Consequently,
\begin{equation}\label{eq:shiftcover}
 [q^v]\big((q^2+q^n)T_R\big)\ge f_r(s)\qquad(s+2\le v\le\tau_R+n-s).
\end{equation}
Suppose now that $s\le d-2$.
Then $[s+2,\tau_R+n-s]$ contains $[d,\tau_R+n+2-d]$.
For each choice of terms in the factors $1-X^i$ that contributes to $[q^m]P$, we thus have at least $f_r(s)$ ways of obtaining $q^m$ in $(q^2+q^n)T_{n-1}$ and hence in $D_{n,0}$ by \eqref{eq:Dleading}.
For each $P$ separately, different choices are distinguished by the powers of $q$ chosen from the factors $S_{i+j}$.

For each choice in the factors $1-X^i$ we now count the negative contributions to $[q^m]A_{n,j}$ or the positive contributions to $[q^m]B_{n,j}$.
For $N\ge0$ let $g(N,0)=1$ and $g(N,k)=\lfloor\binom N{k-1}/k\rfloor$ for $1\le k\le N$.
Recall that $[X^v]\qb Nk_X$ counts the $k$-element subsets of $\{1,\ldots,N\}$ of sum $v+k(k+1)/2$.
For $k\ge1$, each such subset gives $k$ distinct $(k-1)$-element subsets by deletion of one element, and the prescribed sum determines the element to be restored.
This proves that each coefficient of $\qb Nk_X$ is bounded above by $g(N,k)$, the case $k=0$ being immediate.
We claim that, for each such choice, the number of contributions of the required sign is bounded above by
\begin{equation}\label{eq:shortweight}
 w_e=
 \begin{cases}
 0&t<0,\\
 2^{2j-1}&t=0,\\
 2^{e+2j-t+k}g(N,k)&1\le t<3j+e,\\
 2^e3^{\max(0,t-3j-1)}g(3j,j)&t\ge3j+e .
 \end{cases}
\end{equation}
For $t=0$ exactly half of the $2^{2j}$ choices in \eqref{eq:zeroT} have the required parity.
In \eqref{eq:smallprod} the last product has $2j-t+k$ factors.
Once we have chosen one of the $2^e$ binomials in $Z_e$ and a term from each factor in the last product, the required sign determines which term of the chosen binomial to use.
In \eqref{eq:largeprod} the subset count bounds each $[X^v]H_0$ by $g(3j,j)$.
Since $W_j\succeq0$, we have $[X^v]H_1=[X^v]([3j+2]_XW_j)\le W_j(1)=\binom{3j}{j-1}/j$.
Taking the integer part yields the same bound $g(3j,j)$.
Once we have chosen a binomial in $Z_e$ and its term of the required sign, we also choose a term in $S_{3j+2}$ if $t=3j+2$.
For $t\ge3j+1$ the degree modulo $3$ then determines the term in $S_{3j+1}$.
This proves \eqref{eq:shortweight}.
Combining the two counts, we see that for $f_r(s)>0$ the absolute contribution of the required sign in $P$ is bounded coefficientwise by $w_eD_{n,0}/f_r(s)$.

\begin{lemma}\label{lem:short}
Let $n\ge27$, $j\ge5$ and $3j\le n\le6j+2$.
Then $(j-1)^2 D_{n,j}\succeq-D_{n,0}$.
\end{lemma}
\begin{proof}
For each $e=0,1$ we use $P,t,d$ from \eqref{eq:shortpar} and $R$ from \eqref{eq:matchR}.
In \eqref{eq:shiftcover} we take $s=3j^2-2$, with $r=3j+2$ for $5\le j\le7$ and $r=3j-1$ for $j\ge8$.
For $5\le j\le7$ the condition $n-3j\ge6$ implies $e+k\ge2$ in \eqref{eq:smallprod}, so that $R\ge r$ in all cases where $P$ is non-zero.
Also $\tau_r-2s\ge3j^2-3j+2\ge\max(r,n-3)$.

To estimate $w_0+w_1$ in \eqref{eq:shortweight} let
\[
 M_j=\max_{k\ge0}4^{j-k}\binom{2j+1+k}{k}/(2j+2),\qquad g_j=\binom{3j}{j-1}/j.
\]
For $k\ge1$ in \eqref{eq:smallprod}, the inequalities $t\ge3k$ and $N\le2j+1+k$ imply $w_e\le 2^e4^{j-k}\binom{2j+1+k}{k-1}/k\le 2^eM_j$.
For $k=0$ or $t=0$ we have $j\ge8$ and $w_e\le2^e4^j\le2^eM_j$ by taking $k=4$ in the maximum.
Taking $k=j-1$ in the definition of $M_j$, we obtain $M_j\ge2jg_j/(j+1)$.
In \eqref{eq:largeprod} this implies $w_e\le2^eM_j$ except when $e=0$ and $t=3j+2$.
In this case both products have the form \eqref{eq:largeprod} and $w_0+w_1\le5g_j\le4M_j$.
In all cases we have $f_r(s)D_{n,j}\succeq-4M_jD_{n,0}$.

We finally show that $4(j-1)^2M_j\le f_r(s)$.
In the maximum defining $M_j$, the ratio of the expression at $k+1$ to its value at $k$ is $(2j+2+k)/(4k+4)$.
For $j=5,6,7,8$ this gives $1456/3,2720,15504,93632$ for $M_j$, while the corresponding values of $f_r(s)$ from \eqref{eq:threeprofile} are $32592,559647,9926616,49783032$.

For $j\ge8$, let $L_j=f_{3j-1}(3j^2-2)$.
Since $\tau_{3j-1}/2-3j\ge3(j+1)^2-2$, the minimum in \eqref{eq:threeprofile} does not change the argument in any of the next three recursions up to degree $3(j+1)^2-2$.
Among the ten triples $(a,b,c)$ of non-negative integers with $a+b+c\le2$, all except $(0,0,2)$ satisfy $3ja+(3j+1)b+(3j+2)c\le6j+3$.
In view of $3(j+1)^2-2-(6j+3)=3j^2-2$, these nine choices alone give $L_{j+1}\ge9L_j$.
On the other hand, the quantity to be maximized in $M_j$ is $4^j/(2j+2)$ times the coefficient of $z^k$ in $(1-z/4)^{-2j-2}$.
Multiplying by $(1-z/4)^{-2}$, whose coefficients sum to $16/9$, we arrive at
\[
 \frac{M_{j+1}}{M_j}\le\frac{64}{9}\frac{j+1}{j+2},\qquad
 \frac{M_{j+1}/L_{j+1}}{M_j/L_j}
 \le\frac{64}{81}\frac{j+1}{j+2}\le\left(\frac{j-1}j\right)^2 .
\]
The last inequality follows by direct substitution for $j=8$ and from $(j-1)/j\ge8/9$ for $j\ge9$.
This proves the required estimate by induction.
\end{proof}

\begin{lemma}\label{lem:mid}
If $15\le n\le26$, then $D_n\succeq D_{n,0}/20$.
\end{lemma}
\begin{proof}
By Lemma~\ref{lem:joint}, the summands for $j=1,2$ in \eqref{eq:Dparts} together contribute at least $-D_{n,0}/2$.
For $j\ge3$ and $3j\le n\le6j+2$ we use \eqref{eq:shortpar} and \eqref{eq:shortweight} with $s=3j(j+e)-2$ for $n\le20$ and $s=3j^2-2$ for $n\ge21$.
For each row of Table~\ref{tab:mid-bounds} and each $e=0,1$ let $r_e$ be the minimum of $R$ in \eqref{eq:matchR} over the indicated values of $n$ for which $t\ge0$.
A dash means that $t<0$ throughout the row for this $e$, in which case $P=0$ and its contribution is recorded as $0$.
Whenever $r_e$ is defined we have $\tau_{r_e}-2s\ge\max(r_e,n-3)$, so we can use \eqref{eq:shiftcover} with $r=r_e$.
For each such $r_e$ the last two columns list upper bounds for $w_e/f_{r_e}(s)$ obtained from \eqref{eq:threeprofile} and the largest $w_e$ in the row.
For instance, for $j=3$ and $n=20$ we have $t=11$ for $e=0$ and $t=10$ for $e=1$.
In either case \eqref{eq:matchR} yields $R=14$, and as $g(9,3)=12$ the two numerators are $3\cdot12$ and $2\cdot12$.

For $15\le n\le20$, we infer from Table~\ref{tab:mid-bounds} that the sum of the bounds for $j\ge3$ does not exceed $0.263+0.102+0.051+0.016<0.45$.
For $21\le n\le26$ we include the bound $1/10$ for $j=3$ from Lemma~\ref{lem:high}, giving an upper bound of $0.1+0.142+0.043+0.014+0.007+0.002<0.45$.
In either case at least $1-0.5-0.45=1/20$ of each coefficient of $D_{n,0}$ remains, as desired.
\end{proof}

\begin{table}[!t]
\caption{Upper bounds used in the proof of Lemma~\ref{lem:mid}}
\label{tab:mid-bounds}
\centering
\normalsize
\(
\begin{array}{|c|c|c|c|c|}\hline
 n&j&(r_0,r_1)&\text{bound for }w_0/f_{r_0}(s)&\text{bound for }w_1/f_{r_1}(s)\\ \hline
15\text{--}19&3&(11,11)&16/122&32/330\\
20&3&(14,14)&36/163&24/576\\
15\text{--}20&4&(13,13)&80/1536&160/3250\\
15&5&(14,-)&512/10154&0\\
16&5&(15,15)&512/16543&512/29745\\
17\text{--}20&5&(15,16)&256/16543&1024/51221\\
18&6&(17,-)&2048/164805&0\\
19\text{--}20&6&(18,18)&2048/269901&4096/496067\\ \hline
21\text{--}26&4&(15,15)&165/2409&176/2409\\
21\text{--}26&5&(17,17)&416/32592&960/32592\\
21\text{--}26&6&(19,19)&1792/402656&3584/402656\\
21\text{--}26&7&(20,21)&8192/2801673&16384/4606506\\
24\text{--}26&8&(23,24)&32768/49783032&65536/81857743\\ \hline
\end{array}
\)
\end{table}

\begin{lemma}\label{lem:small}
For $0\le n\le14$ we have $D_n\succeq0$, and for $5\le n\le14$ we have $D_n\succeq D_{n,0}/20$.
\end{lemma}
\begin{proof}
For $n=0,1,2$ we have $D_0(q)=1$, $D_1(q)=q$ and $D_2(q)=2q^2+q^4$.
For the next two values of $n$, direct multiplication gives
\[
\begin{aligned}
 D_3&=q^2+2q^3+q^5+2q^6+2q^7+q^9,\\
 D_4&=q^2+q^3+2q^4+2q^6+3q^7+4q^8+2q^9\\
    &\quad+3q^{10}+q^{11}+3q^{12}+2q^{13}+2q^{14}+q^{16}.
\end{aligned}
\]
For $5\le n\le8$ we use $D_{n,0}$ in \eqref{eq:Dleading}.
The smallest coefficients of $D_n-D_{n,0}$ in the interval $[10,n^2-10]$ are $-2,-2,-3,-4$, respectively, whereas those of $D_{n,0}$ are $5,6,6,6$.
Among the remaining coefficients of $D_n-D_{n,0}$, only those for $(n,m)=(5,6),(5,18),(6,29)$ are negative.
All three are $-1$, and the corresponding coefficients of $D_{n,0}$ are $2,4,5$, respectively.
For instance, the first two exceptions are seen from
\[
 D_{5,1}=q^3(1-q^9)(1-q^{10})-q^6(1-q^2)(1-q^5+q^6-q^{10}).
\]
The other values are obtained in the same way, using \eqref{eq:shortpar}--\eqref{eq:largeprod} with $j=1,2$ and $3j\le n$.
This proves $D_n\succeq D_{n,0}/20$ for $5\le n\le8$.

Now let $9\le n\le14$, $0\le m\le n^2$ and $z=\min(m,n^2-m)\ge0$.
For $n\ge9$ we can substitute $Y=q^n$ in \eqref{eq:laurentPU} for $j=1$.
The inequality $\mathcal U_1+2P_1\succeq0$ established in the proof of Lemma~\ref{lem:joint} gives $D_{n,1}\succeq-D_{n,0}/2$.
Thus we need only estimate the terms for $2\le j\le4$ with $3j\le n$ and $3j^2\le z$.
For $j\ge2$ we return to the notation of \eqref{eq:shortpar}.
Let $\alpha_j$ bound the absolute value of the negative contribution from $A_{n,j}$ and $\beta_j$ the positive contribution from $B_{n,j}$ in degree $m$.
We take $\alpha_j=\beta_j=0$ for $3j>n$ or $3j^2>z$.
By \eqref{eq:inversion}, the calculation can be made in degree $z$ in either half of the interval.
For $m>n^2/2$ the only change in $B_{n,j}$ when $t\ge1$ is that $Z_1$ is replaced by $q(1-q^{3j+1}+q^n(1-q^{3j+2}))$.
For $m>n^2/2$ and $t=0$, the product in \eqref{eq:zeroT} for $B_{n,j}$ is multiplied by $q$.

We now count all choices, using $g(N,k)$ as in \eqref{eq:shortweight}.
For $t=1,2$ we first choose a binomial from $Z_e$ (or its replacement for $m>n^2/2$) and set aside its monomial factor.
We are left with $2j$ factors $1-q^u$ with distinct positive exponents $u$, as in the case $t=0$.
Among the last three exponents the three pair sums are distinct and the total exceeds each exponent.
Once the other choices have been made, the required sum and the parity of the number of non-constant terms determine the last three choices.
Hence the bound is $2^{2j-3}$ for $t=0$ and $2^{2j+e-3}$ for $t=1,2$.
For $n=11$, $j=3$, $e=1$ we have $t=1$, and the four exponents $2,4,5,8$ in the last product in \eqref{eq:smallprod} have distinct subset sums for either prescribed parity.
In this case we can reduce the bound to $8$.

For $3\le t<3j+e$, the product $\prod_{i=N+1}^{2j+e+t-1}(1-X^i)$ in \eqref{eq:smallprod} contains a binomial whose exponent in $q$ is divisible by $3$, while the last product or $Z_e$ contains one whose exponent is not.
With all the other binomial choices prescribed, the degree modulo $3$ determines the latter choice, and the sign then determines the former.
This gives the upper bound $2^{2j+e-2}g(N,k)$.
For $t\ge3j+e$, summing \eqref{eq:shortweight} over the $2^{2j-1}$ choices in the factors $1-X^i$ of \eqref{eq:largeprod} gives $2^{2j+e-1}3^{\max(0,t-3j-1)}g(3j,j)$.

For the smaller values of $z$ these estimates can be improved considerably.
First of all, we must have $z\ge d$ for a contribution to be possible.
If $1\le t<3j+e$ and $z-d<3(N+1)$, only the constant term of $\prod_{i=N+1}^{2j+e+t-1}(1-X^i)$ can occur, while the coefficient from $\qb Nk_X$ can still be bounded above by $g(N,k)$.
The last product in \eqref{eq:smallprod} consists of $2j-t+k$ binomials.
Under these restrictions, for $e=0$ and $2\le t\le3j-2$ we have $2n\ge3(N+1)$, so that parity gives the upper bound $2^{2j-t+k-1}g(N,k)$.
If $e=0$, $t=3j-1$ and $z-d<3(N+1)\le2n$, the last product is empty and there is no negative contribution.
For $e=1$ and $z-d<3(N+1)$ the bound is $2^{2j-t+k+1}g(N,k)$.
If $z-d<n$, the second binomial cannot contribute and the bound may be divided by two.

Similarly, if $t\ge3j+e$ and $z-d<3(t+1+e)$, all the factors $1-X^i$ in the indicated product in \eqref{eq:largeprod} contribute their constant terms.
For $e=0$ the inequality $2n\ge3(t+1)$ excludes any negative contribution, while for $e=1$ the upper bound becomes $2g(3j,j)$.
Finally, for $j=2$, $e=0$, $t\ge6$ and $z\le47$, we have $z-d\le35$ and the smallest exponent in the four binomials is at least $21$.
A negative contribution must therefore come from choosing just one non-constant term, giving the bound $4\cdot3g(6,2)=36$.

In the following table the range for $z$ is intersected with $[0,\lfloor n^2/2\rfloor]$ for each $n$, and $l$ denotes the left endpoint of this intersection.
For each row let $i$ be the integer in the third column.
For $s=l-2$ we have $\tau_i-2s\ge\max(i,n-3)$.
Since $z\ge l$, we have $s+2\le m\le n^2-l=\tau_{n-1}+n-s$.
Taking $r=i$, $R=n-1$ and $v=m$ in \eqref{eq:shiftcover}, we infer from \eqref{eq:Dleading} that $[q^m]D_{n,0}\ge f_i(s)$.
The last column gives $(\alpha_j,\beta_j)$ for $j=2,3,4$, with trailing zero pairs omitted.
\[
\begin{array}{|c|c|c|r|l|}\hline
n&z&i&f_i(l-2)&(\alpha_j,\beta_j)\text{ for }j=2,3,4\\ \hline
9\text{--}14&12\text{--}17&8&8&(2,0)\\
9\text{--}14&18\text{--}26&8&17&(2,4)\\
9&27\text{--}40&8&38&(4,4),(8,0)\\
10\text{--}11&27\text{--}60&9&77&(4,8),(8,8)\\
12\text{--}14&27\text{--}35&11&122&(12,6),(8,0)\\
12\text{--}14&36\text{--}47&11&330&(36,48),(8,16)\\
12\text{--}14&48\text{--}98&11&684&(72,48),(16,32),(32,64)\\ \hline
\end{array}
\]
For instance, for $18\le z\le26$, $j=2$ and $e=1$, we have $z-d\le8<n$.
For $2\le t\le6$ the largest of the bounds $2^{4-t+k}g(N,k)$ is $4$, while for $t=7$ only the first binomial of $Z_1$ can contribute, and the bound is $g(6,2)=3$.
For $27\le z\le35$ and $n\ge12$, the values of $t$ for $A_{n,2}$ are $6,7,8$.
As $z-d\le23$, a single non-constant term may be chosen for $t=6$, and no negative contribution is possible for $t=7,8$.
In every row of the table we have $\sum_{j\ge2}(\alpha_j+\beta_j)\le(9/20)f_i(l-2)$.
Together with the bound for $j=1$ this proves $D_n\succeq D_{n,0}/20$ for $9\le n\le14$.
\end{proof}

\begin{proof}[Proof of Theorem~\ref{thm:new}]
By Lemmas~\ref{lem:small} and~\ref{lem:mid} we may assume $n\ge27=6\cdot4+3$.
In \eqref{eq:Dparts}, Lemma~\ref{lem:joint} yields $D_{n,1}+D_{n,2}\succeq-D_{n,0}/2$.
By Lemma~\ref{lem:high} and the substitution $Y=q^n$ in \eqref{eq:laurentPU}, we have $D_{n,3}\succeq-D_{n,0}/10$ and $D_{n,4}\succeq-D_{n,0}/16$.
For $5\le j\le\lfloor n/3\rfloor$ we have $D_{n,j}\succeq-D_{n,0}/(j-1)^2$ by Lemmas~\ref{lem:high} and~\ref{lem:short}, using $1/32\le1/16$ for $j=5$.
Summing the bounds with the help of $1/r^2\le1/(r-1/2)-1/(r+1/2)$ for $r\ge5$, we obtain
\[
 \frac12+\frac1{10}+\frac1{16}+\sum_{r=4}^\infty\frac1{r^2}
 \le \frac12+\frac1{10}+\frac1{16}+\frac1{16}+\frac29
 =\frac{341}{360}<\frac{19}{20}.
\]
It follows that $D_n(q)\succeq D_{n,0}(q)/20$, which proves the assertion by \eqref{eq:Dleading}.
\end{proof}

\begin{corollary}\label{cor:dthree}
Let $K=3$ and let $n,m$ be integers with $n\ge5$ and $0\le m\le n^2$.
For $a=1$ we have
\[
 [q^m]D_n=0\quad\Longleftrightarrow\quad m\in\{0,1,n^2-1\}.
\]
For $a=2$ we have $[q^m]D_n=0$ if and only if $m\in\{1,n^2-1,n^2\}$.
\end{corollary}
\begin{proof}
For $i\ge3$ the inequality $\tau_i\ge i+4$ ensures that the translates of $[2,\tau_i-2]$ by $0,i+1,2i+2$ cover $[2,\tau_{i+1}-2]$.
Starting with $S_2S_3$, we see by induction that the exponents in $T_i$ include $0,\tau_i$ and all integers in $[2,\tau_i-2]$.
The exponents $1,\tau_i-1$ are excluded by the smallest positive exponent and symmetry.

Since $\tau_{n-1}\ge n+3$, the translates of $[2,\tau_{n-1}-2]$ by $2,n+2$ cover $[4,n^2-2]$.
By Theorem~\ref{thm:new}, the coefficients in this interval and those of $q^2,q^{n^2}$ are positive.
By Lemma~\ref{lem:andrews} and \eqref{eq:inversion}, the terms with $j\ge1$ involve only degrees $3$ through $n^2-3$, with $A_{n,1}$ alone contributing $1$ to the coefficient of $q^3$.
By \eqref{eq:Dleading}, the coefficients of $q^0,q,q^{n^2-1}$ in $D_{n,0}$, and hence in $D_n$, vanish.
The result for $a=2$ follows by \eqref{eq:reverse}.
\end{proof}

\begin{proof}[Proof of Theorem~\ref{thm:diff}]
For $K\ge7$ the result follows from Proposition~\ref{prop:dprior}, and for $K=5$ from Corollary~\ref{cor:dfive}.
For $K=3$, Theorem~\ref{thm:new} and \eqref{eq:reverse} give the non-negativity of all coefficients.
Since \eqref{eq:mu} yields $|\mu-m|=1/6$ for $K=3$, the condition $\min\{\mu,n^2-\mu\}>512$ implies $n\ge33$ and $2\le m\le n^2-2$.
The strict inequality in this range now follows from Corollary~\ref{cor:dthree}.
\end{proof}

\section{A Bailey pair and a cubic transformation}\label{sec:bailey}

We conclude with an application of Theorem~\ref{thm:main} to Bressoud's Conjecture~6 in \cite{Br}.
For integers $n\ge0$, $k\ge3$ and $0<d<k$ with $k\equiv d\pmod2$, let
\begin{equation}\label{eq:cubicU}
 \mathcal U_n(k,d;q):=\sum_{r\in\mathbb Z}(-1)^r q^{(k^2r^2-dr)/2}\qb{2n}{n+kr}_q .
\end{equation}
In the notation of Berkovich and Dhar \cite[(1.3)]{BD}, $\mathcal U_n(k,d;q)$ is $G(n,n;(k-d/k)/2,(k+d/k)/2,k,q)$.
The two parameters $(k\pm d/k)/2$ lie between $0$ and $k$, add up to $k$ and become integers on multiplication by $k$.

For $K,a$ as in Theorem~\ref{thm:main} we have by \eqref{eq:gauss} $\mathcal U_n(K,K-2a;q)=H_{n,0}(q)$.
More generally, for any integer $t\ge0$, we obtain $\mathcal U_n(3^tK,3^t(K-2a);q)$ by restricting the sum in \eqref{eq:gauss} for $b=0$ to $r=3^t s$ with $s\in\mathbb Z$ and using $(-1)^{3^t s}=(-1)^s$.
In the notation of Section~\ref{sec:subsets} we have $|I|-|J|=Kr$ for $b=0$.
Thus for $m\ge0$, $[q^m]\mathcal U_n(3^tK,3^t(K-2a);q)$ is the sum of $(-1)^{|I|+|J|}$ over all pairs $(I,J)$ for which the chosen integers add up to $Km$ and $3^tK\mid (|I|-|J|)$.

Let $\alpha_0(k,d;q)=1$, $\alpha_j(k,d;q)=0$ for $j\ge1$ with $k\nmid j$, and
\[
 \alpha_{kr}(k,d;q)=(-1)^r\big(q^{(k^2r^2-dr)/2}+q^{(k^2r^2+dr)/2}\big)\qquad(r\ge1).
\]
Combining the terms indexed by $r$ and $-r$ in $\mathcal U_n(k,d;q)$ and using $\qb{2n}{n+kr}_q=\qb{2n}{n-kr}_q$, we obtain
\begin{equation}\label{eq:bailey}
 \beta_n(k,d;q):=\frac{\mathcal U_n(k,d;q)}{(q;q)_{2n}}
 =\sum_{j=0}^n\frac{\alpha_j(k,d;q)}{(q;q)_{n-j}(q;q)_{n+j}}.
\end{equation}
Thus $\alpha$ and $\beta$ form a Bailey pair relative to $1$ (see \cite[Section~5]{BW}).

Replacing $\alpha_j$ by $q^{j^2}\alpha_j$ in \eqref{eq:bailey} need not preserve the non-negativity of the coefficients of $(q;q)_{2n}\beta_n$.
For instance, with $n=k=K$ and $d=K-2a$ we get $\qb{2k}k_q-q^{(3k^2-d)/2}-q^{(3k^2+d)/2}$, where both exponents exceed the degree $k^2$ of the $q$-binomial coefficient.
On the other hand, $\alpha_{3j}(3k,3d;q)=q^{3j^2}\alpha_j(k,d;q^3)$, which suggests the following cubic transformation of Berkovich and Warnaar.

\begin{lemma}\label{lem:cubic}
For any positive integer $n$ and any integer $j$ we have
\[
 \sum_{i=0}^{\lfloor n/3\rfloor}T_{n,i}(q)\qb{2i}{i-j}_{q^3}
 =q^{3j^2}\qb{2n}{n-3j}_q,\qquad
 T_{n,i}(q)=\frac{q^{3i^2}(q^3;q^3)_{n-i-1}(1-q^{2n})}{(q^3;q^3)_{2i}(q;q)_{n-3i}}.
\]
For $0\le3i\le n$, $T_{n,i}(q)$ is a polynomial with non-negative coefficients.
\end{lemma}
\begin{proof}
See \cite[Lemma~2.6 and the discussion following (2.19)]{BW} with $(L,r,j)$ replaced by $(2n,2i,2j)$, or \cite[Theorem~1.3, (1.9)--(1.11)]{BD}.
\end{proof}

For $n\ge1$ we multiply the identity in Lemma~\ref{lem:cubic} by $\alpha_j(k,d;q^3)$ and sum over $0\le j\le\lfloor n/3\rfloor$.
Interchanging the two finite sums on the left, we see by \eqref{eq:bailey} and symmetry of the $q^3$-binomial coefficients that for each $i$ the sum over $j$ reduces to $\sum_{j=0}^i\alpha_j(k,d;q^3)\qb{2i}{i-j}_{q^3}=\mathcal U_i(k,d;q^3)$.
On the right we use $\alpha_{3j}(3k,3d;q)=q^{3j^2}\alpha_j(k,d;q^3)$ and $\alpha_i(3k,3d;q)=0$ for $3\nmid i$, and infer that
\begin{equation}\label{eq:cubic}
 \mathcal U_n(3k,3d;q)=\sum_{i=0}^{\lfloor n/3\rfloor}T_{n,i}(q)\mathcal U_i(k,d;q^3).
\end{equation}
For $K=3$ and $a=1$, Berkovich and Dhar \cite[Corollary~1.13, (1.30)]{BD} proved the non-negativity of the coefficients in the following result.

\begin{corollary}\label{cor:cubic}
Let $K,a$ be as in Theorem~\ref{thm:main}.
For all integers $n,t\ge0$, the polynomial $\mathcal U_n(3^tK,3^t(K-2a);q)$ defined by \eqref{eq:cubicU} has degree $n^2$ and positive coefficients in every degree from $0$ to $n^2$.
\end{corollary}
\begin{proof}
The degree of the summand indexed by $r$ in $\mathcal U_n(k,d;q)$ is $n^2-(k^2r^2+dr)/2$ for $|kr|\le n$, with maximum $n^2$ only for $r=0$.
The case $t=0$ follows from Theorem~\ref{thm:main}, and $\mathcal U_0(k,d;q)=1$.
For $n,t\ge1$ we take $k=3^{t-1}K$ and $d=3^{t-1}(K-2a)$ in \eqref{eq:cubic}.
By induction on $t$ and Lemma~\ref{lem:cubic}, all the summands on the right have non-negative coefficients, so that
\[
 \mathcal U_n(3^tK,3^t(K-2a);q)\succeq T_{n,0}(q)
 =(1+q^n)\prod_{j=1}^{n-1}(1+q^j+q^{2j}).
\]
Starting with the empty product, we see by induction that the product through $j$ has positive coefficients in degrees $0$ through $j(j+1)$ for $0\le j\le n-1$.
In fact, for $j\ge1$ the interval $[0,j(j-1)]$ and its translates by $j$ and $2j$ cover all these integers.
Since $n\le n(n-1)+1$, multiplication by $1+q^n$ gives positive coefficients in every degree from $0$ to $n^2$.
\end{proof}

\section*{Acknowledgements}
This work was supported by the National Natural Science Foundation of China (Grant No. 12671389).

\section*{Declaration of generative AI and AI-assisted technologies}
The authors used a large language model during the preparation of this manuscript for assistance with mathematical exploration, checking arguments, organization and language editing.
The authors are responsible for the mathematical statements, proofs, references and final text.


\begin{thebibliography}{99}

\bibitem{Andrews}
G.E. Andrews, On a conjecture of Peter Borwein, J. Symb. Comput. 20 (1995) 487--501.

\bibitem{ABBBFV}
G.E. Andrews, R.J. Baxter, D.M. Bressoud, W.H. Burge, P.J. Forrester, G. Viennot, Partitions with prescribed hook differences, Eur. J. Combin. 8 (1987) 341--350.

\bibitem{BD}
A. Berkovich, A. Dhar, Further applications of cubic $q$-binomial transformations, Discrete Math. 349 (2026) 115204.

\bibitem{BW}
A. Berkovich, S.O. Warnaar, Positivity preserving transformations for $q$-binomial coefficients, Trans. Amer. Math. Soc. 357 (2005) 2291--2351.

\bibitem{BS}
G. Bhatnagar, M.J. Schlosser, A partial theta function Borwein conjecture, Ann. Comb. 23 (2019) 561--572.

\bibitem{Br}
D.M. Bressoud, The Borwein conjecture and partitions with prescribed hook differences, Electron. J. Combin. 3 (2) (1996), Research Paper 4, 14 pp.

\bibitem{GP}
A. Goswami, V.R.T. Pantangi, On sums of coefficients of polynomials related to the Borwein conjectures, Ramanujan J. 57 (2022) 369--387.

\bibitem{IKS}
M.E.H. Ismail, D. Kim, D. Stanton, Lattice paths and positive trigonometric sums, Constr. Approx. 15 (1999) 69--81.

\bibitem{Li}
J. Li, On the Borwein conjecture, Int. J. Number Theory 16 (2020) 1053--1066.

\bibitem{Wang}
C. Wang, An analytic proof of the Borwein Conjecture, Adv. Math. 394 (2022) 108028.

\bibitem{WK}
C. Wang, C. Krattenthaler, An asymptotic approach to Borwein-type sign pattern theorems, arXiv preprint, arXiv:2201.12415, 2022.

\bibitem{W1}
S.O. Warnaar, The generalized Borwein conjecture. I. The Burge transform, in: $q$-Series with Applications to Combinatorics, Number Theory, and Physics, Urbana, IL, 2000, in: Contemp. Math., vol. 291, Amer. Math. Soc., Providence, RI, 2001, pp. 243--267.

\bibitem{W2}
S.O. Warnaar, The generalized Borwein conjecture. II. Refined $q$-trinomial coefficients, Discrete Math. 272 (2003) 215--258.

\bibitem{Z}
A. Zaharescu, Borwein's conjecture on average over arithmetic progressions, Ramanujan J. 11 (2006) 95--102.

\end{thebibliography}
\end{document}